\documentclass[11pt,letterpaper,twoside]{article}
\usepackage[textwidth=5.94in,textheight=8.55in,centering,headheight=15pt,headsep=17pt,footskip=28pt]{geometry}
\usepackage[T1]{fontenc}
\usepackage{lmodern,amsmath,amssymb,amsthm,microtype,tikz,fancyhdr,needspace}
\usepackage[font=small,labelfont=bf,labelsep=period,margin=12pt]{caption}
\usepackage[hidelinks,bookmarksnumbered=true]{hyperref}
\hypersetup{pdftitle={Site percolation, random walk and isoperimetric dimension on planar triangulations},
 pdfsubject={Bernoulli site percolation on triangulations of the open disk},
 pdfkeywords={planar percolation, isoperimetric dimension, electrical networks, circle packing}}
\definecolor{ink}{HTML}{162D40}
\definecolor{accent}{HTML}{006863}
\definecolor{light}{HTML}{E0F1F0}
\renewcommand{\subsectionmark}[1]{}
\newcommand{\sect}[1]{\par\Needspace{4.5\baselineskip}\medskip\noindent\textbf{#1.}\enspace\ignorespaces}
\newcommand{\pc}{p_{\mathrm c}^{\mathrm{site}}}
\newcommand{\Prob}{\mathbb P}
\newcommand{\E}{\mathbb E}
\newcommand{\Eff}{R_{\rm eff}}
\newcommand{\En}{\mathcal E}
\newcommand{\Div}{\operatorname{div}}
\newcommand{\Dim}{\operatorname{Dim}}
\newcommand{\bd}{\partial_{\!V}}
\newcommand{\Rinf}{R_{\infty}}
\newcommand{\F}{\mathbb F_2}
\renewcommand{\epsilon}{\varepsilon}
\newtheoremstyle{paper}{8pt plus 2pt}{6pt plus 2pt}{\normalfont}{}{\bfseries}{.}{.55em}{}
\theoremstyle{paper}
\newtheorem{mainthm}{Theorem}

\newtheorem{theorem}{Theorem}[section]
\newtheorem{corollary}[theorem]{Corollary}
\newtheorem{proposition}[theorem]{Proposition}
\newtheorem{lemma}[theorem]{Lemma}

\numberwithin{equation}{section}

\begin{document}
\thispagestyle{plain}
\begin{center}
{\LARGE\bfseries Site percolation, random walk and\\[4pt]
isoperimetric dimension on planar triangulations\par}
\vspace{8pt}
{\large Zhongyang Li\par}
\vspace{4pt}
{\small
Department of Mathematics, University of Connecticut\\
Storrs, Connecticut 06269-3009, USA\\
\href{mailto:zhongyang.li@uconn.edu}{lizhongyangmath@gmail.com}\\
\url{https://mathzhongyangli.wordpress.com}\par}
\end{center}

\begin{abstract}
We prove that a bounded-degree triangulation of the open disk has site percolation threshold at most one half if its isoperimetric dimension is at least two. The dimension bound is sharp: we construct recurrent examples of isoperimetric dimension arbitrarily close to two from below with threshold greater than one half. We further show that, for bounded-degree disk triangulations, uniform transience implies a threshold strictly below one half, in particular when the Cheeger constant is positive. These results settle Conjecture 3 of Benjamini and Schramm (1996).

At density one half, a bounded-degree disk triangulation has almost surely infinitely many infinite clusters of each color if simple random walk is transient. In the recurrent case, almost surely neither color has an infinite cluster, even without a uniform degree bound. This proves Conjecture 2.1 of Benjamini (2015) and answers his questions concerning the converse and the number of infinite clusters.

We also prove that every triangulation of the open disk with minimum degree at least six has site percolation threshold at most one half, without any upper bound on the degrees. This resolves the site percolation conjecture of Angel, Benjamini and Horesh (2016).
\end{abstract}

\section{Introduction}\label{sec:intro}
Percolation theory, introduced by Broadbent and
Hammersley~\cite{BH57}, studies connectivity in random media and the
associated phase transitions. For background on percolation theory,
we refer to the surveys~\cite{BDC13,DC18} and the monographs
\cite{BR06,Grimmett1999,LP}.

The Euclidean triangular lattice $\{3,6\}$ has site percolation threshold $1/2$ \cite{SW}. Two
features of the lattice suggest different explanations for this
number. A path of one color across a quadrilateral precludes a
transverse path of the other color, and the boundary of a planar
region grows at least as the square root of its area. The crossing
alternative holds on every triangulation. How strong an isoperimetric inequality is needed to ensure that
the site percolation threshold is at most $1/2$?
What determines whether an infinite cluster exists at density $1/2$?

A \emph{disk triangulation} is the one-skeleton $G$ of a locally finite
simplicial triangulation of the open disk. We identify the disk with
the plane, so every compact set meets only finitely many cells.

For $p\in[0,1]$, let $\Prob_p$ denote the probability
measure of Bernoulli site percolation, under which
each vertex is independently open (color $1$) with
probability $p$ and closed (color $0$) otherwise. An open cluster is a connected component of the
subgraph induced by the open vertices. Let $N_\infty$ be the number
of infinite open clusters. The site percolation threshold is
\[
 \pc(G)=\inf\{p\in[0,1]:\Prob_p(N_\infty\ge1)>0\}.
\]
For a nonempty finite vertex set $S$, write $\bd S$ for the vertices
outside $S$ adjacent to $S$. The vertex Cheeger constant and the
isoperimetric dimension are
\[
 h(G)=\inf_S\frac{|\bd S|}{|S|},\qquad
 \Dim(G)=\sup\left\{d>0:\inf_S
 \frac{|\bd S|}{|S|^{(d-1)/d}}>0\right\}.
\]
Even when $d=\Dim(G)<\infty$, the infimum
$\inf_S\frac{|\bd S|}{|S|^{(d-1)/d}}
$
may be zero. We write
$\delta(G)=\min_{v\in V(G)}\deg_G(v)$ and
$\Delta(G)=\sup_{v\in V(G)}\deg_G(v)$
for the minimum and maximum vertex degrees, respectively,
allowing $\Delta(G)=\infty$.

Simple random walk on $G$ moves at each step to a
uniformly chosen neighbor of the vertex it occupies. We call $G$
\emph{recurrent} if the walk started at any vertex returns to its
starting vertex at a positive time almost surely, and
\emph{transient} otherwise.

\subsection{The dimension threshold}
Benjamini and Schramm
\cite[Conjecture~3, p.~74]{BS} asked whether
$\pc(G)\le1/2$ for bounded-degree disk triangulations
under each of the following conditions:
\begin{enumerate}
 \renewcommand{\labelenumi}{(\theenumi)}
 \setlength{\itemsep}{0pt}
 \setlength{\parsep}{0pt}
 \item\label{cond:BSdim2} $\Dim(G)\ge2$;
 \item\label{cond:BSdim1} $\Dim(G)>1$;
 \item\label{cond:BSlog} there exists a function $f$ with
 $f(n)\to\infty$ such that $|\bd S|\ge f(|S|)\log |S|$
 for every nonempty finite vertex set $S$.
\end{enumerate}
They also asked whether $h(G)>0$ implies $\pc(G)<1/2$.

\begin{mainthm}\label{thm:BSnew}
Every bounded-degree disk triangulation satisfies
\[
               \Dim(G)\ge2\quad\Longrightarrow\quad \pc(G)\le1/2 .
\]
For every $1<d<2$ there is a recurrent bounded-degree disk triangulation
$G$ with $d<\Dim(G)<2$ and $\pc(G)>1/2$. Moreover,
\[
 \sup\{\pc(G):G\text{ is a bounded-degree disk triangulation},
                       \ \Dim(G)>1\}=1 .
\]
\end{mainthm}

Theorem~\ref{thm:BSnew} confirms the conjectured
bound $\pc(G)\le1/2$ under condition~(\ref{cond:BSdim2}) and disproves
it under condition~(\ref{cond:BSdim1}). Since~(\ref{cond:BSdim1})
implies~(\ref{cond:BSlog}), the same counterexamples disprove the
bound under~(\ref{cond:BSlog}).
Section~\ref{sec:diam} constructs two families of counterexamples:
one with $\Dim(G)>1$ and $\pc(G)\to1$, and the other with
$\Dim(G)\to2$ from below and $\pc(G)>1/2$ for every graph.
In both families, each graph has bounded vertex degrees, but there
is no common degree bound for the entire family.
\subsection{The behavior at one half}\label{sec:half}
Benjamini \cite[Conjecture~2.1]{B} proposed that transience implies
percolation at $1/2$ and asked about the converse and the number of
infinite clusters. Peled \cite{P} obtained nonpercolation at a
universal positive density for recurrent plane triangulations and
percolation at a universal density below one in the bounded-degree
transient case. The following theorem proves Benjamini's conjecture
and answers his questions.

\begin{mainthm}\label{thm:iff}
Let $G$ be a disk triangulation. Under $\Prob_{1/2}$, almost surely
\[
 N_\infty=
 \begin{cases}
 0 & \text{if simple random walk is recurrent},\\
 \infty & \text{if simple random walk is transient and }\Delta(G)<\infty.
 \end{cases}
\]

\end{mainthm}

Unless otherwise specified, sums over edges count
each unoriented edge exactly once.
Give every edge of $G$ unit resistance. For any graph $H$
with unit edge resistances and a function $f:V(H)\to\mathbb R$,
define its Dirichlet energy by
\[
 \En_H(f)=\sum_{xy\in E(H)}(f(x)-f(y))^2.
\]
For a finite graph $H$ with unit edge resistances and two
disjoint nonempty vertex sets $S,T\subseteq V(H)$, define the
effective resistance between $S$ and $T$ by
\[
 \Eff^H(S\leftrightarrow T)
 =\left(\min_{\substack{f:V(H)\to\mathbb R\\
                         f|_S=0,\ f|_T=1}}
                 \En_H(f)\right)^{-1}.
\]
We use the conventions $1/0=\infty$ and $1/\infty=0$ and omit
the superscript $H$ when the graph is clear. For distinct vertices
$x,y\in V(H)$, write $\Eff^H(x\leftrightarrow y)$ for
$\Eff^H(\{x\}\leftrightarrow\{y\})$.
Wiring a vertex set means identifying all its vertices
with one another, keeping parallel edges distinct,
and discarding self-loops.
The effective resistance between $S$ and $T$ equals
the effective resistance between the two vertices
obtained by wiring $S$ and $T$ separately.
For a nonempty finite
vertex set $S$, define its capacity by
\[
 \operatorname{cap}_G(S)=
 \inf_{\substack{f:V(G)\to\mathbb R,\ f|_S=1\\
                 |\operatorname{supp}f|<\infty}}
 \En_G(f).
\]
By the Dirichlet principle \cite[Chapter~2]{LP}, the effective
resistance from $v\in V(G)$ to infinity is
\[
 \Eff(v\leftrightarrow\infty)=\frac{1}{\operatorname{cap}_G(\{v\})}.
\]
Write
\[
 \Rinf(G)=\sup_{v\in V(G)}\Eff(v\leftrightarrow\infty).
\]
We call $G$ \emph{uniformly transient} if $\Rinf(G)<\infty$.
Let $e(v)$ denote the probability that simple random walk
started at $v$ never returns to $v$ at a positive time.
By the identity
\[
 e(v)=\frac{1}{\deg_G(v)\Eff(v\leftrightarrow\infty)}
\]
\cite[Chapter~2]{LP}, for bounded-degree graphs, uniform transience
is equivalent to $\inf_{v\in V(G)}e(v)>0$.

In Section~\ref{sec:trans} a finite-energy flow gives percolation
in the transient case. In the recurrent case we bound the probability
that two vertices belong to distinct infinite clusters by the capacity
of a finite connected set containing them. The planar dichotomy of
Glazman, Harel and Zelesko \cite[Theorem~1]{GHZ} then gives the
cluster count in both cases.
Theorems~\ref{thm:BSnew} and~\ref{thm:iff}
imply that every recurrent bounded-degree disk triangulation
of isoperimetric dimension two has $\pc(G)=1/2$
and almost surely no infinite open cluster at $p=1/2$.

\begin{mainthm}\label{thm:strict}
For every $\Delta,R_0<\infty$ there is
$\epsilon(\Delta,R_0)>0$ such that a disk triangulation satisfying
$\Delta(G)\le\Delta$ and $\Rinf(G)\le R_0$ has
\[
                   \pc(G)\le\tfrac12-\epsilon(\Delta,R_0).
\]
\end{mainthm}

\begin{corollary}\label{cor:scope}
Let $G$ be a disk triangulation with $\Delta(G)\le\Delta<\infty$.
If $h(G)\ge h_0>0$, then
$\pc(G)\le1/2-\epsilon(\Delta,2\Delta/h_0^2)$.
More generally, $\Dim(G)>2$ implies $\pc(G)<1/2$.
\end{corollary}

This confirms the assertion in Conjecture~3 of Benjamini
and Schramm \cite{BS} that a positive vertex Cheeger
constant implies $\pc(G)<1/2$.
The proof first obtains survival in a region of a hyperbolic packing
at $1/2$. A finite exploration then yields a branching process
that remains supercritical for some $p<1/2$.

Conjecture~7 of Benjamini and Schramm \cite{BS} also asserts that
$\pc(G)<1/2$ for every infinite, connected, locally finite simple
planar graph of minimum vertex degree at least seven.
Unlike Conjecture~3, it requires neither that $G$ be a triangulation
nor that $G$ admit a proper plane embedding, and imposes no upper bound
on the vertex degrees. The threshold assertion of Conjecture~7 was
proved for properly embedded plane graphs by Haslegrave and Panagiotis
\cite[Theorem~2]{HP}, and in full generality in \cite{LiMinDegree},
where its assertion concerning the number of infinite open clusters
was also disproved in general.

\subsection{Nonpositive curvature}
Benjamini and Schramm also considered the additional assumption
$\delta(G)\ge6$ in their conjecture that a positive vertex Cheeger
constant implies $\pc(G)<1/2$. If each face is given the metric of a unit equilateral
Euclidean triangle, the total angle at a vertex $v$ is
$\deg_G(v)\pi/3$. Thus the minimum degree condition
$\delta(G)\ge6$ is equivalent to nonpositive curvature
at every vertex. Angel, Benjamini and Horesh
\cite[Problem~4.2]{ABH} asked whether minimum degree
six alone gives the upper bound $1/2$ for site percolation.
As Haslegrave and Panagiotis~\cite[Section~3]{HP}
pointed out, the intended setting excludes vertex
accumulation points in the plane.
Without this restriction the conjecture is false:
a six-regular triangulation of the infinite cylinder
admits a plane embedding with a vertex accumulation
point and has $\pc=1$.
Our disk-triangulation assumption excludes this example. Under their embedding hypotheses, Haslegrave and
Panagiotis obtained the upper bound $2/3$ for plane graphs of minimum
degree at least six.

\begin{mainthm}\label{thm:six}
If $G$ is a disk triangulation with $\delta(G)\ge6$, then
$\pc(G)\le1/2$. 
\end{mainthm}

The Euclidean triangular lattice attains equality. For bounded degrees we
explain in Section~\ref{sec:six} how the disk isoperimetric inequality
of \cite{ABH,HP} gives this result from Theorem~\ref{thm:BSnew}.
The proof for unbounded degrees combines a quadratic
energy estimate for flows on the dual graph with the
exponential decay of subcritical site percolation
connection probabilities on the Euclidean triangular lattice.

\subsection{A finite network inequality}
Let $H$ be a finite simple plane graph with distinct vertices $x,y$
on a common face. We call $x$ and $y$ the \emph{terminals} of $H$,
and the remaining vertices \emph{nonterminals}. A \emph{terminal path}
is a path joining the two terminals.
Declare $x$ and $y$ open, and independently declare
each remaining vertex open with probability $q$
and closed otherwise. Let $r_q(H)$ denote the
probability that $x$ and $y$ are connected by an
open path.  For $t>1$, define its two-terminal capacity by
\[
 \mathcal C_t(H)=
 \min_{\substack{f:V(H)\to[0,1]\\ f(x)=0,\,f(y)=1}}
 \sum_{uv\in E(H)}|f(u)-f(v)|^t.
\]
The minimum is attained by compactness of the
admissible set and continuity of the energy.
The minimum is unchanged if real-valued functions are allowed,
since the map
$a\mapsto\max\{0,\min\{1,a\}\}$ is $1$-Lipschitz
and fixes both $0$ and $1$.
For $t=2$, $\mathcal C_2(H)=1/\Eff^H(x\leftrightarrow y)$,
the effective conductance between $x$ and $y$.

Connections between percolation probabilities and
effective conductance were established for trees
by Lyons~\cite{Lyons1992} and Marchal~\cite{Marchal1998},
using resistances adapted to the percolation parameters.
For the critical planar FK-Ising model, Chelkak,
Duminil-Copin and Hongler~\cite{CDH2016} obtained
bounds on crossing probabilities in terms of discrete
extremal length.
Here we bound connection probabilities for independent
site percolation on finite simple plane graphs with
unit edge resistances.

\begin{mainthm}\label{thm:powergain}
For every $D<\infty$ there exists $c_D>0$ such that
for every $0<q<1/2$ and every such graph $H$ satisfying
$\deg_H(v)\le D$ for all $v\in V(H)\setminus\{x,y\}$,
\begin{equation}\label{eq:linearform}
       r_q(H)\le60\,\mathcal C_{2+c_D(1/2-q)}(H).
\end{equation}
\end{mainthm}

The estimate is independent of the number of vertices
of $H$. The absence of a degree bound at $x$ and $y$
is important because cutting an annulus and contracting
its two cuts can create vertices of arbitrarily large
degree.

\begin{corollary}\label{cor:stability}
Let $\Delta(G)\le D<\infty$ and $1<d=\Dim(G)<2$ for a disk
triangulation $G$. Then
\[
   \pc(G)\le\min\left\{1,\frac12+\frac1{c_D}
                                      \frac{2-d}{d-1}\right\}.
\]
In particular, if the dimensions tend to two from below under a
common degree bound, the upper limit of the thresholds is at most
one half.
\end{corollary}

A \emph{cycle} of a graph is a nonempty finite connected subgraph
in which every vertex has degree two within the subgraph. A cycle of
a triangulation means a cycle of its one-skeleton.
When an embedded graph or subgraph is used as a set of points,
we identify it with its geometric realization. For a set of points $X$
in a surface containing an embedded graph $H$, write $X\cap V(H)$
for the set of vertices of $H$ lying in $X$.
For a graph $H$, write $u\sim_H v$ if $u$ and $v$
are adjacent in $H$.

To cone a subgraph to a new vertex means to
join the new vertex by an edge to every vertex of the subgraph.
To cone a face to a new vertex means to place the new vertex
inside the face and join it to every boundary vertex,
drawing the new edges inside the face without crossings.

\subsection{How the estimates fit together}
The starting point is the orthogonality of finite interface
components from \cite{O}. In Section~\ref{sec:orth} we test it against
an electrical flow. Stacking annuli turns a count of interfaces
into a bound on the probability of a monochromatic cycle of the primal triangulation.
Section~\ref{sec:fair} converts that bound into the inequality
$r_{1/2}\le30\mathcal C_2$. In Section~\ref{sec:pair} we expose a
first cluster to put the terminals of a second connection on a common
face. The same finite inequality also yields the quadrilateral
estimate used in Section~\ref{sec:geom}.

At dimension two a unit flow of finite quadratic energy need not
exist. A unit flow of finite $t$-energy is still available for
every $t>2$, since the conjugate exponent $t/(t-1)$ is strictly below
two. Section~\ref{sec:reduction} shows how a closed cycle in an annulus of $G$ separating its two boundary
components must cross between two level arcs of an angular coordinate.
The $t$-capacity of the finite network obtained by contracting
these two arcs is bounded above by a constant times the tail
of the $t$-energy. To bound the crossing probability, we therefore
need to extend the quadratic connection estimate to exponents
$t>2$.

Sections~\ref{sec:gain}--\ref{sec:charge} establish such an
extension by decreasing $q$ below $1/2$ while increasing $t$
above two. For $t=2+\epsilon$, we pack a quadrilateral by ellipses
with semiaxes $s$ and $s^{1+\epsilon}$, whose areas are proportional
to $s^t$. For a graph maximizing the ratio
$r_q(H)/\mathcal C_t(H)$, deleting vertices in a box reduces
the connection probability by at least a quantity proportional
to the energy removed. Summing a decision-tree bound for this
reduction over positions and scales bounds the logarithmic
derivative of $\mathcal C_t(H)$ with respect to $t$ in absolute
value by a constant times one plus the logarithmic derivative
of $r_q(H)$ with respect to $q$.

Section~\ref{sec:diam} proves sharpness. The proof of
Theorem~\ref{thm:six} in Section~\ref{sec:six} uses only the
quadratic part of the finite theory. Throughout, logarithms are
natural unless a base is specified.

\begin{center}
\small
\renewcommand{\arraystretch}{1.22}
\begin{tabular*}{.98\linewidth}{@{}l@{\extracolsep{\fill}}lr@{}}
\hline
\textbf{Result} & \textbf{Proof} & \textbf{Page}\\
\hline
Theorem~\ref{thm:BSnew}, upper bound and stability
 & Section~\ref{sec:reduction}, using Theorem~\ref{thm:powergain} & \pageref{sec:reduction}\\
Theorem~\ref{thm:BSnew}, sharpness & Section~\ref{sec:diam} & \pageref{sec:diam}\\
Theorem~\ref{thm:iff}, the fair parameter & Section~\ref{sec:trans} & \pageref{sec:trans}\\
Theorem~\ref{thm:strict}, the strict gap & Section~\ref{sec:geom} & \pageref{sec:geom}\\
Theorem~\ref{thm:six}, minimum degree six & Section~\ref{sec:six} & \pageref{sec:six}\\
Theorem~\ref{thm:powergain}, the finite estimate
 & Sections~\ref{sec:gain}--\ref{sec:charge} & \pageref{sec:gain}\\
\hline
\end{tabular*}
\end{center}

\section{Interfaces and electrical energy}\label{sec:orth}
Let $T$ be a finite simple triangulation of the sphere
with a fixed orientation, and let $\Gamma$ be its
embedded trivalent dual. Each vertex of $T$ is independently open with
probability $1/2$ and closed otherwise. A dual edge is occupied if and only if the endpoints
of the corresponding primal edge have different colors. The occupied dual edges form vertex-disjoint cycles of $\Gamma$.
Since each even subgraph of $\Gamma$ corresponds to
exactly two vertex colorings of $T$, the occupied
subgraph is uniformly distributed over all even
subgraphs of $\Gamma$.

For each occupied cycle $L$ of $\Gamma$, delete its points, including its
vertices, from the topological graph $\Gamma$, leaving every other occupied cycle of $\Gamma$ in place. For each configuration and each dual vertex $t$,
we define a complex-valued vector $Z_t$ indexed by
pairs $(L,C)$, where $L$ is an occupied cycle of $\Gamma$ and
$C$ is a connected component of $\Gamma\setminus L$.
An open edge with both ends deleted can be a component.
At each dual vertex $t$, label its three incident edges
by $j=0,1,2$ in the positive cyclic order induced by
the orientation of the sphere.
If $t\in L\cap V(\Gamma)$, let $j_L(t)$ be the index of its
unique incident edge not belonging to $L$, and let
$C_L(t)$ be the connected component of $\Gamma\setminus L$
containing the interior of that edge. For $\omega=e^{2\pi i/3}$
put
\[
 Z_t(L,C)=
 \begin{cases}
 \omega^{j_L(t)}, & \text{if }t\in L\cap V(\Gamma)\text{ and }C=C_L(t),\\
 0, & \text{otherwise}.
 \end{cases}
\]
Define the inner product by
\[
 \langle Z_t,Z_u\rangle
 =\E\left[
 \sum_{(L,C)} Z_t(L,C)\overline{Z_u(L,C)}
 \right],
\]
where the expectation is taken with respect to the
independent Bernoulli$(1/2)$ vertex coloring of $T$,
and the sum runs over all occupied cycles $L$ of $\Gamma$ and
all connected components $C$ of $\Gamma\setminus L$.

\begin{proposition}\label{prop:orth}
One has $\langle Z_t,Z_u\rangle=(3/4)\mathbf1_{\{t=u\}}$ \cite[Proposition~2.2]{O}.
\end{proposition}

\noindent\textit{Proof following \cite[Section~2.1]{O}.}
For a point $x$ in the interior of a dual edge, define
$H_x(L,C)=\mathbf1_{\{x\in C\}}$.
For two distinct such points $x,y$, subdivide the edges
of $\Gamma$ at $x$ and $y$.
Let $A_0$ be a uniformly chosen even subgraph of the
resulting graph, and let $A_{x,y}$ be a uniformly chosen
subgraph in which exactly $x$ and $y$ have odd degree.
The connected components of $A_{x,y}$ consist of a unique
simple path from $x$ to $y$, possibly some cycles,
and possibly some isolated vertices.

Taking the symmetric difference with the edge set of
any fixed simple path from $x$ to $y$ gives a bijection
between the two families of subgraphs.
Fix a cycle $L$ of $\Gamma$. If $x$ and $y$ lie in the same
connected component of $\Gamma\setminus L$, choosing
the path within that component gives a bijection between
the subgraphs containing $L$ in the two families.
If $x$ and $y$ do not lie in the same connected
component of $\Gamma\setminus L$, then
$\Prob(L\subseteq A_{x,y})=0$.
Consequently,
\[
 \Prob(L\subseteq A_{x,y})
 =
 \Prob(L\subseteq A_0)
 \mathbf1_{\{x,y\text{ lie in the same component of }
                    \Gamma\setminus L\}}.
\]
Let $N(A_{x,y})$ be the number of cycles in
$A_{x,y}$. Summing over all cycles $L$ of $\Gamma$, we obtain
\[
\begin{aligned}
 \E N(A_{x,y})
 &=\sum_L\Prob(L\subseteq A_{x,y})\\
 &=\sum_L\Prob(L\subseteq A_0)
   \sum_{C\in\operatorname{Comp}(\Gamma\setminus L)}
   \mathbf1_{\{x,y\in C\}}\\
 &=\E\left[
   \sum_{(L,C)}H_x(L,C)H_y(L,C)
   \right]\\
 &=\langle H_x,H_y\rangle,
\end{aligned}
\]
where $\operatorname{Comp}(\Gamma\setminus L)$ denotes
the set of connected components of $\Gamma\setminus L$.

Take marks $x_j$ on the three incident edges close to $t$. Then
$Z_t=\sum_j\omega^j H_{x_j}$. Indeed, a cycle of $\Gamma$ avoiding $t$ puts
all three nearby marks in the same component, whereas a cycle of $\Gamma$ through
$t$ leaves exactly its unused mark. For $t\ne u$, choose $x_j$ on the $j$th edge incident
to $t$ and $y_k$ on the $k$th edge incident to $u$,
for $j,k=0,1,2$, sufficiently close to $t$ and $u$
that the six segments $tx_j,uy_k$ are disjoint except
at their common endpoints $t$ or $u$.
Subdivide $\Gamma$ at these six points. Since
\[
 Z_t=\sum_{j=0}^2\omega^j H_{x_j},
 \qquad
 Z_u=\sum_{k=0}^2\omega^k H_{y_k},
\]
the preceding identity gives
\[
 \langle Z_t,Z_u\rangle
 =\sum_{j,k=0}^2\omega^{j-k}
   \langle H_{x_j},H_{y_k}\rangle
 =\sum_{j,k=0}^2\omega^{j-k}
   \E N(A_{x_j,y_k}).
\]

Let $A$ be a uniformly chosen subgraph of the subdivided
graph in which exactly $t$ and $u$ have odd degree.
For each $j,k$, the map
\[
 A\mapsto A\triangle\{tx_j,uy_k\}
\]
is a bijection onto the subgraphs in which exactly
$x_j$ and $y_k$ have odd degree. Write
\[
 N_{jk}(A)=N(A\triangle\{tx_j,uy_k\}).
\]
Then
\[
 \langle Z_t,Z_u\rangle
 =\E\left[\sum_{j,k=0}^2
              \omega^{j-k}N_{jk}(A)\right].
\]
We show that the sum inside the expectation is zero
for every $A$.

If $t$ has degree one in $A$, changing $j$ only changes
the endpoint of the path and does not change the number
of cycles in $A\triangle\{tx_j,uy_k\}$. Thus $N_{jk}(A)$ is independent of $j$.
Since $\sum_{j=0}^2\omega^j=0$, we have
\[
 \sum_{j,k=0}^2\omega^{j-k}N_{jk}(A)=0.
\]
The same argument applies if $u$ has degree one in $A$.

Suppose now that both $t$ and $u$ have degree three
in $A$. Deleting the six edges $tx_j,uy_k$ from $A$
leaves three vertex-disjoint paths pairing the six
vertices $x_0,x_1,x_2,y_0,y_1,y_2$, together with
possibly some cycles and isolated vertices.
Let $N_0(A)$ be the number of cycles in this subgraph.

If exactly one of the three paths joins an $x$-vertex
to a $y$-vertex, say $x_a$ to $y_b$, then
\[
 N_{jk}(A)=N_0(A)+\mathbf1_{\{j=a\}}
                       +\mathbf1_{\{k=b\}}.
\]
Since each term depends on at most one of $j,k$,
\[
 \sum_{j,k=0}^2\omega^{j-k}N_{jk}(A)=0.
\]

Otherwise, all three paths join $x$-vertices to
$y$-vertices. Write their endpoint pairs as
$(x_j,y_{\pi(j)})$. By planarity, the matching
reverses the cyclic order around $t$ and $u$, so
$\pi(j)=a-j\pmod 3$ for some $a\in\{0,1,2\}$.
In this case,
\[
 N_{jk}(A)=N_0(A)+\mathbf1_{\{k=\pi(j)\}}.
\]
Consequently,
\[
 \sum_{j,k=0}^2\omega^{j-k}N_{jk}(A)
 =\sum_{j=0}^2\omega^{j-\pi(j)}
 =\sum_{j=0}^2\omega^{2j-a}=0.
\]
Hence $\langle Z_t,Z_u\rangle=0$ whenever $t\ne u$.

Finally, by the definition of $Z_t$,
\[
 \langle Z_t,Z_t\rangle
 =\E\left[\sum_{(L,C)}|Z_t(L,C)|^2\right]
 =\Prob(t\text{ lies on an occupied cycle of }\Gamma)
 =1-2(1/2)^3=\frac34.
\]
This completes the proof. \hfill$\square$

\subsection{A real inequality for the unused edges}
Let $d_t(j)$ be deterministic real numbers of sum zero at every $t$.
Define
\[
 V(L,C)=\sum_{\substack{t\in L\cap V(\Gamma)\\C_L(t)=C}} d_t(j_L(t)).
\]
Writing $a_t=\frac13\sum_{j=0}^2 d_t(j)\omega^{-j}$, gives
$d_t(j)=2\operatorname{Re}(a_t\omega^j)$ and
$\sum_{j=0}^2 d_t(j)^2=6|a_t|^2$. By the definitions of $V(L,C)$ and $Z_t(L,C)$,
\[
 V(L,C)=2\operatorname{Re}
 \left(\sum_t a_t Z_t(L,C)\right).
\]
Since $|\operatorname{Re}z|\le |z|$ for every
$z\in\mathbb C$, we obtain
\begin{equation}\label{bessel}
 \E\sum_{L,C} V(L,C)^2
 \le 4\left\|\sum_t a_t Z_t\right\|^2
 =3\sum_t|a_t|^2
 =\frac12\sum_{t,j}d_t(j)^2 .
\end{equation}

\subsection{Electrical flows and annular crossings}\label{sec:flow}

Let $A$ be a finite triangulated annulus with disjoint boundary
cycles $I,O$. An essential cycle of $A$ is a cycle of its one-skeleton,
disjoint from both $I$ and $O$, that separates $I$ from $O$. Let $P_{\rm any}(A)$ denote the probability under
$\Prob_{1/2}$ that $A$ contains an essential cycle
whose vertices are either all open or all closed.
Add two new vertices $v_I$ and $v_O$ in the two
complementary regions of $A$ on the sphere, and join
$v_I$ to every vertex of $I$ and $v_O$ to every vertex
of $O$. Denote the resulting triangulation of the sphere by $T$.
Each of the two new vertices is independently open
with probability $1/2$ and closed otherwise,
independently of the states of all vertices of $A$.

Let $\Gamma$ be the dual graph of $T$. Let $U_I$ and $U_O$ be the sets of vertices
of $\Gamma$ corresponding to triangles containing $v_I$
and $v_O$, respectively. Both $\Gamma[U_I]$ and
$\Gamma[U_O]$ are connected.

A flow $J$ on $\Gamma$ assigns a real number $J(t,u)$
to each oriented edge $tu$, with $J(t,u)=-J(u,t)$.
Define its divergence at $t$ and its energy by
\[
 \Div J(t)=\sum_{u\sim_\Gamma t}J(t,u),
 \qquad
 \En(J)=\sum_{\{t,u\}\in E(\Gamma)}J(t,u)^2.
\]
We call $J$ a unit flow from $U_I$ to $U_O$ if
\[
 \Div J(t)=0
 \quad\text{for all }t\notin U_I\cup U_O,
\]
and
\[
 \sum_{t\in U_I}\Div J(t)=1,
 \qquad
 \sum_{t\in U_O}\Div J(t)=-1.
\]
Let $N$ be the number of occupied cycles of $\Gamma$
that are disjoint from $U_I\cup U_O$ and separate
$U_I$ from $U_O$ on the sphere.

Let $u_j(t)$ be the other endpoint of the $j$th
edge incident to $t$. For $j=0,1,2$, define
\[
 d_t(j)=
 \begin{cases}
 J(t,u_j(t)), & t\notin U_I\cup U_O,\\
 0, & t\in U_I\cup U_O.
 \end{cases}
\]
Since $\Div J(t)=0$ for $t\notin U_I\cup U_O$,
we have $\sum_{j=0}^2d_t(j)=0$ for every
$t\in V(\Gamma)$.

For each occupied cycle $L$ of $\Gamma$ counted by $N$,
let $C_I$ and $C_O$ be the connected components of
$\Gamma\setminus L$ containing $U_I$ and $U_O$,
respectively. For $i\in\{I,O\}$, let $S_i=C_i\cap V(\Gamma)$.
Every edge joining $S_i$ to its complement in $V(\Gamma)$
has its other endpoint in $L\cap V(\Gamma)$.
Since $S_i\ne\varnothing$, for $t\in L\cap V(\Gamma)$, we have
$C_L(t)=C_i$ if and only if $u_{j_L(t)}(t)\in S_i$. Hence
\[
\begin{aligned}
 V(L,C_i)
 &=\sum_{\substack{t\in L\cap V(\Gamma),\,u\in S_i\\
                   t\sim_\Gamma u}}J(t,u)\\
 &=-\sum_{u\in S_i}\Div J(u)\\
 &=\begin{cases}
 -1,& i=I,\\
 1,& i=O.
 \end{cases}
\end{aligned}
\]
The second equality follows from the antisymmetry
of $J$, since the contributions of edges with both
endpoints in $S_i$ cancel.

\medskip
Since each occupied cycle $L$ counted by $N$ satisfies
$V(L,C_I)^2+V(L,C_O)^2=2$, we have
\[
 2N\le \sum_{L,C}V(L,C)^2,
\]
where the sum runs over all occupied cycles $L$ of
$\Gamma$ and all connected components $C$ of
$\Gamma\setminus L$.
By the definition of $d_t(j)$ and the antisymmetry of $J$,
\[
 \sum_{t\in V(\Gamma)}\sum_{j=0}^2d_t(j)^2
 \le 2\sum_{\{t,u\}\in E(\Gamma)}J(t,u)^2
 =2\En(J).
\]
Taking expectations and applying \eqref{bessel}, we obtain
\begin{equation}\label{flux}
 2\E N\le \E\sum_{L,C}V(L,C)^2\le\En(J).
\end{equation}

Any two disjoint essential cycles of $A$, one open
and one closed, are separated by an occupied cycle
of $\Gamma$ lying in the annulus between them and
counted by $N$. This follows from the Jordan curve theorem, since
a primal path joining the two cycles crosses an odd
number of occupied dual edges, and no occupied dual
edge crosses either cycle.

\sect{Routing a primal flow}
Let $\Delta=\Delta(A)$ and 
\[
 R(A)=\Eff^A((I\cap V(A))\leftrightarrow(O\cap V(A))).
\]
Take a unit flow $\theta$ on $A$ from
$I\cap V(A)$ to $O\cap V(A)$.
For each $v\in V(A)$, the dual edges crossing the edges
of $T$ incident to $v$ form a cycle $K_v$ of $\Gamma$.
Choose $f(v)\in K_v\cap V(\Gamma)$, with
$f(v)\in U_I$ if $v\in I\cap V(A)$ and
$f(v)\in U_O$ if $v\in O\cap V(A)$.

Start with the zero flow $J$ on $\Gamma$.
For each edge $e=uv$ of $A$, fix an orientation
from $u$ to $v$ and choose a dual vertex $t_e$
corresponding to a triangle of $A$ containing $e$.
Choose a simple path in $K_u$ from $f(u)$ to $t_e$
and a simple path in $K_v$ from $t_e$ to $f(v)$.
For each traversal of an oriented dual edge $ab$
along either path, add $\theta(u,v)$ to $J(a,b)$
and subtract $\theta(u,v)$ from $J(b,a)$. Then
\[
 \Div J(t)=
 \sum_{\substack{v\in V(A)\\f(v)=t}}\Div\theta(v),
\]
so $J$ is a unit flow from $U_I$ to $U_O$.

Since $\deg_T(v)-1\le\deg_A(v)\le\Delta$
for every $v\in V(A)$, and the length of $K_v$
is $\deg_T(v)$, every simple path in $K_v$
has length at most $\Delta$.
Thus the two paths chosen for each edge of $A$
have total length at most $2\Delta$.
For each $v\in V(A)$, exactly one simple path in
$K_v$ is chosen for each edge of $A$ incident to $v$.
Hence at most $\deg_A(v)\le\Delta$ paths are chosen
in $K_v$. Since each dual edge belongs to at most
two of the cycles $K_v$, it is traversed at most
$2\Delta$ times. By Cauchy--Schwarz,
\begin{equation}\label{route}
                    \En(J)\le4\Delta^2\En(\theta).
\end{equation}
The minimizing flow has $\En(\theta)=R(A)$. 

\begin{proposition}\label{prop:ann}
For every dual unit flow $J$ as above,
\begin{equation}\label{stack}
 P_{\rm any}(A)\le 3\En(J),\qquad
 P_{\rm any}(A)\le12\Delta^2R(A).
\end{equation}
By monotonicity and color symmetry, both bounds
also hold for the probability that $A$ contains
an essential cycle of a specified color at any
density $q\le1/2$ of that color.
\end{proposition}
\begin{proof}
Fix a unit flow $J$ on $\Gamma$ from $U_I$ to $U_O$.
Take $m$ disjoint copies $A_1,\ldots,A_m$ of $A$,
arranged from inside to outside. For odd $j$,
the copies of $I$ and $O$ are the inner and outer
boundaries of $A_j$, respectively. For even $j$,
their roles are reversed. Label the boundary cycles,
in order from inside to outside, by the first $2m$
terms of the sequence
\[
 I_1,\ O_1^{(1)},\ O_1^{(2)},\
 I_2^{(1)},\ I_2^{(2)},\
 O_2^{(1)},\ O_2^{(2)},\ \ldots,
\]
where $I_1$ and each $I_k^{(a)}$ are copies of $I$,
and each $O_k^{(a)}$ is a copy of $O$.
For each pair $O_k^{(1)},O_k^{(2)}$ or
$I_k^{(1)},I_k^{(2)}$ appearing in the list,
join corresponding vertices by edges and subdivide
each resulting quadrilateral by a diagonal.
Denote the resulting triangulated annulus by $A^{(m)}$.

Add two new vertices $v_{\rm in}$ and $v_{\rm out}$
in the two complementary regions of $A^{(m)}$ on
the sphere, and join each to every vertex of the
corresponding boundary cycle. Denote the resulting
sphere triangulation by $T_m$ and its dual graph
by $\Gamma_m$. Let $U_{\rm in}$ and $U_{\rm out}$
be the sets of vertices of $\Gamma_m$ corresponding
to triangles containing $v_{\rm in}$ and
$v_{\rm out}$, respectively.

Define a flow $J_m$ on $\Gamma_m$ as follows.
For each edge $e$ of $A$, let $tu$ be its dual edge
in $\Gamma$, with $t$ corresponding to a triangle
of $A$. For $1\le j\le m$, let $e_j$ be the copy of
$e$ in $A_j$, and let $t^{(j)}$ be the vertex of
$\Gamma_m$ corresponding to the copy of the triangle
represented by $t$. Let $s$ be the other endpoint
of the dual edge of $e_j$ in $\Gamma_m$. Set
\[
 J_m(t^{(j)},s)=(-1)^{j-1}J(t,u),
 \qquad
 J_m(s,t^{(j)})=-J_m(t^{(j)},s).
\]
If $e$ is an interior edge of $A$, this definition
is independent of the choice of $t$ by antisymmetry
of $J$.
For $1\le j<m$, let $e_j$ and $e_{j+1}$ be copies
of the same edge $e$ of $A$ on the two boundary cycles
joined between $A_j$ and $A_{j+1}$. With $t,u$ as above,
write $t^{(j)}s_j$ and $t^{(j+1)}s_{j+1}$ for their dual
edges in $\Gamma_m$. By the definition and antisymmetry
of $J_m$,
\[
 J_m(t^{(j)},s_j)
 =(-1)^{j-1}J(t,u)
 =J_m(s_{j+1},t^{(j+1)}).
\]
Since $s_j$ and $s_{j+1}$ correspond to the two
triangles of the quadrilateral between $e_j$ and
$e_{j+1}$, they are adjacent in $\Gamma_m$. Set
\[
 J_m(s_j,s_{j+1})=(-1)^{j-1}J(t,u),
 \qquad
 J_m(s_{j+1},s_j)=-J_m(s_j,s_{j+1}).
\]
Set $J_m$ equal to zero on all remaining oriented edges.

The divergence at each dual vertex corresponding
to a triangle of $A_j$ is unchanged from that
of $(-1)^{j-1}J$, and the divergence at each dual
vertex corresponding to a joining triangle is zero.
Moreover,
\[
 \sum_{t\in U_{\rm in}}\Div J_m(t)=1,
 \qquad
 \sum_{t\in U_{\rm out}}\Div J_m(t)=-1.
\]
Thus $J_m$ is a unit flow from $U_{\rm in}$
to $U_{\rm out}$. The three-edge dual paths
$t^{(j)},s_j,s_{j+1},t^{(j+1)}$
are pairwise edge-disjoint. By the definition of $J_m$,
\[
 \En(J_m)\le 3m\En(J).
\]

Independently color each vertex of $T_m$ open
with probability $1/2$ and closed otherwise.
Let $K$ be the number of copies among $A_1,\ldots,A_m$
that contain at least one monochromatic essential cycle. Then
\[
 \E K=mP_{\rm any}(A).
\]
In each such copy, choose the first monochromatic
essential cycle in a fixed ordering of its essential
cycles independent of the coloring.
Reversing all vertex colors in a copy leaves the
chosen cycle unchanged but reverses its color.
Thus, conditional on the set of copies containing
monochromatic essential cycles, the colors of the
chosen cycles are independent and uniform on
$\{0,1\}$, by independence and color symmetry.

Order the chosen cycles from inside to outside.
The conditional expected number of consecutive
pairs of different colors is $\max\{K-1,0\}/2$.
Each such pair is separated by an occupied cycle
of $\Gamma_m$ lying in the annulus between them.
These occupied cycles are distinct because the
interiors of these annuli are disjoint.

Let $N_m$ be the number of occupied cycles of
$\Gamma_m$ disjoint from $U_{\rm in}\cup U_{\rm out}$
and separating $U_{\rm in}$ from $U_{\rm out}$
on the sphere. By \eqref{flux},
\[
 \begin{aligned}
 mP_{\rm any}(A)-1
 &=\E K-1\\
 &\le \E\max\{K-1,0\}\\
 &\le 2\E N_m\\
 &\le \En(J_m)\\
 &\le 3m\En(J).
 \end{aligned}
\]
Dividing by $m$ and letting $m\to\infty$ gives
the first bound. The second bound follows from \eqref{route}
by choosing, according to Thomson's principle
\cite[Chapter~2]{LP}, a unit flow $\theta$ on $A$
with $\En(\theta)=R(A)$.
\end{proof}
\section{Finite networks at density one half}\label{sec:fair}
We first use the dual estimate in \eqref{stack} to allow
arbitrary edges to be deleted from a plane graph. Then, for nonadjacent terminals, we add an edge joining them
to turn each simple terminal path into a cycle.
Neither operation requires a bound on the degrees.

\subsection{Separating cycles in a subgraph}\label{sec:sixblocks}
Let $H$ be a finite simple plane graph and $z$ a point off the graph.
Give its oriented edges antisymmetric real increments $\alpha(uv)$.
Assume that their sum along a counterclockwise cycle of $H$ equals
one when it surrounds $z$ and zero otherwise. We call this sum the
period of the cycle. 

\begin{lemma}\label{lem:sixblocks}
At density one half the probability that $H$ contains a monochromatic
cycle in $H$ surrounding $z$ is at most
$15\sum_{e\in E(H)}|\alpha(e)|^2$. Consequently, at any density
$q\le1/2$ of a specified color,
\begin{equation}\label{eq:sixblocks}
 \Prob_q(\text{a cycle of the specified color in }H\text{ surrounds }z)
     \le 15\sum_{e\in E(H)}|\alpha(e)|^2 .
\end{equation}
\end{lemma}
\begin{proof}
The second assertion follows by monotonicity for the specified color.
A two-connected block of $H$ is a maximal
two-connected subgraph of $H$.
Every cycle of $H$ lies in exactly one such block. Distinct two-connected blocks of $H$ share at most
one vertex and hence have disjoint edge sets. By the union bound, it suffices to prove
the estimate for each block $B$ containing a cycle
that surrounds $z$.

Since $B$ is two-connected, the boundary of each
face of $B$ is a cycle \cite[Proposition~4.2.6]{Diestel}. Since $B$ contains a cycle surrounding $z$,
the face of $B$ containing $z$ is bounded. Orient the boundary cycles of the
bounded faces counterclockwise and that of the
unbounded face clockwise. By the hypothesis on
$\alpha$, the period is $1$ for the boundary of
the face containing $z$, $-1$ for the boundary
of the unbounded face, and $0$ for all other
face boundaries. Let
\[
 E_B=\sum_{e\in E(B)}|\alpha(e)|^2.
\]

\smallskip
\noindent\textit{Extending the increments.}
Let $u_1,\ldots,u_k$ be the vertices of the boundary
cycle of a face of $B$, listed in the orientation
specified above. Set $u_{k+1}=u_1$ and
$a_i=\alpha(u_i u_{i+1})$ for $1\le i\le k$.

Inside the face, add a cycle with new vertices
$v_1,w_1,v_2,w_2,\ldots,v_k,w_k$ in this cyclic order,
and set $v_{k+1}=v_1$.
For each $1\le i\le k$, add the edges
$u_iv_i$, $u_iw_i$, and $u_{i+1}w_i$.
The region between the two cycles is thus
triangulated by the triangles
\[
 u_iu_{i+1}w_i,\qquad
 u_iv_iw_i,\qquad
 u_{i+1}w_iv_{i+1},
 \qquad 1\le i\le k.
\]
Extend $\alpha$ to the new oriented edges by setting
\[
\begin{aligned}
 \alpha(u_iv_i)&=0,\\
 \alpha(u_iw_i)
 =\alpha(w_iu_{i+1})
 =\alpha(v_iw_i)
 =\alpha(w_iv_{i+1})&=\frac{a_i}{2},
\end{aligned}
\]
with the values on oppositely oriented edges
determined by antisymmetry.
The construction is illustrated in
Figure~\ref{fig:increments}.

\begin{center}
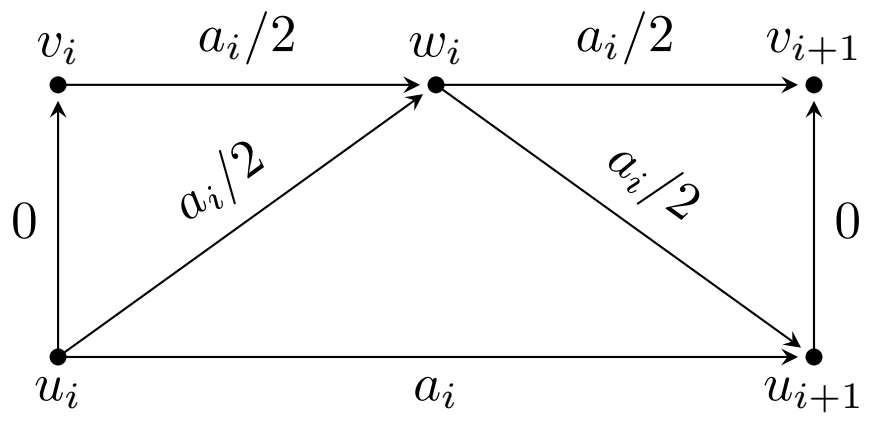

\begin{tikzpicture}[
    >=stealth,
    every node/.style={font=\small}
]
 \coordinate (ui)  at (0,0);
 \coordinate (uip) at (5,0);
 \coordinate (vi)  at (0,1.8);
 \coordinate (wi)  at (2.5,1.8);
 \coordinate (vip) at (5,1.8);

 \draw[->,shorten >=3pt]
 (ui) -- node[below] {$a_i$} (uip);

 \draw[->,shorten >=3pt]
 (ui) -- node[left] {$0$} (vi);
 \draw[->,shorten >=3pt]
 (uip) -- node[right] {$0$} (vip);

 \draw[->,shorten >=3pt]
 (ui) -- node[midway,above,sloped] {$a_i/2$} (wi);
 \draw[->,shorten >=3pt]
 (wi) -- node[midway,above,sloped] {$a_i/2$} (uip);

 \draw[->,shorten >=3pt]
 (vi) -- node[above] {$a_i/2$} (wi);
 \draw[->,shorten >=3pt]
 (wi) -- node[above] {$a_i/2$} (vip);

 \foreach \p in {ui,uip,vi,wi,vip}
   \fill (\p) circle (1.6pt);

 \node[below] at (ui) {$u_i$};
 \node[below] at (uip) {$u_{i+1}$};
 \node[above] at (vi) {$v_i$};
 \node[above] at (wi) {$w_i$};
 \node[above] at (vip) {$v_{i+1}$};
\end{tikzpicture}
\captionsetup{hypcap=false}
\captionof{figure}{Extension of the increments
to the newly added edges.}
\label{fig:increments}
\end{center}

The sum of $\alpha$ along the boundary of each
new triangle is zero. The period of the new cycle is
\[
 \sum_{i=1}^k
 \bigl(\alpha(v_iw_i)+\alpha(w_iv_{i+1})\bigr)
 =\sum_{i=1}^k a_i,
\]
which equals the period of the original boundary cycle.
The sum of $|\alpha(e)|^2$ over all newly added edges is
\[
 \sum_{i=1}^k 4\left(\frac{a_i}{2}\right)^2
 =\sum_{i=1}^k a_i^2,
\]
and the corresponding sum over the edges of the
new cycle is
\[
 \sum_{i=1}^k 2\left(\frac{a_i}{2}\right)^2
 =\frac12\sum_{i=1}^k a_i^2.
\]

Identify the plane with the sphere minus $\infty$.
Let $F_z$ and $F_\infty$ be the faces of $B$
containing $z$ and $\infty$, respectively.
In each of these two faces, apply the preceding
construction once, leaving an untriangulated disk
containing $z$ or $\infty$, respectively.
For an integer $j\ge1$, apply the construction
$j$ times in every other face, each time to the
boundary of the remaining untriangulated disk.

Every face of the resulting graph containing neither
$z$ nor $\infty$ has a boundary cycle of period zero.
If its boundary has more than three vertices,
choose three consecutive boundary vertices
$x,v,y$ such that
$\alpha(xv)\alpha(vy)\le0$.
Such vertices exist because the period is zero.
Add the diagonal $xy$ inside the disk and set
\[
 \alpha(xy)=\alpha(xv)+\alpha(vy).
\]
Then the sum of $\alpha$ along the boundary of
the triangle $xvy$ is zero, and
\[
 |\alpha(xy)|
 \le\max\{|\alpha(xv)|,|\alpha(vy)|\}.
\]
The boundary of the remaining untriangulated disk
still has period zero.
Repeat this procedure until every face other than
the two containing $z$ and $\infty$, respectively,
is a triangle.
Each added diagonal joins two nonadjacent vertices,
so no parallel edges are introduced.

If the original boundary cycle has length $k$,
then after $j$ applications of the preceding
construction its length is $k2^j$, and the absolute
value of $\alpha$ on each boundary edge is at most
$2^{-j}\max_{1\le i\le k}|a_i|$.
The same bound holds on every added diagonal.
Since fewer than $k2^j$ diagonals are added,
the sum of $|\alpha(e)|^2$ over these diagonals
is at most
\[
 k2^j\left(2^{-j}\max_{1\le i\le k}|a_i|\right)^2
 =k2^{-j}\max_{1\le i\le k}|a_i|^2
 =o(1)
\]
as $j\to\infty$.
Denote the resulting triangulated annulus by $A_j$.

For a face of $B$ with original boundary increments
$a_1,\ldots,a_k$, the sum of $|\alpha(e)|^2$ over
the edges added by the repeated construction is
at most
\[
 \sum_{r=0}^{j-1}2^{-r}\sum_{i=1}^k a_i^2
 \le 2\sum_{i=1}^k a_i^2.
\]
Since $B$ has finitely many faces, the sum of
$|\alpha(e)|^2$ over all added diagonals is $o(1)$
as $j\to\infty$.
Since each edge of $B$ belongs to the boundaries
of exactly two faces, we have
\[
 \sum_{e\in E(A_j)}|\alpha(e)|^2
 \le E_B+4E_B+o(1)=5E_B+o(1).
\]

Add two new vertices $v_z$ and $v_\infty$ in the
complementary regions of $A_j$ containing $z$ and
$\infty$, respectively, and join each new vertex by an edge to every vertex
of the corresponding boundary cycle.
Let $T_j$ be the resulting sphere triangulation
and $\Gamma_j$ its dual graph.
Let $U_z$ and $U_\infty$ be the sets of vertices
of $\Gamma_j$ corresponding to triangles containing
$v_z$ and $v_\infty$, respectively.

For each edge $xy$ of $A_j$, let $t$ and $u$
be the vertices of $\Gamma_j$ corresponding to the
triangles of $T_j$ on the left and right of $xy$,
respectively. Define
\[
 J_j(t,u)=\alpha(xy),\qquad
 J_j(u,t)=-\alpha(xy).
\]
Set $J_j$ equal to zero on all remaining oriented
edges of $\Gamma_j$.

Since the sum of $\alpha$ along the boundary of
each triangle of $A_j$ is zero, we have
\[
 \Div J_j(t)=0
 \quad\text{for all }
 t\in V(\Gamma_j)\setminus(U_z\cup U_\infty).
\]
Since the boundary cycles of the complementary
regions containing $z$ and $\infty$ have periods
$1$ and $-1$, respectively, we have
\[
 \sum_{t\in U_z}\Div J_j(t)=1,\qquad
 \sum_{t\in U_\infty}\Div J_j(t)=-1.
\]
Thus $J_j$ is a unit flow from $U_z$ to $U_\infty$,
with
\[
 \En(J_j)=\sum_{e\in E(A_j)}|\alpha(e)|^2
 \le 5E_B+o(1).
\]

All old vertices are strictly inside the annulus. Give the new
vertices independent fair colors. Any cycle of $B$ surrounding $z$ is an essential cycle of the
constructed annulus, so \eqref{stack} gives the bound
$3(5E_B+o(1))$. Take $j\to\infty$ and sum over the blocks.
\end{proof}

\subsection{Two forced terminals}

\begin{lemma}\label{lem:terminal-fair}
Let $H$ be a finite simple plane graph with distinct
terminals $x,y$ on a common face. Then
\[
 r_{1/2}(H)\le30\mathcal C_2(H).
\]
\end{lemma}
\begin{proof}
If $x$ and $y$ belong to different connected components
of $H$, then $r_{1/2}(H)=0$.
If $x\sim_H y$, then $\mathcal C_2(H)\ge1$.
Thus we may assume that $x$ and $y$ belong to the
same connected component of $H$ and are nonadjacent. 

Let $H'$ be the union of all simple terminal paths
in $H$. Then
\[
 r_{1/2}(H')=r_{1/2}(H),\qquad
 \mathcal C_2(H')\le\mathcal C_2(H),
\]
where the inequality follows directly from the
definition of $\mathcal C_2$.

Add an edge $xy$ in a common face of $H'$ and
denote the resulting plane graph by $H^+$.
Each simple terminal path in $H'$ together with
the added edge forms a cycle of $H^+$.
Since these cycles all contain the edge $xy$,
they lie in the same two-connected block of $H^+$.
Their union is $H^+$, so $H^+$ is two-connected.

Take a minimizing $f$ for $\mathcal C_2(H')$.
Define $\alpha$ on the oriented edges of $H^+$ by
\[
 \alpha(uv)=
 \begin{cases}
 f(v)-f(u), & \text{if }uv\text{ is an oriented edge of }H',\\
 0, & \text{if }uv=xy\text{ or }uv=yx.
 \end{cases}
\]
Then $\alpha(uv)=-\alpha(vu)$.
Orient the boundary of each bounded face of $H^+$
counterclockwise and that of the unbounded face
clockwise. The sum of the increments along each
oriented face boundary is zero, except for the
two faces incident to $xy$, for which the sums
are $1$ and $-1$.

Choose points $z$ and $w$ in the faces of $H^+$
with periods $1$ and $-1$, respectively.
Identify the sphere minus $w$ with the plane
by an orientation-preserving homeomorphism.
For any counterclockwise cycle $C$ of $H^+$,
the sum of $\alpha$ along $C$ equals the sum
of the periods of the faces inside $C$, since
the contributions of interior edges cancel.
This sum is $1$ if $C$ surrounds $z$ and $0$
otherwise. Thus $\alpha$ satisfies the hypothesis
of Lemma~\ref{lem:sixblocks}.

Color all vertices of $H^+$ independently and fairly, including the terminals.
Their colors agree with probability $1/2$. Conditional on both $x$ and $y$ being open, the
probability of an open terminal path in $H'$ is
$r_{1/2}(H')=r_{1/2}(H)$ by definition.
By color symmetry, conditional on both $x$ and $y$
being closed, the probability of a closed terminal
path in $H'$ is also $r_{1/2}(H)$.
Any such simple path together with the added edge $xy$ forms a cycle
of $H^+$ with period of absolute value one and hence surrounds $z$. Lemma~\ref{lem:sixblocks} now gives
$r_{1/2}(H)/2\le15\mathcal C_2(H)$.
\end{proof}

\begin{figure}[htbp]
\centering
\begin{tikzpicture}[x=.86cm,y=.57cm,font=\small]
\foreach \j in {0,1,2}{
 \filldraw[fill=light,draw=ink] (4*\j,0) rectangle (4*\j+2.5,4);
 \node[ink] at (4*\j+1.25,3.2) {$H$};
 \draw[very thick,accent] (4*\j,1.25)--(4*\j+.65,1.72)--(4*\j+1.47,.85)--(4*\j+2.5,1.5);
}
\foreach \x in {3.25,7.25}{

 \foreach \y in {0,1.35,2.65,4}{
  \draw[ink!45] (\x-.75,\y)--(\x+.75,\y);
  \fill[ink] (\x,\y) circle(1.6pt);}
 \draw[accent,very thick] (\x-.75,1.5)--(\x,1.35)--(\x+.75,1.25);
 \fill[accent] (\x,1.35) circle(2.3pt);}
\end{tikzpicture}

\caption{Three copies of the rectangle with four
port intervals on each side. The highlighted paths
are joined through two active vertices of the same
index at the interfaces. For clarity, only one edge
from each port interval to its corresponding new
vertex is shown.}\label{fig:ports}
\end{figure}
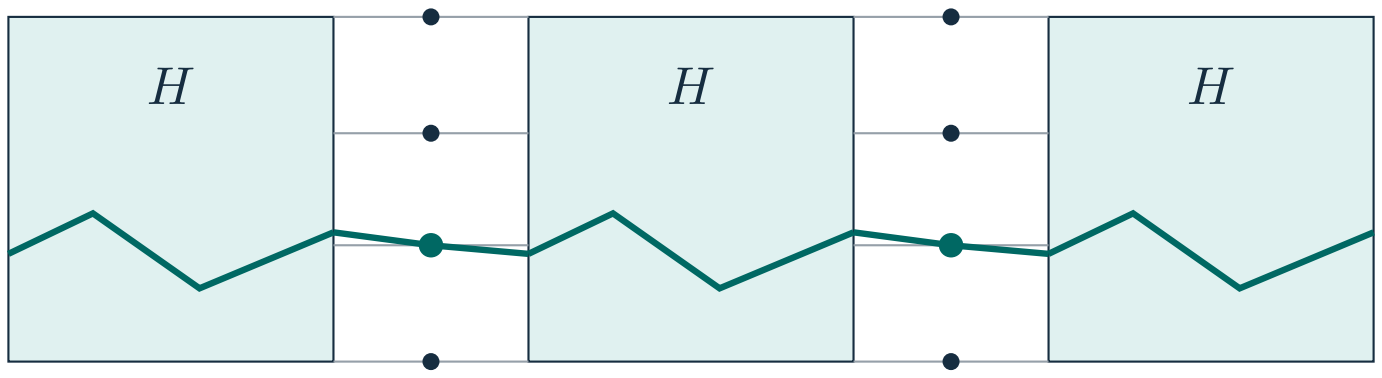

\begin{lemma}\label{lem:fairgap}
For every finite $K$ there is $\eta(K)>0$ such that
\[
    r_{1/2}(H)\le 1-\eta(K)
\]
whenever $H$ is a finite simple plane graph with distinct cofacial
terminals $x,y$, no edge $xy$, and $\mathcal C_2(H)\le K$.
\end{lemma}
\begin{proof}
Suppose that a sequence of such graphs has $r_{1/2}(H)\to1$.
View $H$ as embedded in the sphere and draw a
temporary edge $xy$ in a common face of $H$.
Choose disjoint small closed disks $D_x,D_y$
around $x,y$, respectively, so that the boundary
of each disk meets each edge incident to its
terminal exactly once and meets no other edge.
Removing the interiors of these two disks from
the sphere leaves an annulus.

Cut the annulus along the portion of the temporary
edge $xy$ between its two boundary circles.
Identify the resulting disk with a rectangle,
with the cut-open boundary circles as its left
and right sides and the two copies of the cut
as its top and bottom sides.

The intersections of the edges of $H$ with
$\partial D_x$ and $\partial D_y$ are called ports.
Since $xy\notin E(H)$, each port is joined by
a half-edge to a nonterminal vertex of $H$.
All nonterminal vertices lie in the interior
of the rectangle. Ports carry no random variables.

A connection between two port intervals on opposite
sides of the rectangle is a path joining them
whose nonterminal vertices are all active.
A connection between the full left and right sides
exists if and only if $H$ contains a terminal path
whose nonterminal vertices are all active.
By definition, this event has probability $r_{1/2}(H)$.

Order the ports on each side of the rectangle
from top to bottom. A port interval is a set
of consecutive ports on one side.
Let $A=\{a_1,\ldots,a_n\}$ be a port interval
on the left side, with its ports listed from
top to bottom, and let $B$ be a port interval
on the right side.
For a subset $S$ of $A$, let $F(S)$ be the event
that there is no connection between $S$ and $B$.
Suppose that $\Prob_{1/2}(F(A))=\delta\to0$.

We show that $A$ can be partitioned into two
nonempty intervals $A_1,A_2$ such that
\[
 \Prob_{1/2}(F(A_1))\to0,\qquad
 \Prob_{1/2}(F(A_2))\to0.
\]

Choose the smallest $i$ such that
\[
 \Prob_{1/2}(F(\{a_1,\ldots,a_i\}))
 \le\sqrt{\delta}.
\]
Set $A_1=\{a_1,\ldots,a_i\}$ and
$A_2=A\setminus A_1$.
Let $v$ be the nonterminal vertex joined to $a_i$.
If $F(A_1\setminus\{a_i\})$ occurs and $v$ is
inactive, then $F(A_1)$ occurs.
By positive association of decreasing events,
\[
 \Prob_{1/2}(F(A_1))
 \ge \frac12
 \Prob_{1/2}(F(A_1\setminus\{a_i\}))
 >\frac{\sqrt{\delta}}2.
\]

Since $F(A)=F(A_1)\cap F(A_2)$, positive
association also gives
\[
 \delta\ge
 \Prob_{1/2}(F(A_1))\Prob_{1/2}(F(A_2)).
\]
Consequently,
\[
 \Prob_{1/2}(F(A_1))\le\sqrt{\delta},
 \qquad
 \Prob_{1/2}(F(A_2))\le2\sqrt{\delta}.
\]
Both $A_1$ and $A_2$ are nonempty for sufficiently
small $\delta$, since their failure probabilities
tend to zero.

Apply the same argument with the two sides
interchanged to partition $B$ into two consecutive
intervals $B_1,B_2$, listed from top to bottom,
each connecting to $A_1$ with probability
tending to one.

For $i,j\in\{1,2\}$, let $p_{ij}$ be the probability
that $A_i$ does not connect to $B_j$.
Then $p_{11},p_{12}\to0$.
By positive association,
\[
 p_{21}p_{22}
 \le \Prob_{1/2}(A_2\text{ does not connect to }B)
 \le 2\sqrt{\delta}.
\]
Hence
\[
 \min\{p_{21},p_{22}\}\le(2\sqrt{\delta})^{1/2}.
\]

If $p_{22}\le(2\sqrt{\delta})^{1/2}$, the connections
$A_1$--$B_1$ and $A_2$--$B_2$ occur simultaneously
with probability tending to one.
Otherwise, the connections $A_1$--$B_2$ and
$A_2$--$B_1$ occur simultaneously with probability
tending to one.
Since their endpoints alternate along the boundary
of the rectangle, the two paths must meet at an
active nonterminal vertex.
Their union therefore also contains connections
$A_1$--$B_1$ and $A_2$--$B_2$.

Repeating this argument for each pair of intervals,
we obtain, for every fixed $k=2^\ell$, partitions
$A_1,\ldots,A_k$ and $B_1,\ldots,B_k$, ordered from
top to bottom, such that all connections
$A_i$--$B_i$, $1\le i\le k$, occur simultaneously
with probability tending to one.

Fix an integer $m\ge2$ and a power of two $k$.
Place $m$ copies of the rectangle in a row,
as in Figure~\ref{fig:ports}, reflecting each
even-numbered copy across a vertical line.

For $1\le i<m$, place $k$ new vertices
$v_{i,1},\ldots,v_{i,k}$ between copies $i$ and
$i+1$, ordered from top to bottom.
Replace all ports in the $j$th intervals on
the two facing sides by $v_{i,j}$.
Place terminals $s$ and $t$ to the left of the
first rectangle and to the right of the last,
respectively, and replace all ports on the
two exterior sides by $s$ and $t$, respectively.

Since the ports assigned to each new vertex
are consecutive on each side, the incident edges
can be drawn without crossings in the gaps
between the rectangles and at the two ends.
Delete any parallel edges and denote the resulting
finite simple plane graph with terminals $s,t$
by $H_{m,k}$.
The rays extending left from $s$ and right from
$t$ meet the graph only at their starting points.
Thus $s$ and $t$ lie on the boundary of the
unbounded face of $H_{m,k}$.

Let $f$ be a minimizer for $\mathcal C_2(H)$.
On the nonterminal vertices of the $i$th copy,
define
\[
 g(v)=
 \begin{cases}
 (i-1+f(v))/m, & i\text{ odd},\\
 (i-f(v))/m,   & i\text{ even}.
 \end{cases}
\]
Set
\[
 g(s)=0,\qquad g(t)=1,\qquad
 g(v_{i,j})=\frac{i}{m}.
\]
The absolute difference of $g$ along each
edge is $1/m$ times the corresponding
absolute difference of $f$ in $H$.
Hence
\[
 \mathcal C_2(H_{m,k})
 \le \En_{H_{m,k}}(g)
 \le \frac{m}{m^2}\mathcal C_2(H)
 \le \frac{K}{m}.
\]
Since $H_{m,k}$ is a finite simple plane graph
with distinct terminals $s,t$ on the unbounded
face, Lemma~\ref{lem:terminal-fair} gives
\[
 r_{1/2}(H_{m,k})
 \le30\mathcal C_2(H_{m,k})
 \le\frac{30K}{m}.
\]
Choose $m$ so large that $30K/m<1/4$.

Declare $s,t$ active and each remaining vertex
independently active with probability $1/2$.

Let $E$ be the event that, in each of the $m$
rectangles before the ports are replaced, all
$k$ ordered connections exist with their
nonterminal vertices active.
By the preceding argument, $\Prob_{1/2}(E)\to1$.

The event $E$ depends only on the states of the
nonterminal vertices of the original copies
and is independent of the states of the new
vertices $v_{i,j}$.

On $E$, if for some $1\le j\le k$ all vertices
$v_{1,j},\ldots,v_{m-1,j}$ are active, then
$s$ and $t$ are connected by an active path.
For each $j$, this occurs with probability
$2^{-(m-1)}$, independently for different $j$
and independently of $E$.
Therefore
\[
 r_{1/2}(H_{m,k})
 \ge \Prob_{1/2}(E)
 \left[1-(1-2^{-(m-1)})^k\right].
\]
Consequently,
\[
 \liminf r_{1/2}(H_{m,k})
 \ge 1-(1-2^{-(m-1)})^k.
\]
Choose a fixed power of two $k$ sufficiently
large that the right-hand side exceeds $3/4$.
This contradicts $r_{1/2}(H_{m,k})<1/4$
and completes the proof.
\end{proof}

\subsection{Crossing probabilities and effective resistance}\label{sec:quad}\label{sec:rsw}

Let $Q$ be a finite triangulated disk with four
distinct boundary vertices marked as corners.
Denote the four boundary paths between consecutive
corners in cyclic order by $T,R,B,L$,
including both endpoints of each path. For opposite boundary paths $X,Y$ of $Q$, write
\[
 \Eff^Q(X,Y)=\Eff^Q((X\cap V(Q))\leftrightarrow(Y\cap V(Q))).
\]
We use $\Prob_{1/2}$ on all vertices of $Q$.

\sect{The crossing alternative}
By the Hex lemma~\cite{Gale1979}, at least one of an
open $T$--$B$ crossing and a closed $L$--$R$ crossing occurs.
Gale's path-following argument applies to any triangulated
disk with four marked boundary paths.
The two crossings cannot coexist, since any
$T$--$B$ path intersects every $L$--$R$ path.

\sect{A potential transverse to the flow}
Add two new vertices $x,y$ outside $Q$ and
cone $L$ to $x$ and $R$ to $y$ without crossings.
Denote the resulting plane graph with terminals
$x,y$ by $H$.
The terminals are nonadjacent and lie on the
boundary of the unbounded face.
By color symmetry, $r_{1/2}(H)$ equals the
probability of a closed $L$--$R$ crossing in $Q$.

Let $\theta$ be a unit flow from $T$ to $B$ of energy $E$, and
suppose that every endpoint of an edge $uv$ with $\theta(u,v)\ne0$
has degree at most $D$ in $Q$. We claim that
\begin{equation}\label{eq:transverse}
       \mathcal C_2(H)\le M_D E,
       \qquad M_D=4D^2(1+2D).
\end{equation}
For this construction start again from $Q$. Cone $T$ and $B$ to new vertices
$a$ and $b$, respectively, in the exterior of $Q$ without crossings. Extend $\theta$ to a flow $\widehat\theta$ from $a$ to $b$
by setting $\widehat\theta(a,v)=\Div\theta(v)$ for
$v\in T\cap V(Q)$ and $\widehat\theta(b,v)=\Div\theta(v)$
for $v\in B\cap V(Q)$, with the reverse values
given by antisymmetry. By Cauchy--Schwarz at the boundary vertices,
and since each edge of $Q$ is counted at most
twice, the added edges contribute at most $2DE$
to the energy. Hence
$\En(\widehat\theta)\le(1+2D)E$. Add the exterior edge $ba$ carrying
one unit back to $a$. Denote the resulting plane graph by $Q^+$. This splits the exterior into two faces
$F_L,F_R$ incident to the entire paths $L,R$, respectively.

Denote the resulting flow on $Q^+$ by $\theta^+$.
Its divergence is zero at every vertex of $Q^+$.
For each oriented edge $uv$ of $Q^+$, assign
$\theta^+(u,v)$ to its dual edge directed from
the face on the left of $uv$ to the face on
its right, and the negative value to the reverse
direction.
The sum of these values along any simple dual
cycle equals, up to sign, the sum of the
divergences at the enclosed vertices, and is
therefore zero.
Thus the sum along a dual path depends only
on its endpoints and defines a potential $g$
on the faces of $Q^+$.
Since $\theta^+(b,a)=1$, we have
$|g(F_L)-g(F_R)|=1$.
Changing the sign of $g$ if necessary and adding
a constant, we obtain $g(F_L)=0$ and $g(F_R)=1$.

For each $v\in V(Q)$, choose a face $F(v)$
of $Q^+$ incident to $v$, with $F(v)=F_L$
if $v\in L\cap V(Q)$ and $F(v)=F_R$
if $v\in R\cap V(Q)$.
Set $u(v)=g(F(v))$. Put
$u(x)=0$ and $u(y)=1$. The values of $u$ at the two endpoints of
each new edge of $H$ are equal, so these
edges contribute zero to the energy.

For each $v\in V(Q)$ and each face $F$ of $Q^+$
incident to $v$, if any flow value on an edge incident to $v$
is nonzero, then $\deg_Q(v)\le D$ and
$\deg_{Q^+}(v)\le D+1$.
In this case, we can pass from $F(v)$ to $F$ through consecutive
faces incident to $v$, crossing at most $\deg_{Q^+}(v)-1\le D$
distinct edges. None of these edges is $ba$.
By Cauchy--Schwarz,
\[
 |u(v)-g(F)|^2
 \le D\sum_{e\ni v}\widehat\theta(e)^2,
\]
where the sum runs over the edges of $Q^+$ incident to $v$.
If all flow values on edges incident to $v$ are zero,
then $u(v)=g(F)$ and the inequality holds as well.

For each edge $vw$ of $Q$, choose a face $F$
of $Q^+$ incident to that edge. Since
\[
 |u(v)-u(w)|^2
 \le 2|u(v)-g(F)|^2+2|u(w)-g(F)|^2,
\]
the preceding estimate gives
\[
\begin{aligned}
 \En_H(u)
 &=\sum_{vw\in E(Q)}|u(v)-u(w)|^2\\
 &\le 2D\sum_{v\in V(Q)}\deg_Q(v)
             \sum_{e\ni v}\widehat\theta(e)^2\\
 &\le 2D^2\sum_{v\in V(Q)}
             \sum_{e\ni v}\widehat\theta(e)^2\\
 &\le 4D^2\En(\widehat\theta).
\end{aligned}
\]
The last two inequalities use that $\deg_Q(v)\le D$
whenever the inner sum is nonzero, and that each
edge is counted at most twice, respectively.
This proves \eqref{eq:transverse}.

\begin{proposition}\label{prop:quad}
If $Q$ has maximum degree at most $\Delta$, then
\begin{equation}\label{quad}
 \Prob_{1/2}(\text{no open }T\text{--}B\text{ crossing})
 \le C_\Delta\Eff^Q(T,B),\qquad C_D=30M_D.
\end{equation}
\end{proposition}
\begin{proof}
Lemma~\ref{lem:terminal-fair} and \eqref{eq:transverse} give
\begin{equation}\label{eq:support}
 \Prob_{1/2}(\text{closed }L\text{--}R\text{ crossing})
       \le 30\mathcal C_2(H)\le C_D E .
\end{equation}
Use a minimizing unit flow and the crossing alternative.
\end{proof}

\begin{proposition}\label{prop:rsw}
For every $K,\Delta<\infty$ there exists $c(K,\Delta)>0$ such
that if $Q$ has maximum degree at most $\Delta$ and
$\Eff^Q(T,B)\le K$, then the probability of an open $T$--$B$
crossing is at least $c(K,\Delta)$. If also $\Eff^Q(L,R)\le K$,
this probability is at most $1-c(K,\Delta)$.
\end{proposition}
\begin{proof}
By \eqref{eq:transverse}, $\mathcal C_2(H)\le M_\Delta K$.
Lemma~\ref{lem:fairgap} bounds the probability of a closed
$L$--$R$ crossing by $1-\eta(M_\Delta K)$. The crossing
alternative gives the lower bound. Interchange the directions
and colors for the upper bound.
\end{proof}

\section{Random walk and the fair parameter}\label{sec:trans}
We prove Theorem~\ref{thm:iff}. In the transient case we choose a unit flow of finite energy. Its energy outside the disks of an exhaustion tends to zero. The annular estimate then makes a surrounding monochromatic cycle unlikely. In the recurrent case we explore one cluster in a finite set and use a two-terminal estimate to bound the probability that two given vertices belong to distinct infinite clusters. Only the transient case needs a uniform degree bound.

\subsection{The transient case}
Fix a root~$o$. We shall use the following construction even when degrees are unbounded. Given a finite connected vertex set~$S$ containing~$o$, let~$P$ be the union of the closed triangles incident with~$S$. Form the sum of their boundaries modulo two. Each edge with an endpoint in~$S$ occurs twice. Each surviving edge belongs to just one selected triangle, so its endpoints are exterior neighbors of~$S$.

The surviving edges have even degree at every vertex, since each triangle contributes an even degree there. Successively removing simple cycles therefore exhausts these edges. To see that some such cycle surrounds~$o$, start an arc in the interior of a triangle very near~$o$, and end it outside a large disk containing~$P$. Take the arc transverse to the edges and disjoint from the vertices. Membership in~$P$ changes exactly at crossings of the surviving edges, so their total crossing count is odd. One of the simple cycles has odd crossing count. It encloses~$o$, since a neighborhood of~$o$ lies in~$P$ and avoids the surviving edges. Connectedness and disjointness from that cycle put all of~$S$ inside it.

For the first cycle use the ball of radius one about~$o$. At step~$j$ take the union of the ball of radius~$j$ and all vertices on or inside the preceding cycle. This is a finite connected set, since the closed disk bounded by the cycle is compact and triangulated. The resulting cycles~$C_j$ are disjoint and strictly nested, and their interiors exhaust~$G$.

\sect{The energy outside a cycle}
Let~$S_j$ be the vertices on and inside~$C_j$, and let~$A_{j,k}$ be the finite annulus between~$C_j$ and~$C_k$ for~$k>j$. Suppose now that~$G$ is transient and~$\Delta(G)<\infty$. The finite-energy criterion~\cite[Theorem~2.11]{LP} gives a unit flow~$\theta$ from~$o$ to infinity with finite energy. Write~$e_j$ for the energy of~$\theta$ on the edges on or outside~$C_j$. The exhaustion gives~$e_j\downarrow0$. Restrict~$\theta$ to the edges of~$A_{j,k}$ and wire its two boundaries separately. Every interior vertex retains all its incident edges and has divergence zero. An edge leaving~$S_j$ has its inner endpoint on~$C_j$ and cannot run past~$C_k$ without meeting it. Thus the divergence at the inner wired vertex is
\begin{equation*}
 \sum_{\substack{u\in S_j,\,v\notin S_j\\u\sim_G v}}\theta(u,v)
 =\sum_{u\in S_j}\Div\theta(u)=1\,.
\end{equation*}
The outer vertex has divergence~$-1$ by antisymmetry. Discarding loops cannot increase energy, so Thomson's principle gives~$R(A_{j,k})\le e_j$ for every~$k>j$.

Let~$\mathcal I$ be the union of all infinite open clusters and take the distance to the empty set to be infinite. On the event~$\{d_G(S_j,\mathcal I)>1\}$, adjoin to~$S_j$ every open cluster meeting~$S_j$ or having a vertex adjacent to~$S_j$. Only finitely many clusters are added and each is finite. The resulting connected set has only closed exterior neighbors. Applying the boundary argument to this set gives a closed cycle of~$G$ strictly outside~$C_j$ surrounding it. This finite cycle lies strictly inside some later~$C_k$.

For fixed~$j$, a closed essential cycle in~$A_{j,k}$ remains essential when~$k$ increases. The cycle just constructed is essential for all sufficiently large~$k$. Continuity from below and Proposition~\ref{prop:ann} give
\begin{equation}\label{eq:tail}
 \Prob_{1/2}\big(d_G(S_j,\mathcal I)>1\big)
 \le \lim_{k\to\infty} P_{\rm any}(A_{j,k})
 \le 12\Delta(G)^2 e_j\,.
\end{equation}
Since~$\{\mathcal I=\varnothing\}$ is contained in the event on the left for every~$j$, it has probability zero. The graph is infinite, locally finite and planar. The product law has a trivial tail by Kolmogorov's zero--one law, is positively associated by Harris's inequality and at density~$1/2$ has the same law as its color reversal. Thus~\cite[Theorem~1]{GHZ} excludes a finite positive number of infinite open clusters. There are almost surely infinitely many, and color symmetry gives the same conclusion simultaneously for closed clusters.

\subsection{The recurrent case and a two-cluster estimate}\label{sec:pair}
We impose no upper bound on the degrees in this subsection. For a vertex~$x$, let~$K(x)$ be its open cluster, with~$K(x)=\varnothing$ if~$x$ is closed. Write~$D_{x,y}$ for the event that~$K(x)$ and~$K(y)$ are distinct and both infinite. We use the Dirichlet energy~$\En_G$ and capacity~$\operatorname{cap}_G$ defined in Section~\ref{sec:half}.

\begin{proposition}\label{prop:pair}
For every disk triangulation~$G$ and every finite connected vertex set~$S$ containing~$x$ and~$y$,
\begin{equation}\label{eq:pair}
              \Prob_{1/2}(D_{x,y})\le 30\operatorname{cap}_G(S)\,.
\end{equation}
\end{proposition}
\begin{proof}
Fix a finitely supported test~$f$ equal to one on~$S$ before revealing any colors. We may clip it to~$[0,1]$, since clipping can only decrease its energy. We shall use the exposed cluster to draw the auxiliary graph, while retaining the values of~$f$ on the unexposed sites for the energy estimate.

Choose a finite~$F\supseteq\operatorname{supp} f$ with nonempty connected complement~$O$. Indeed, take a cycle of~$G$ from the exhaustion above strictly enclosing the support and let~$F$ consist of the vertices strictly inside it. The cycle lies in~$O$. Every exterior vertex can reach the cycle in~$O$ by following a path towards the interior up to its first hit of the cycle. We have~$S\subseteq F$ and~$f|_O=0$.

\smallskip
\noindent\textit{Exposing the first cluster.}
Explore the open cluster~$C_x$ of~$x$ in~$G[F]$. For each fixed candidate~$C\subseteq F$ put
\begin{equation*}
 A_C=\{C_x=C\},\qquad
 U_C=F\setminus(S\cup C\cup\bd C)\,,
\end{equation*}
where~$\bd\varnothing=\varnothing$. Let~$B_C$ be the event that a path from~$S$ to~$O$ has all its internal vertices in~$U_C$ and open. Its endpoints may have either color.

The event~$A_C$ is determined by the colors off~$U_C$. For a nonempty candidate containing~$x$ and connected in~$G[F]$, it requires precisely that~$C$ be open and~$F\cap\bd C$ closed. An impossible candidate gives the empty event, and~$C_x=\varnothing$ means that~$x\in S$ is closed. Since~$B_C$ depends only on the colors in~$U_C$, independence gives
\begin{equation}\label{eq:pair-ind}
 \Prob_{1/2}(A_C\cap B_C)=\Prob_{1/2}(A_C)\Prob_{1/2}(B_C)\,.
\end{equation}

Let~$\mathcal A$ consist of the candidates for which~$S\cup C$ is connected and has an edge to~$O$. On~$D_{x,y}$ an open path from~$x$ to its first exit from~$F$ shows that~$C_x\in\mathcal A$. The cluster~$K(y)$ avoids both~$C_x$ and its neighbors, since any open neighbor of~$C_x$ belongs to~$K(x)$. Follow an open path from~$y$ up to its first exit from~$F$ and take the segment starting at its last visit to~$S$. This proves~$B_{C_x}$.

\smallskip
\noindent\textit{Putting the terminals on a common face.}
Fix~$C\in\mathcal A$. Form a finite simple graph~$H$ whose vertices are the cells~$S$, $O$ and~$\{u\}$ for~$u\in U_C$. Two distinct cells are adjacent if an edge of~$G$ joins them. Let~$s,t$ correspond to~$S,O$ respectively. A path witnessing~$B_C$ projects to an~$s$--$t$ walk after the endpoint sets are identified. The internal sites retain their independent fair colors, and loop erasure gives a terminal path. This includes a direct edge from~$S$ to~$O$, for which no internal site is required. Forcing the terminals open gives~$\Prob_{1/2}(B_C)\le r_{1/2}(H)$.

To see that~$s,t$ are cofacial in some plane drawing of~$H$, realize~$H+st$ as a minor of~$G$. Use~$S\cup C$ for the branch set of~$s$, use~$O$ for~$t$, and keep the singletons. These sets are connected and disjoint. They witness all the edges of~$H$, and the definition of~$\mathcal A$ supplies the edge~$st$. Only finitely many witnesses are needed. Within each branch set, join their endpoints by finitely many finite paths before contracting. This proves planarity even when~$O$ is infinite. In making this minor we may delete all extra edges created by the larger branch set~$S\cup C$. If~$st$ was added, deleting it leaves both endpoints on the boundary of the face containing its former interior. If it was already present, the terminals are cofacial along that edge.

\smallskip
\noindent\textit{Comparing energies.}
For the energy comparison return to the original cells of~$H$. Give~$s,t$ the values~$1,0$ and give~$\{u\}$ the value~$f(u)$. The terminal order is immaterial, since complementing the potential preserves its energy. Choose one witnessing edge of~$G$ for each edge of~$H$ between its original cells. Distinct edges have distinct witnesses with the same absolute increments. In particular~$S\cup C$ is used only to prove planarity. Imposing the value one on that whole branch set could cost additional energy. With the original cells, the sum over witnesses is a subsum of~$\En_G(f)$. Lemma~\ref{lem:terminal-fair} now gives
\begin{equation*}
 \Prob_{1/2}(B_C)\le r_{1/2}(H)\le 30\mathcal C_2(H)\le30\En_G(f)\,.
\end{equation*}
The two path segments above give~$D_{x,y}\subseteq\bigcup_{C\in\mathcal A}(A_C\cap B_C)$. The events~$A_C$ are disjoint, so their probabilities sum to at most one over this family. Using~\eqref{eq:pair-ind}, we obtain
\begin{equation*}
 \Prob_{1/2}(D_{x,y})
 \le \sum_{C\in\mathcal A}\Prob_{1/2}(A_C)\Prob_{1/2}(B_C)
 \le 30\En_G(f)\,.
\end{equation*}
Taking the infimum proves~\eqref{eq:pair}.
\end{proof}

\begin{proof}[Completion of the proof of Theorem~\ref{thm:iff}]
Suppose that simple random walk is recurrent. The escape probability~$e(o)$ is zero. The resistance and capacity identities of Section~\ref{sec:half}, from~\cite[Chapter~2]{LP}, give~$\operatorname{cap}_G(\{o\})=\deg_G(o)e(o)=0$. Thus there are finitely supported tests~$g$ with~$g(o)=1$ and arbitrarily small energy. For a finite connected set~$S$, fix a path from~$o$ to each vertex of~$S$ and let~$L$ be the largest of their lengths. Along each edge the oscillation of~$g$ is at most~$\sqrt{\En_G(g)}$. Hence~$g\ge 1-L\sqrt{\En_G(g)}>1/2$ on~$S$ for small enough energy. Clipping~$2g$ to~$[0,1]$ gives a test equal to one on~$S$ with energy at most~$4\En_G(g)$. Thus~$\operatorname{cap}_G(S)=0$.

The graph is countable, being the union of finite balls. Any configuration with at least two infinite open clusters admits a pair of vertices in distinct such clusters. For each pair, the vertices of a fixed finite path between them give a set~$S$ of zero capacity. Proposition~\ref{prop:pair} and countability of the vertex pairs show that almost surely there is at most one infinite open cluster. The hypotheses of~\cite[Theorem~1]{GHZ} checked above also hold here, regardless of the degree bound. The dichotomy excludes exactly one. By color symmetry, almost surely neither color has an infinite cluster. Monotonicity in the density now gives~$\pc(G)\ge1/2$.
\end{proof}

\section{Uniform transience and a strict upper bound}\label{sec:geom}
To prove Theorem~\ref{thm:strict}, we first show that at density~$1/2$ the open cluster of a given vertex in a strip of the upper half-plane reaches arbitrarily small heights with uniformly positive probability. This forces the path exploration to have many possible continuations at some bounded depth. By reserving disjoint regions for these continuations we obtain a branching process that still survives below~$1/2$. We then deduce Corollary~\ref{cor:scope}.

Fix~$\Delta(G)\le\Delta$ and~$\Rinf(G)\le R_0<\infty$ throughout the proof of the theorem. All constants may depend on~$\Delta$ and~$R_0$.

\subsection{The geometry of the upper half-plane}
The given embedding is proper, the faces are triangles and the graph is simple. It has one end, since any finite set lies strictly inside a cycle as in Section~\ref{sec:trans}, and every vertex exterior to the cycle can reach it from outside. To check three-connectivity, first reroute a path around one deleted vertex along its cyclic link. Then reroute around the second along its link with the first vertex removed, which is still connected. Thus~$G$ is polyhedral in the sense of~\cite{HN}. The degree and codegree bounds and the unit conductances give bounded local geometry, and the escape probability at each vertex is at least~$1/(\Delta R_0)$.

By the circle packing theorems of He and Schramm~\cite{HS,HN}, in the form given in~\cite[Theorems~2.6 and~2.7]{HN}, this transient triangulation admits a double circle packing in the disk. For its primal disks we use the lower bound of Hutchcroft and Nachmias~\cite[Proposition~4.16]{HN} and their upper bound from the ring lemma~\cite[before~(4.2) and in the proof of Corollary~4.17]{HN}. With~$C$ depending only on the degree and codegree bounds, we have
\begin{equation*}
 C^{-1}\exp\{-C\Eff(v\leftrightarrow\infty)\}\le r_{\mathbb H}(v)\le C\,.
\end{equation*}
Map the packing to the upper half-plane by a hyperbolic isometry. Write~$(x_v,y_v)$ and~$r_v$ for the Euclidean center and radius of the resulting primal disk. Its vertical diameter has hyperbolic length~$\log((y_v+r_v)/(y_v-r_v))=2r_{\mathbb H}(v)$. Thus
\begin{equation*}
 0<a\le r_v/y_v=\tanh r_{\mathbb H}(v)\le b<1\,.
\end{equation*}

Join the centers of tangent disks by straight edges. They do not cross, since each edge lies in its two disks, passing through their point of tangency. For neighbors~$u,v$ we have~$|y_u-y_v|\le b(y_u+y_v)$, so their heights differ by a factor of at most~$(1+b)/(1-b)$. Consequently, for some fixed~$L>2$, every triangle of centers corresponding to a face of~$G$ and containing~$(x,y)$ has its vertices in
\begin{equation}\label{mesh}
 [x-Ly,x+Ly]\times[y/L,Ly]\,.
\end{equation}
Indeed, the height~$y$ is between the minimum and maximum vertex heights, and each edge length is at most twice the maximum height. For every bounded interval~$I\subset\mathbb R$ and~$s>0$, disjoint interiors give
\begin{equation}\label{count}
 \#\{v:x_v\in I,\ s\le y_v\le As\}\le C_A(1+|I|/s)
 \qquad(A\ge1)\,.
\end{equation}
The disks counted in~\eqref{count} have radii at least~$as$ and lie in the~$As$-enlargement of~$I\times[s,As]$. Its area is at most~$C_A s(|I|+s)$. It follows from~\eqref{mesh} and~\eqref{count} that only finitely many triangles meet any compact subset of the half-plane.

\sect{Why the triangles cover the half-plane}
We first rule out a vertex inside a face triangle. Removing the vertices of any face~$uvw$ leaves a connected graph. Indeed, in each of their three links the other two vertices are consecutive, so the remaining neighbors form a connected path. The neighbor paths for~$u$ and~$v$ share the third vertex of the other face at~$uv$, and the same holds for each pair. Their union is connected and meets every component left after the removal. In the straight drawing, the remaining graph must therefore lie outside the triangle of centers, since it is infinite and the closed triangle contains only finitely many vertices. Thus no vertex or edge meets the interior of a face triangle. At a vertex, each incident face triangle occupies a single sector between consecutive edges, since no edge enters its interior. The two triangles at an edge must occupy opposite sides of it, since on the same side they would occupy the same sector at an endpoint and hence have the same third vertex. Thus every sector is filled. Their union is open in the half-plane and is relatively closed by local finiteness. This proves the assertion.

Every~$v$ has a neighbor of height at most~$(1-\eta)y_v$ for some uniform~$\eta>0$. To see this, normalize~$y_v=1$. By~\eqref{mesh} the three radii in any incident triangle lie in a fixed compact subinterval of~$(0,\infty)$. The side lengths are pairwise sums of these radii, so the triangle inequalities are strict throughout this compact set. The altitude from~$v$ therefore has a positive lower bound. The incident triangles contain a ball of some fixed radius~$\eta$ about~$v$, since the boundary of their union consists of the opposite edges. The minimum of the height on this union is attained at a vertex and is at most~$1-\eta$.

\sect{A region with uniform survival at one half}
Fix~$W>2L$ and~$0<t<L^{-3}$. Replace each side of~$[-W,W]\times[t,1]$ by a simple edge path in the union of the triangles that meet that side. At each corner choose one vertex of a triangle containing it as the common endpoint of the two paths. These paths exist because the triangles along a segment form a connected finite complex.

By~\eqref{mesh} the two vertical paths lie in~$|x+W|\le L$ and~$|x-W|\le L$. The top and bottom paths have heights in~$[1/L,L]$ and~$[t/L,Lt]$, respectively. Opposite paths are disjoint. Traverse each horizontal path from left to right and keep the portion from its last visit to the left path before its first visit to the right path, up to that first visit. The interiors of the retained portions avoid both vertical paths. Joining their endpoints along the vertical paths therefore gives a simple polygon with four distinct corners. It bounds a finite triangulated disk~$Q_t$ with top and bottom sides~$T,B$. The entire disk lies in~$[-W-L,W+L]\times[t/L,L]$ because its boundary does.

\smallskip
\noindent\textit{A flow obtained from vertical segments.}
For almost every~$x\in[-W/2,W/2]$, the vertical line at~$x$ misses all vertices of~$Q_t$ and avoids both vertical paths. Each horizontal side crosses this line an odd number of times, since its endpoints are on opposite sides of the line. All top crossings lie above all bottom crossings. Starting above the polygon, each crossing switches between exterior and interior, so the segment from the lowest top crossing to the highest bottom crossing is in~$Q_t$. Consecutive triangles traversed by the segment share an edge. Their edges thus contain a simple path from an endpoint of the top edge hit to an endpoint of the bottom edge hit. Select the first such path in a fixed order. This choice is measurable, since the list of triangles traversed is constant between successive abscissas of vertices of~$Q_t$.

Orient these paths from~$T$ to~$B$ and average their unit flows over uniform~$x$. After wiring each side~$T,B$ separately, each path contributes net flux one and zero divergence elsewhere. The average~$\theta$ has the same property. If the lower endpoint of an edge~$e$ has height in~$[s,2s)$, both triangles incident to~$e$ in~$G$ have horizontal span at most~$Cs$ by~\eqref{mesh}. For the path to use~$e$, the line must hit one of these triangles. Thus~$|\theta(e)|\le Cs/W$. For~$s\le L$, the number of such edges in~$Q_t$ is at most~$C\Delta(1+(W+L)/s)\le C'W/s$ by~\eqref{count}. With~$s_j=L2^{-j}$, Thomson's principle gives
\begin{equation*}
 \Eff^{Q_t}(T,B)\le\En(\theta)
 \le C\sum_{j\ge0}\frac{W}{s_j}\left(\frac{s_j}{W}\right)^2
 \le \frac{C_1}{W}\,.
\end{equation*}
Since~$\Delta(Q_t)\le\Delta$, we may now fix~$W>2L$ with~$C_\Delta C_1/W\le1/2$. Proposition~\ref{prop:quad}, in the form~\eqref{quad}, gives probability at least~$1/2$ of an open top-to-bottom crossing for every such~$t$.

\smallskip
\noindent\textit{Connecting to a prescribed vertex.}
Translate and dilate so that a chosen vertex~$v$ has center~$(0,1)$. Apply the construction to~$[-\sigma W,\sigma W]\times[\sigma t,\sigma]$, where~$\sigma=1/(4L^2)$. The estimates are unchanged in coordinates divided by~$\sigma$. The top side lies in the fixed rectangle
\begin{equation*}
 U=[-\sigma(W+L),\sigma(W+L)]\times[\sigma/L,L\sigma]\,.
\end{equation*}
We connect~$v$ to every possible top vertex by a fixed finite set. Take downward steps until the first height at most~$L\sigma$. The previous height exceeded~$L\sigma$, so the last height is at least~$\sigma$ by~\eqref{mesh}. There are at most~$\lceil\log(L\sigma)/\log(1-\eta)\rceil$ steps, each of horizontal displacement at most~$L$. Enlarge~$U$ horizontally to contain the endpoint. All triangles meeting the enlarged rectangle form a connected complex with vertex heights in~$[\sigma/L^2,L^2\sigma]$ and uniformly bounded horizontal extent by~\eqref{mesh}. By~\eqref{count} its vertices, together with the descending path, form a connected set of size at most~$M$ independent of~$v,t$. Since~$L^2\sigma=1/4$, this set and every scaled quadrilateral lie in a fixed strip~$|x|\le A$, $0<y\le1$.

Conditioning all vertices in the connected set to be open can only increase the crossing probability, as seen by forcing these vertices open in a product sample. When the set is open, a crossing connects~$v$ to height at most~$L\sigma t$ in the strip. The probability of this connection is therefore at least~$c=2^{-M-1}$. Along any sequence~$t\downarrow0$ the connection events to these height thresholds decrease, even though the quadrilaterals may change. Continuity from above, followed by undoing the normalization, gives for~$U_v=\{|x-x_v|\le Ay_v,\ 0<y\le y_v\}$
\begin{equation}\label{eq:onearm}
 \Prob_{1/2}(v\text{ reaches arbitrarily small heights in }U_v)\ge c\,.
\end{equation}

\subsection{A finite branching experiment below one half}\label{sec:branch}
Write~$H=y_v$. We explore in~$U_v$ and reserve a larger region~$D_v$ for descendants. Both regions refer to vertex sets, with
\begin{equation*}
 U_v=\{|x-x_v|\le AH,\ 0<y\le H\},\qquad
 D_v=\{|x-x_v|\le 2AH,\ 0<y\le H\}\,.
\end{equation*}
Start with all sites of~$D_v$ unexamined. For~$j\ge1$ let~$t_j=H(2L)^{-j}$ and let~$\mathcal F_j$ record the states in~$U_v$ at heights at least~$t_j$. These are finitely many by~\eqref{count}. Let~$F_j$ be the set of vertices in~$U_v$ below~$t_j$ adjacent to a vertex reached from~$v$ by an open path in this examined set. If~$v$ is closed take~$F_j=\varnothing$. The set~$F_j$ is~$\mathcal F_j$-measurable, but the colors on~$F_j$ are unexamined. Its vertices have heights in~$[t_j/L,t_j)$ by~\eqref{mesh}. The first vertex below~$t_j$ on any open path from~$v$ in~$U_v$ belongs to~$F_j$, so~\eqref{eq:onearm} gives~$\Prob_{1/2}(|F_j|>0)\ge c$.

Fix a positive integer~$K$. Let~$E_j$ be the event that~$1\le |F_j|\le K$ and all vertices of~$F_j$ are closed. Conditional independence gives
\begin{equation*}
 \Prob_{1/2}(E_j\mid\mathcal F_j)
 =\mathbf 1_{\{1\le |F_j|\le K\}}\,2^{-|F_j|}\,.
\end{equation*}
On~$E_j$ no open path from~$v$ in~$U_v$ goes below~$t_j$. Every later reached vertex consequently has height at least~$t_j$ and all its neighbors have height at least~$t_j/L>t_{j+1}$. Thus~$F_k=\varnothing$ for every~$k>j$. The events~$E_j$ are disjoint, whence
\begin{equation}\label{small}
 \sum_{j\ge1}\Prob_{1/2}(1\le |F_j|\le K)
 \le 2^K\sum_{j\ge1}\Prob_{1/2}(E_j)\le 2^K\,.
\end{equation}
We use this joint construction only to estimate probabilities. In the branching experiment we reveal the states for a single predetermined depth, leaving the frontier untested.

\begin{figure}[htbp]
\centering
\begin{tikzpicture}[x=1cm,y=1cm,font=\footnotesize]
 \fill[light] (-2.55,.56) rectangle (2.55,2.68);
 \draw[ink] (-5.1,0)--(-5.1,2.68)--(5.1,2.68)--(5.1,0);
 \draw[ink,dashed] (-2.55,.56)--(-2.55,2.68) (2.55,.56)--(2.55,2.68);
 \draw[accent,densely dashed] (-5.12,.56)--(5.14,.56) node[right] {$t_j$};
 \node[anchor=south,text=ink] at (0,2.68) {$v$};
 \draw[thick,ink] (0,2.68)--(-.48,2.18)--(-1.27,1.71)--(-1.88,.95)--(-2.22,.455);
 \draw[thick,ink] (-.48,2.18)--(-.24,1.55)--(-.12,.86)--(0,.455);
 \draw[thick,ink] (0,2.68)--(.83,2.09)--(1.63,1.44)--(1.99,.87)--(2.22,.455);
 \foreach \x/\y in {0/2.68,-.48/2.18,-1.27/1.71,-1.88/.95,-.24/1.55,-.12/.86,.83/2.09,1.63/1.44,1.99/.87}
  {\fill[ink] (\x,\y) circle(1.45pt);}
 \foreach \x/\n in {-2.22/1,0/2,2.22/3}{
   \draw[accent,thick] (\x-.866,.02)--(\x-.866,.455)--(\x+.866,.455)--(\x+.866,.02);
   \filldraw[fill=white,draw=accent,thick] (\x,.455) circle(2pt);
   \node[text=accent,font=\scriptsize] at (\x,.218) {$D_{w_{\n}}$};
 }
 \node[ink] at (-3.85,2.27) {$D_v$};
 \node[ink] at (1.93,2.27) {$U_v$};
 \draw[ink!55] (-5.15,0)--(5.15,0) node[right] {$0$};
\end{tikzpicture}

\caption{The shaded part of~$U_v$ has been examined. The hollow points are selected frontier sites. The regions~$D_{w_i}$ are disjoint and contain only untested sites. The drawing is schematic.}\label{fig:frontier}
\end{figure}
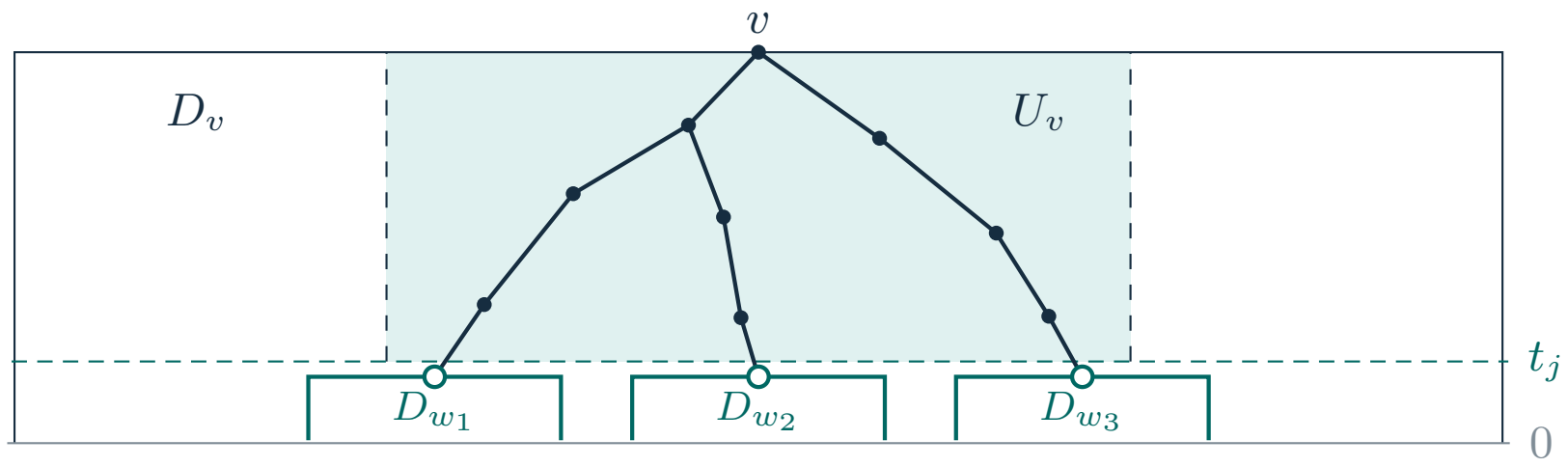

For~$w\in F_j$, every point of~$D_w$ has height at most~$y_w<t_j$ and horizontal distance at most~$AH+2Ay_w\le2AH$ from~$x_v$. Thus~$D_w\subseteq D_v\cap\{y<t_j\}$. By~\eqref{count} with~$s=t_j/L$ and a horizontal interval of length~$8At_j$, at most a fixed integer~$B_0$ vertices of~$F_j$ lie within horizontal distance~$4At_j$ of any fixed coordinate. Select a vertex and discard all vertices within this distance, including the chosen one, repeating until none remain. Each selection removes at most~$B_0$ sites. The chosen vertices are separated by more than~$4At_j$, while each region~$D_w$ has half-width less than~$2At_j$. These regions are disjoint, as illustrated in Figure~\ref{fig:frontier}.

Choose an integer~$m$ with~$mc/4>1$, put~$K=mB_0$, and fix an integer~$n>2^{K+1}/c$. For each~$v$, by averaging~\eqref{small} over~$1\le j\le n$, at least one such~$j$ satisfies~$\Prob_{1/2}(1\le |F_j|\le K)\le2^K/n<c/2$. Since~$\Prob_{1/2}(|F_j|>0)\ge c$, we can take~$j(v)$ to be the least index in this range satisfying
\begin{equation*}
 \Prob_{1/2}(|F_{j(v)}|>K)\ge c/2\,.
\end{equation*}
This index is determined by the graph and packing before any sites are tested.

\sect{Moving below one half}
At the prescribed depth, success means that~$|F_{j(v)}|>K$. This event depends only on the states in~$U_v$ at heights at least~$H(2L)^{-n}$. Apply~\eqref{count} with~$s=H(2L)^{-n}$, height ratio~$(2L)^n$ and interval length~$2AH$ to bound the number of these sites by a uniform~$M_0\ge1$. Couple the two densities by the same independent uniform labels. The probability that any tested state changes when the density drops from~$1/2$ to~$1/2-\varepsilon$ is at most~$M_0\varepsilon$. Set
\begin{equation*}
 \varepsilon=\min\{1/4,c/(4M_0)\},\qquad p_*=1/2-\varepsilon\,.
\end{equation*}
The success probability~$s_v$ under~$\Prob_{p_*}$ is at least~$c/2-M_0\varepsilon\ge c/4$ for every~$v$.

Start at an arbitrary root and process the selected vertices in breadth-first order. At~$v$ test only the sites of~$U_v$ at heights at least~$t_{j(v)}$. On success, use a fresh independent coin with acceptance probability~$c/(4s_v)$. If accepted, add the first~$m$ separated sites from the selection above, using a fixed order on vertices. This is possible because~$|F_{j(v)}|>mB_0$. In every other case add none. Each selected site is untested and adjacent to a vertex reached by an open path from~$v$.

At each finite stage the regions reserved for the waiting vertices are disjoint and unexamined. This holds initially and is preserved because the new regions are pairwise disjoint subsets of the parent's region strictly below the cut. Conditional on any given finite history of tests and coin outcomes, the unexamined states still have the product law. Indeed, the history fixes which sites were tested at each step, and changing the remaining states does not change any recorded outcome. Thus the conditional probability of producing~$m$ children is always~$s_v\,c/(4s_v)=c/4$. Multiplying these conditional probabilities and those of the complementary outcomes along any finite exploration gives exactly the Galton--Watson law.

The offspring generating function is~$\Phi(z)=1-c/4+(c/4)z^m$. Since~$\Phi(1)=1$ and~$\Phi'(1)=mc/4>1$, there is a~$z_0\in(0,1)$ with~$\Phi(z_0)<z_0$. Conditioning on the first generation shows that the probability of having no vertices in generation~$k$ is the~$k$th iterate~$\Phi^{\circ k}(0)$, bounded by~$z_0$ by monotonicity. As the events of an empty generation increase with the generation index, survival has probability at least~$1-z_0>0$. On survival, finite branching gives an infinite line of descent by repeatedly choosing a child with infinitely many descendants. Every vertex on this line has children and is thus open. The edge from the parent's open path to its chosen child therefore joins successive paths into an open connected set. Heights decrease by at least a factor of~$2L$ per generation, so this set is infinite. Projecting away the auxiliary coins gives~$\Prob_{p_*}(N_\infty\ge1)>0$, proving Theorem~\ref{thm:strict}.\hfill$\square$

\subsection{Isoperimetric consequences}
\begin{proof}[Proof of Corollary~\ref{cor:scope}]
We bound~$\En_G(f)$ below for every finitely supported function with~$f(o)=1$, uniformly in~$o$. Replacing~$f$ by~$|f|$ does not increase its energy. Write~$\partial_E S$ for the set of edges leaving~$S$. Each exterior neighbor accounts for at least one distinct edge, so~$|\partial_E S|\ge|\bd S|$. For every nonnegative finitely supported~$u$, an edge~$xy$ belongs to~$\partial_E\{u>t\}$ on an interval of length~$|u(x)-u(y)|$. Hence
\begin{equation*}
 \int_0^\infty|\partial_E\{u>t\}|\,dt=\sum_{xy\in E}|u(x)-u(y)|\,.
\end{equation*}

If~$h(G)\ge h_0>0$, apply this identity to~$u=f^2$ and use Cauchy--Schwarz to obtain
\begin{align*}
 h_0\sum_v f(v)^2
 &\le\sum_{xy\in E}|f(x)-f(y)|(f(x)+f(y))\\
 &\le \En_G(f)^{1/2}\Big(2\Delta\sum_v f(v)^2\Big)^{1/2}\,.
\end{align*}
Here we used~$(a+b)^2\le 2(a^2+b^2)$ and counted each vertex at most~$\Delta$ times. Since~$\sum_v f(v)^2\ge1$, this gives~$\En_G(f)\ge h_0^2/(2\Delta)$ and hence~$\Rinf(G)\le2\Delta/h_0^2$ by Section~\ref{sec:half}.

If~$\Dim(G)>2$, choose a finite admissible exponent~$d>2$ and write~$\alpha=(d-1)/d>1/2$. For some~$c>0$ we have~$|\partial_E S|\ge c|S|^\alpha$ for every nonempty finite~$S$. Write~$\|\cdot\|_r$ for the counting-measure norm on~$V(G)$. Applying Minkowski's inequality to~$u=\int_0^\infty\mathbf 1_{\{u>t\}}\,dt$ and then using the edge identity gives
\begin{equation*}
 \|u\|_{1/\alpha}\le \int_0^\infty |\{u>t\}|^\alpha\,dt
 \le c^{-1}\sum_{xy\in E}|u(x)-u(y)|\,.
\end{equation*}
Apply this to~$u=f^\beta$, choosing~$\beta=2\alpha/(2\alpha-1)$ so that~$r=\beta/\alpha=2(\beta-1)$. The mean value theorem bounds~$|a^\beta-b^\beta|$ by~$\beta |a-b|(a^{\beta-1}+b^{\beta-1})$ for~$a,b\ge0$. Thus Cauchy--Schwarz and the same degree count give
\begin{align*}
 \|f\|_r^\beta
 &\le c^{-1}\beta\,\En_G(f)^{1/2}
 \Big(2\Delta\sum_v f(v)^{2(\beta-1)}\Big)^{1/2}\\
 &=c^{-1}\beta\sqrt{2\Delta}\,\En_G(f)^{1/2}\|f\|_r^{\beta-1}\,.
\end{align*}
Cancel~$\|f\|_r^{\beta-1}$ and use~$\|f\|_r\ge1$ to obtain~$\En_G(f)\ge c^2/(2\Delta\beta^2)$. This gives~$\Rinf(G)\le2\Delta\beta^2/c^2$. Theorem~\ref{thm:strict} now gives both assertions.
\end{proof}

\sect{The borderline exponent}
At~$\alpha=1/2$ the equation~$\beta/\alpha=2(\beta-1)$ has no solution. Even a uniform inequality~$|\bd S|\ge c|S|^{1/2}$ allows recurrence, as on the Euclidean triangular lattice. To see this, draw the lattice as the square grid with the same choice of diagonal in every square. A finite set meeting~$r$ rows and~$s$ columns has at most~$rs$ vertices and at least~$\max\{r,s\}$ exterior neighbors, by taking the next site beyond the last occupied site in each row or in each column. The edge boundaries of the squares~$[-n,n]^2$ are disjoint, since a step changes the maximum norm by at most one. Each has~$O(n)$ edges and carries net flux one for a unit flow from the origin to infinity. Cauchy--Schwarz gives an energy of at least~$c/n$ on each boundary, so the finite-energy criterion gives recurrence. The bound on~$\Rinf(G)$ obtained above deteriorates as~$\alpha$ decreases to~$1/2$.

\section{From finite capacities to infinite clusters}\label{sec:reduction}
A cycle surrounding the inner boundary of an annulus must cross between two cuts joining the boundaries. To use Theorem~\ref{thm:powergain} we need cuts for which the resulting network has small~$t$-capacity. We construct them as level arcs of a circle-valued function whose increments are controlled by a flow. Only the existence of the flow uses the isoperimetric hypothesis. The resulting estimate gives the upper bound in Theorem~\ref{thm:BSnew} and Corollary~\ref{cor:stability}.

\subsection{A summable \texorpdfstring{flow}{flow}}\label{sec:sp}
\begin{lemma}\label{lem:iso-flow}
Let~$G$ be a connected, locally finite infinite graph of bounded degree and fix~$o\in V(G)$. If~$t>2$ and~$s=t/(t-1)<\Dim(G)$, there is a unit flow~$\theta$ from~$o$ to infinity with~$\sum_e |\theta(e)|^t<\infty$.
\end{lemma}
\begin{proof}
Choose a finite admissible exponent~$d>s$ in the definition of~$\Dim(G)$. Every vertex in~$\bd A$ contributes at least one edge to the edge boundary~$\partial_E A$ of a finite set~$A$. Thus~$|\partial_E A|\ge c|A|^{(d-1)/d}$ for some~$c>0$. For a nonnegative finitely supported function~$u$, write~$A_z=\{u>z\}$. Apply Minkowski's inequality to~$u=\int_0^\infty\mathbf1_{A_z}\,dz$ to obtain
\begin{equation*}
 \|u\|_{d/(d-1)}\le\int_0^\infty |A_z|^{(d-1)/d}\,dz
 \le c^{-1}\int_0^\infty|\partial_E A_z|\,dz
 = c^{-1}\sum_{xy\in E(G)}|u(x)-u(y)|\,.
\end{equation*}
Indeed an edge belongs to~$\partial_E A_z$ for a set of levels of length~$|u(x)-u(y)|$.

Orient each edge once and write~$\nabla f(xy)=f(x)-f(y)$. For finitely supported real~$f$ use~$u=|f|^\beta$, where~$\beta=s(d-1)/(d-s)>1$ and~$R=sd/(d-s)$. Both~$\beta d/(d-1)$ and~$t(\beta-1)$ equal~$R$. Thus the mean value theorem followed by H\"older's inequality gives
\begin{align*}
 \|f\|_R^\beta
 &\le \frac{\beta}{c}\sum_{xy\in E(G)}|\nabla f(xy)|
                \max\{|f(x)|,|f(y)|\}^{\beta-1}\\
 &\le \frac{\beta}{c}\|\nabla f\|_s
       \left(\sum_{v\in V(G)}\deg_G(v)|f(v)|^R\right)^{1/t}
 \le \frac{\beta\Delta(G)^{1/t}}{c}\|\nabla f\|_s\|f\|_R^{\beta-1}\,.
\end{align*}
Dividing for~$f\ne0$ yields~$|f(o)|\le\|f\|_R\le C\|\nabla f\|_s$, which also holds for~$f=0$.

This estimate makes~$\nabla f\mapsto f(o)$ a well-defined bounded functional on the subspace of~$\ell^s(E(G))$ consisting of gradients of finitely supported functions. Extend it by Hahn--Banach. By~$\ell^s$ duality there is~$\theta\in\ell^t(E(G))$ with
\begin{equation*}
 f(o)=\sum_{xy\in E(G)}\theta(xy)(f(x)-f(y))\,.
\end{equation*}
Extend~$\theta$ antisymmetrically. Taking~$f=\mathbf1_{\{v\}}$ gives~$\Div\theta(v)=\mathbf1_{\{o\}}(v)$, so~$\theta$ is the desired unit flow.
\end{proof}

\subsection{The annular reduction}
\begin{proposition}\label{prop:finitecriterion}
Fix~$0<q<1/2$ and a degree bound~$\Delta$. Suppose that for some~$t>2$ and~$\delta>0$ all finite simple plane graphs~$H$ with cofacial terminals and nonterminal degrees at most~$\Delta$ satisfy
\begin{equation}\label{eq:finitecriterion}
               \mathcal C_t(H)<\delta\quad\Longrightarrow\quad
                    r_q(H)\le 1-\delta\,.
\end{equation}
Then every disk triangulation~$G$ with degree bound~$\Delta$ and~$\Dim(G)>t/(t-1)$ percolates at open density~$1-q$. In particular, if this hypothesis holds for each~$q<1/2$ with~$t$ allowed to depend on~$q$ and~$\Delta$, it gives~$\pc(G)\le1/2$ whenever~$\Dim(G)\ge2$.
\end{proposition}

\noindent\textit{Proof.}
Since~$t/(t-1)<\Dim(G)$, Lemma~\ref{lem:iso-flow} gives a unit flow~$\theta$ from a root~$o$ to infinity with finite~$t$-energy. We first transfer this flow to the dual so that its flux across a surrounding cycle gives an angular increment of one turn.

Choose a triangle~$F_v$ incident to each vertex~$v$. For each edge~$vw$, oriented once from~$v$ to~$w$, choose an incident triangle~$F_{vw}$. Route~$\theta(v,w)$ from~$F_v$ to~$F_{vw}$ along a simple path in the dual cycle of triangles incident to~$v$, then from~$F_{vw}$ to~$F_w$ along such a path at~$w$. Sum the signed contributions, counting each traversal, to define an antisymmetric dual flow~$J$. At a dual vertex~$F$ each route contributes only through its endpoints, so
\begin{equation*}
 \Div J(F)=\sum_{v:\,F_v=F}\Div\theta(v)=\mathbf1_{\{F_o\}}(F)\,.
\end{equation*}
Each route has length at most~$2\Delta$. A dual edge crossing~$ab$ can occur only in paths at~$a$ or~$b$. There are at most~$\deg_G(a)+\deg_G(b)\le2\Delta$ such paths, each using the edge at most once. Applying~$|\sum_{k=1}^m z_k|^t\le m^{t-1}\sum_{k=1}^m|z_k|^t$ at each dual edge and then counting route lengths gives
\begin{equation*}
 \sum_{e^*}|J(e^*)|^t\le(2\Delta)^t\sum_e|\theta(e)|^t\,.
\end{equation*}

For an oriented primal edge~$e$ write~$\alpha(e)$ for the value of~$J$ directed from the face on its left to the face on its right. Summing dual divergences inside a counterclockwise cycle cancels internal terms and leaves precisely the sum of~$\alpha$ around the cycle. This sum is one when the cycle surrounds~$F_o$ and zero otherwise.

Use the exhaustion of Section~\ref{sec:trans}, starting with disjoint nested cycles~$C_i$ strictly surrounding~$F_o$. In the compact annulus~$A=A_{i,j}$ between~$C_i$ and~$C_j$, where~$j>i$, the increments~$\alpha$ sum to zero around every triangle and to one around~$C_i$ oriented counterclockwise. Moreover,
\begin{equation*}
 \sum_{e\in E(A)}|\alpha(e)|^t
 \le b_i:=\sum_{e\text{ on or outside }C_i}|\alpha(e)|^t
 \longrightarrow0\qquad(i\to\infty)\,.
\end{equation*}
Indeed every fixed edge eventually lies strictly inside~$C_i$ and the full sum is finite. The bound is independent of~$j$.

\subsection{The angular coordinate and its level arcs}
The increments~$\alpha$ have the correct period, but we also need connected level sets. Subtracting~$\nabla u$ preserves every period, since the differences telescope on closed walks. Put~$\beta(vw)=\alpha(vw)+u(w)-u(v)$ and minimize~$\sum_{e\in E(A)}|\beta(e)|^t$ over all real functions~$u$ on~$V(A)$. Fixing one value of~$u$ makes each energy sublevel compact, since it bounds the differences along every edge of the finite connected graph. A minimizer exists and minimizes even without the constraint, by invariance under addition of constants. Comparing with~$u=0$ bounds its energy by~$b_i$. Fix~$i$ so large that~$b_i^{1/t}<1/20$ and~$2^tb_i<\delta$. Then~$|\beta(e)|<1/20$ for every edge and all~$j>i$.

Varying~$u(v)$ alone gives, at every vertex including those on both boundary cycles,
\begin{equation}\label{eq:angular-euler}
 \sum_{w\sim_A v}|\beta(vw)|^{t-2}\beta(vw)=0\,.
\end{equation}
Integrate~$\beta$ along edge paths from a fixed vertex, reducing modulo one. This defines~\mbox{$U:V(A)\to\mathbb R/\mathbb Z$} independently of the path. Indeed, every closed edge walk in the annulus is homologous to~$kC_i$ for some integer~$k$. The sum of~$\beta$ along the walk is therefore~$k$, since the triangle sums vanish and the period on~$C_i$ is one. On each triangle lift~$U$ at one vertex to a real number, use the prescribed increments to lift the other two values, and extend affinely. On a shared edge the two lifts differ by a constant integer, so these extensions define a continuous map~$U$ on~$A$. In particular, on any oriented loop the degree of this map is the winding number of the loop about the hole.

Call a level regular if it avoids all vertex values. The oscillation of each triangle lift is less than~$1/20$, so at most one translate of a given level meets it. For a regular level each nonempty intersection is a segment joining interiors of distinct edges. These segments join in pairs at interior edges and end at boundary edges. Thus the level consists of disjoint simple closed curves and properly embedded arcs.

\smallskip
\noindent\textit{The maximum principle up to the boundary.}
Consider a disk whose boundary consists of one or more curves or arcs of the regular level and possibly portions of~$\partial A$. Since the disk is simply connected,~$U$ has a real lift~$W$ there. We claim that such a disk cannot exist if~$W$ has the same constant value~$a$ on all the level portions of its boundary, which we call the cuts. Suppose its maximum is greater than~$a$. Subdivide the triangles along the cuts bounding this disk. The lift~$W$ is affine on each resulting polygon in the disk, and every new vertex lies on a cut. A maximum is therefore attained at an original vertex~$v$ away from the cuts. Away from the cuts the disk is relatively open in~$A$. Thus even if~$v\in\partial A$, every incident edge starts in the disk and can leave it only through a cut. Consequently~$\beta(vw)\le0$ for each neighbor~$w$, by considering the initial segment of that edge. Equation~\eqref{eq:angular-euler} forces all these increments to vanish. Each incident edge stays at the maximum up to its first possible exit, so it cannot meet a cut at value~$a$. Every neighbor is therefore in the disk and also maximizes~$W$. Propagation through the connected graph would leave no edge meeting a cut, a contradiction. Applying the argument to~$-W$ excludes a minimum below~$a$. Constancy is impossible since a regular cut passes through triangles with nonconstant lifts.

\smallskip
\noindent\textit{Counting the spanning arcs.}
A closed level curve cannot be essential, since the restriction of~$U$ to an essential simple closed curve has degree~$\pm1$. A contractible one bounds a disk, excluded by the claim. An arc returning to the same boundary also cuts off a disk. Indeed, filling the other boundary gives a disk divided into two pieces by the arc, and the piece avoiding the filling lies in~$A$. The lift is constant along the connected cut, again a contradiction.

All remaining arcs join the two boundaries. Traverse~$C_i$ counterclockwise and sign each crossing according as a lift increases or decreases there. The sum of the signs is one, since the lift gains one unit in a full turn. If both signs occurred, there would be two consecutive crossings of opposite signs. Their arcs and the intervening boundary pieces enclose a disk, as one sees by cutting the annulus along the first arc and then along the second. In a real lift on this disk the two cuts have the same value. In fact, the intervening piece of~$C_i$ avoids every translate of the level in its interior, and opposite signs mean it returns to the same endpoint of the interval between successive translates. This contradicts the claim. All signs agree, so the signed sum forces precisely one spanning arc.

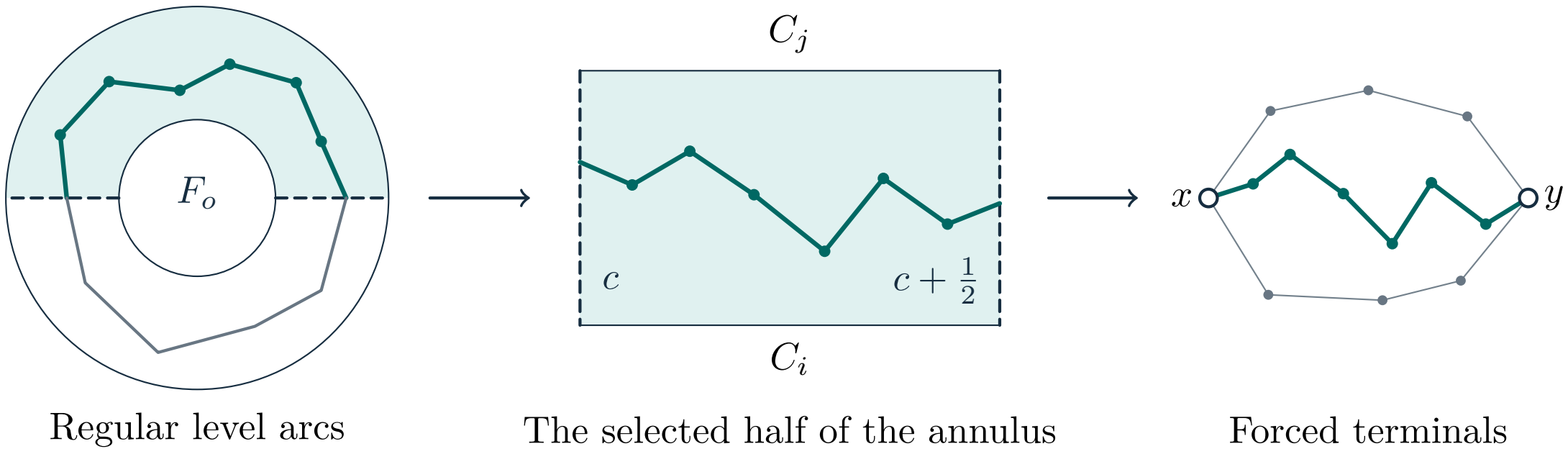
\begin{figure}[htbp]
\centering
\begin{tikzpicture}[x=1cm,y=1cm,font=\small,line cap=round,line join=round]
\begin{scope}
  \fill[light] (0:1.76) arc (0:180:1.76) -- (180:.72) arc (180:0:.72) -- cycle;
  \draw[ink] (0,0) circle(1.76) (0,0) circle(.72);
  \draw[ink,densely dashed,thick] (.72,0)--(1.76,0) (-.72,0)--(-1.76,0);
  \node[ink] at (0,.05) {$F_o$};
  \draw[accent,very thick] (1.37,0)--(1.14,.52)--(.91,1.06)--(.3,1.23)--(-.16,.99)--(-.81,1.07)--(-1.26,.58)--(-1.20,0);
  \draw[ink!65,thick] (-1.20,0)--(-1.03,-.78)--(-.36,-1.42)--(.53,-1.18)--(1.14,-.85)--(1.37,0);
  \foreach \x/\y in {1.14/.52,.91/1.06,.3/1.23,-.16/.99,-.81/1.07,-1.26/.58}
       \fill[accent] (\x,\y) circle(1.5pt);
  \node at (0,-2.13) {Regular level arcs};
\end{scope}
\draw[ink,->,thick] (2.14,0)--(3.06,0);
\begin{scope}[shift={(5.45,0)}]
  \fill[light] (-1.93,-1.17) rectangle (1.93,1.17);
  \draw[ink] (-1.93,1.17)--(1.93,1.17) (-1.93,-1.17)--(1.93,-1.17);
  \draw[ink,densely dashed,thick] (-1.93,1.17)--(-1.93,-1.17) (1.93,1.17)--(1.93,-1.17);
  \draw[accent,very thick] (-1.93,.33)--(-1.45,.12)--(-.92,.43)--(-.33,.03)--(.32,-.49)--(.86,.18)--(1.45,-.24)--(1.93,-.05);
  \foreach \x/\y in {-1.45/.12,-.92/.43,-.33/.03,.32/-.49,.86/.18,1.45/-.24}
       \fill[accent] (\x,\y) circle(1.5pt);
  \node[ink] at (-1.65,-.76) {$c$};
  \node[ink] at (1.35,-.76) {$c+\frac12$};
  \node[above] at (0,1.20) {$C_j$};
  \node[below] at (0,-1.20) {$C_i$};
  \node at (0,-2.13) {The selected half of the annulus};
\end{scope}
\draw[ink,->,thick] (7.83,0)--(8.65,0);
\begin{scope}[shift={(10.77,0)}]
  \draw[ink!60] (-1.47,0)--(-.90,.80)--(0,.99)--(.91,.75)--(1.47,0)
   (-1.47,0)--(-.92,-.89)--(.13,-.94)--(.85,-.76)--(1.47,0);
  \draw[accent,very thick] (-1.47,0)--(-1.06,.13)--(-.72,.40)--(-.23,.04)--(.22,-.42)--(.58,.14)--(1.08,-.24)--(1.47,0);
  \foreach \x/\y in {-1.06/.13,-.72/.40,-.23/.04,.22/-.42,.58/.14,1.08/-.24}
       \fill[accent] (\x,\y) circle(1.5pt);
  \foreach \x/\y in {-.9/.8,0/.99,.91/.75,-.92/-.89,.13/-.94,.85/-.76}
       \fill[ink!65] (\x,\y) circle(1.3pt);
  \filldraw[fill=white,draw=ink,thick] (-1.47,0) circle(2.3pt) (1.47,0) circle(2.3pt);
  \node[left] at (-1.48,0) {$x$};\node[right] at (1.48,0) {$y$};
  \node at (0,-2.13) {Forced terminals};
\end{scope}
\end{tikzpicture}
\caption{The cut in Proposition~\ref{prop:finitecriterion}, drawn in
topological coordinates. The highlighted subpath runs between the two
level arcs. The right-hand cut in the annulus becomes the left side of the rectangle. Contracting the arcs preserves the internal sites of the subpath. One drawn segment may represent several edges.}\label{fig:cut}
\end{figure}

\sect{Cutting and contracting}
Figure~\ref{fig:cut} illustrates the construction. Choose~$c\in\mathbb R$ such that~$c$ and~$c+1/2$ modulo one are both regular, which excludes only finitely many choices modulo one. Cutting along their two spanning arcs gives two disks. Each component of the complement maps into one of the two open semicircles between the levels. Both semicircles occur, since~$U$ has degree one on~$C_i$. Let~$Q$ be the closure of the component mapping into~$(c,c+1/2)$ modulo one. The lift~$V$ in that interval extends to~$Q$ with values~$c$ and~$c+1/2$ on the respective cuts.

Clip the original edges to~$Q$, introducing vertices at intersections with the cuts. Add each cut subdivided at these vertices. Contract the two cuts separately to terminals~$x,y$, deleting loops and retaining only one edge from each parallel class. Contracting disjoint boundary arcs of a disk leaves both images on the outer face. Every other vertex is original, and clipping and simplifying do not increase its degree. Thus the resulting graph~$H$ is finite, simple and plane, with cofacial terminals and nonterminal degrees at most~$\Delta$.

The function~$2(V-c)$ descends to an admissible potential for~$H$. An original edge meets at most one cut and does so at most once, since its lift is affine with oscillation less than~$1/20$. It contributes at most one segment, with absolute increment in~$V$ at most~$|\beta(e)|$. The added edges have zero increment and deleting edges cannot increase the energy. Hence
\begin{equation}\label{eq:cut-capacity}
 \mathcal C_t(H)\le 2^t\sum_{e\in E(A)}|\beta(e)|^t\le 2^t b_i\,.
\end{equation}

Under~$\Prob_{1-q}$ on~$G$, declare a nonterminal of~$H$ open exactly when its original vertex is closed in~$G$, and force~$x,y$ open. The cuts are chosen before any colors are sampled, and distinct nonterminals correspond to distinct vertices. Thus this is precisely the experiment defining~$r_q(H)$.

An essential cycle of closed vertices in~$A$ has degree~$\pm1$ under~$U$. Orient it to have degree one, start at a hit of~$c$ and lift one traversal from~$c$ to~$c+1$. Before the first hit of~$c+1/2$ take the last hit of~$c$. Between these times the lift lies in~$(c,c+1/2)$, so the intervening segment joins the two cuts in~$Q$. Its internal vertices are open in~$H$ and simplification preserves adjacency. Erasing loops now gives a terminal path in the coupled experiment.

Let~$E_{i,j}$ be the event that~$A_{i,j}$ contains an essential cycle of closed vertices. By the coupling,~\eqref{eq:cut-capacity} and~\eqref{eq:finitecriterion},
\begin{equation*}
 \Prob_{1-q}(E_{i,j})\le r_q(H)\le1-\delta\qquad(j>i)\,.
\end{equation*}
Although~$H$ depends on~$j$, the events~$E_{i,j}$ increase with~$j$. If every open cluster is finite, the outer-boundary argument of Section~\ref{sec:trans} gives a closed cycle strictly outside~$C_i$ surrounding it. The cycle is strictly inside some~$C_j$, whence
\begin{equation*}
 \Prob_{1-q}(N_\infty=0)
 \le\Prob_{1-q}\Big(\bigcup_{j>i}E_{i,j}\Big)
 =\lim_{j\to\infty}\Prob_{1-q}(E_{i,j})\le1-\delta\,.
\end{equation*}
Taking complements gives~$\Prob_{1-q}(N_\infty\ge1)\ge\delta>0$. If~$\Dim(G)\ge2$, then~$t/(t-1)<\Dim(G)$ for every~$t>2$. If the hypothesis holds for every~$0<q<1/2$, then~$\pc(G)\le1-q$ throughout this interval, and taking the infimum gives~$\pc(G)\le1/2$.\nobreak\hfill$\square$

\subsection{The dimension threshold and stability}
\begin{proof}[Proof of the upper bound in Theorem~\ref{thm:BSnew}]
Fix~$0<q<1/2$ and put~$t=2+c_{\Delta(G)}(1/2-q)$. If~$\mathcal C_t(H)<1/61$, Theorem~\ref{thm:powergain} gives~$r_q(H)\le60\mathcal C_t(H)<60/61$. This is~\eqref{eq:finitecriterion} with~$\delta=1/61$ for every such~$q$. Since the exponent is strictly greater than two for each such~$q$, the last assertion of Proposition~\ref{prop:finitecriterion} gives the bound.
\end{proof}

\begin{proof}[Proof of Corollary~\ref{cor:stability}]
Put~$a=(2-d)/(d-1)$. If~$a/c_D\ge1/2$ the assertion follows from~$\pc(G)\le1$. Otherwise choose~$a/c_D<\eta<1/2$ and put~$q=1/2-\eta$ and~$t=2+c_D\eta$. Since~$d>1$,
\begin{equation*}
 d>\frac{t}{t-1}
 \quad\Longleftrightarrow\quad
 (d-1)c_D\eta>2-d
 \quad\Longleftrightarrow\quad
 \eta>a/c_D\,.
\end{equation*}
Theorem~\ref{thm:powergain} again gives~\eqref{eq:finitecriterion} with~$\delta=1/61$, now for the degree bound~$D$. Proposition~\ref{prop:finitecriterion} yields~$\pc(G)\le1/2+\eta$. Letting~$\eta$ decrease to~$a/c_D$ proves the bound. Under a common degree bound~$D$ the same positive~$c_D$ works throughout, and~$a\to0$ as~$d\uparrow2$.
\end{proof}

\section{Extending a network to a quadrilateral}\label{sec:gain}
We turn to the proof of Theorem~\ref{thm:powergain}. To keep the degree bound independent of the sizes of the two terminal stars, we split each terminal into an ordered sequence of boundary vertices. We first describe the role of this extension in the proof.

For an increment~$0<h\le1$, the decrease of the energy as the exponent increases is measured by
\begin{equation*}
 -\frac{\partial}{\partial\epsilon}h^{2+\epsilon}
   = h^{2+\epsilon}\log(1/h)\,.
\end{equation*}
The logarithm counts, up to a constant factor and rounding, the dyadic scales between~$h$ and one. At a network maximizing the probability-to-capacity ratio, we shall bound the sum of these losses in terms of the crossing probability and its density derivative. Lowering the density then compensates for the change of exponent.

For~$0\le\epsilon\le1$ and~$s\ge0$, write
\begin{equation*}
 \phi(s)=s^{2+\epsilon},\qquad \psi(s)=s^{1+\epsilon}\,.
\end{equation*}
The proof uses a packing whose horizontal and vertical semiaxes are~$s$ and~$\psi(s)$, respectively, so that their product is~$\phi(s)$, the energy cost of an increment~$s$. Section~\ref{sec:ellipse} constructs this packing. In Section~\ref{sec:localbox} we assume a provisional upper bound for the probability-to-capacity ratio on networks with at most~$N$ nonterminals. It makes a horizontal crossing of a sufficiently thin strip unlikely. A quadratic estimate at density one half controls transverse crossings. Together they give a uniform chance to stop an open path near its starting point.

In Section~\ref{sec:charge} we choose a network maximizing the ratio in this finite class. Deleting sites in a small box then reduces the crossing probability by at least the maximal ratio times the energy removed. We test whether a path escapes the box and bound the reduction by a weighted sum of site influences. Summing over positions and scales gives the derivative bound. Both deletion and the strip tests preserve the upper bound~$N$ on the number of nonterminals.

\subsection{A bounded-degree quadrilateral with controlled energy}
We will use monotonicity of~$\phi$ and the bound
\begin{equation}\label{eq:quad-shrink}
       \phi(as)\le a^2\phi(s)\qquad (0\le a\le1)\,.
\end{equation}
The energy of a function is the sum of~$\phi$ of its absolute increments over edges.

\begin{lemma}\label{lem:quad-extension}
Let~$H$ be a finite simple plane graph with cofacial distinct terminals~$x,y$ and all nonterminal degrees at most~$D$. Assume there is a terminal path but no edge~$xy$. Give~$H$ a potential~$f$ with values in~$[0,1]$, $f(x)=0$ and~$f(y)=1$. There is a triangulated closed disk~$Q$ with four sides~$L,T,R,B$, maximum degree at most~$C(D+1)$, and a potential~$g$ extending the values at the nonterminals on simple terminal paths, such that
\begin{equation*}
   g|_L=0,\qquad g|_R=1,\qquad
   \sum_{uv\in E(Q)}\phi(|g(u)-g(v)|)
       \le 75\sum_{uv\in E(H)}\phi(|f(u)-f(v)|)\,.
\end{equation*}
Here~$C$ is absolute. The sides have length at least two, and the boundary cycle of~$Q$ is induced. Every simple terminal path of~$H$ lifts to an~$L$--$R$ path with the same internal vertices, all strictly inside~$Q$. At either terminal, distinct incident edges lying on simple terminal paths have distinct ports in the relative interior of the corresponding side.
\end{lemma}
\begin{proof}
Let~$H'$ be the union of all simple terminal paths in~$H$, and let~$H^+$ be obtained from~$H'$ by adding an edge~$xy$ in a common face. Every retained path closes to a cycle through~$xy$. After deleting any one vertex, each cycle is still connected and all of them share at least one of~$x,y$. Their union~$H^+$ is therefore two-connected, as in Lemma~\ref{lem:terminal-fair}, and each face boundary is a cycle. Delete the added edge~$xy$ from~$H^+$. Let~$P_+,P_-$ be the two simple~$x$--$y$ paths obtained by removing~$xy$ from the boundary cycles of its two incident faces in~$H^+$. They may have common vertices or edges.

\smallskip
\noindent\textit{Separating the terminal edges.}
Work in disjoint small neighborhoods of the two terminals, each meeting only its incident edges. Split~$x$ into a linearly ordered chain of ports, one for each remaining incident edge in its order around~$x$ starting just after the former position of the added edge~$xy$. Attach each edge to its own port. Add one extra port at each end of the chain. Do the same at~$y$. The chains will be~$L,R$ and have the respective constant terminal values. On each side of the former position of~$xy$, connect the corresponding extra ports by a fresh copy of the internal vertices and edges of the respective path~$P_+$ or~$P_-$, copying the potential values. More precisely, the new path has these extra ports as endpoints and one fresh vertex for each internal vertex of the old path. These two paths form~$T,B$. Draw them on opposite sides of the former position of~$xy$ so that, together with the two port chains, they bound an open disk on the sphere containing no retained vertices or edges. Choose a point in this open disk as the point at infinity. The complementary closed disk contains the retained graph.

The two copies may be drawn in the respective incident faces, following the old paths in narrow neighborhoods on their face sides. Thus even along a shared old edge the copies are disjoint. At a terminal, the two new end ports bound the sector vacated by~$xy$. All retained edges leave their ports towards the complementary disk. It follows that a simple terminal path lifts by changing only its endpoints.

Each face of~$H^+$ not incident to~$xy$ becomes a simple polygon, with a terminal corner replaced, when applicable, by a chain edge. Each of the other two polygons runs along the old path between its end ports, then along a chain edge, the fresh parallel path and one more chain edge. It is simple even if the two old paths coincide. There is no edge between nonconsecutive boundary vertices. Indeed, the internal vertices of the two fresh paths have no further incident edges at this stage, and any retained edge between ports would have come from the excluded edge~$xy$ in~$H$. Thus the subdivision has an induced boundary cycle. The port chains have zero energy. Each retained edge contributes once in the original drawing and at most once on each of the two copied paths, even if the paths coincide. The subdivision therefore costs at most three times the original energy. Its maximum degree is at most~$\max\{D,3\}$. It remains to fill the polygons without adding chords between old vertices.

\sect{Filling a polygon with bounded degrees}
Consider any boundary polygon of length~\mbox{$n\ge3$}, with boundary energy~$E$ and largest absolute increment~$M$. Starting at this polygon, add~$j=\lceil\log_2 n\rceil$ nested strips. At each step write~$u_i$ for the boundary at that step in cyclic order. The next polygon has cyclic order~$v_i,w_i,v_{i+1}$ along the part corresponding to~$u_iu_{i+1}$. Give~$v_i$ the value at~$u_i$ and give~$w_i$ the average of the two endpoint values. Add edges~$u_iv_i$, $u_iw_i$ and~$u_{i+1}w_i$ for every~$i$.

The sector over~$u_iu_{i+1}$ is the union of the three triangles
\begin{equation*}
 (u_i,v_i,w_i),\qquad (u_i,w_i,u_{i+1}),\qquad (u_{i+1},w_i,v_{i+1})\,.
\end{equation*}
These sectors meet along~$u_iv_i$ and triangulate the strip. For an old increment of size~$s$ the four possibly nonzero new increments have size~$s/2$. Thus the strip costs at most the boundary energy at that step and the next boundary costs at most half as much by~\eqref{eq:quad-shrink}. More explicitly, if~$E_k$ denotes the boundary energy after~$k$ steps, then~$E_0=E$ and
\begin{equation*}
 E_{k+1}\le 2\cdot 2^{-2}E_k,\qquad
 \sum_{k=0}^{j-1}4\cdot2^{-2}E_k\le 2E\,.
\end{equation*}
The sum bounds the cost of the strips, including their inner polygon boundaries. In this face an old vertex gains three edges. A new vertex has two neighbors on its own polygon and at most two on the preceding one, and gains at most three more in the next strip.

\smallskip
\noindent\textit{Closing the last polygon.}
The final polygon has~$N=n2^j$ vertices, with all increments at most~$m=M/2^j$. First plan a triangulation in a separate copy of this polygon by repeatedly cutting off a vertex with largest value among those remaining, stopping at three vertices. The new diagonal has absolute increment at most~$m$, since both neighbors have values within~$m$ below that maximum. Induction preserves the increment bound on the remaining polygon at each cut. Consequently all three values of each planned triangle lie in an interval of length at most~$m$. The degrees of this auxiliary triangulation need not be bounded.

To realize it with bounded degrees, truncate every vertex~$u$ of the auxiliary triangulation into a chain of distinct vertices~$(u,e)$, one for each incident edge~$e$ in its linear order inside the polygon. Give them all the value of~$u$. For each edge~$e=uv$ join~$(u,e)$ to~$(v,e)$. At each triangle corner its two edges are consecutive in the incidence order, so the two corresponding chain vertices are adjacent. Each planned triangle has thus become a hexagon with three chain edges and three copies of its sides. Cone each hexagon to a distinct new vertex carrying the value of one of its corners. Between the last strip and this truncated copy join each original polygon vertex to the first and last vertices of its chain. Each original boundary edge and its copied edge now bound a quadrilateral with these joining edges. Triangulate each quadrilateral by one diagonal. The remaining polygons, each formed by one original vertex and its chain, have constant values. Use a zigzag triangulation of each such polygon with maximum degree four. Order all of its vertices consecutively, including the original vertex, cut off the first, then the last, then the new first, and continue alternating until a triangle remains.

In the alternating construction an endpoint of the remaining list can acquire at most two diagonals before it is itself removed. Each polygon vertex therefore has degree at most four within this triangulation. The original vertex occurs only once in the list, however long its chain is.

All vertices in this cap have bounded degree. Indeed each incidence vertex belongs to at most two hexagons, one constant polygon and at most one boundary quadrilateral. Each of the~$N-2$ hexagons contributes at most~$9\phi(m)$, counting three copied edges and six edges joining the new vertex to the corners of the hexagon. This counts a shared diagonal twice, which is harmless for an upper bound. The~$N$ quadrilaterals between the two copies add at most~$\phi(m)$ each for their diagonals. All remaining new edges have zero cost. The cap therefore costs at most
\begin{equation*}
 [9(N-2)+N]\phi(m)\le 10N\phi(m)
 \le 10n2^{-j}\phi(M)\le10E\,.
\end{equation*}
Here~$\phi(m)\le 2^{-2j}\phi(M)$ by~\eqref{eq:quad-shrink}, while~$n\le 2^j$ and~$\phi(M)\le E$. Together with the strips this adds at most~$12E$ per polygon, including when~$M=0$. Fresh interior vertices are used in each face. Each old vertex acquires at most three neighbors per incident face. A vertex of degree~$d$ in the subdivision has at most~$d$ face sectors, so its final degree is at most~$4d$. New vertices have an absolute degree bound by the strip and cap constructions. No edge added in a filling joins two vertices of the initial subdivision, so the induced boundary and the lifted paths persist. Every edge of the subdivision occurs on at most two polygon boundaries. Since the subdivision itself costs at most three times the energy of~$H$, the resulting factor for unoriented edges is~$3(1+2\cdot12)=75$.
\end{proof}

\section{Packing a quadrilateral by ellipses}\label{sec:ellipse}
Schramm~\cite[Definition~8.4 and Theorem~8.5]{S} allows the shape of a convex body to depend on position in a domain bounded by three prescribed arcs. Here the ratio of the semiaxes depends on the size of the ellipse itself. We must also determine the height of a rectangle with four prescribed boundary paths. We first solve the circle problem by varying the radii, then deform the contact equations. The obstruction to continuation would be a collapsing group of ellipses. We rule this out by showing that deleting at most two neighbors would disconnect the augmented contact graph.

\begin{lemma}\label{lem:ellipse-existence}
Let~$Q$ be a finite simplicial triangulation of a closed disk with four distinct boundary vertices marked as corners in cyclic order. The four boundary paths between them, including both endpoints, are the sides. Fix~$0\le\epsilon\le1$, and use the notation of Section~\ref{sec:gain}. There is a rectangle~$[0,1]\times[0,H]$, with~$H>0$, containing a packing of axis-parallel ellipses with horizontal and vertical \emph{semiaxes}~$s_v,\psi(s_v)$, respectively. Their interiors are pairwise disjoint. The contact graph is~$Q$ with the given cyclic orders. A vertex ellipse touches a rectangle side exactly when that vertex belongs to the corresponding boundary path.
\end{lemma}

\begin{proof}
We first identify the faces forced by the contacts. Uniqueness and infinitesimal rigidity of the normalized circle packing will then give the initial Brouwer degree.

\sect{The contact graph}
Write~$n$ for the number of vertices and~$b$ for the number of boundary edges. Adjoin four wall vertices to~$Q$, joining each to the vertices of its side and to the two adjacent walls. The new triangles consist of one wall and a boundary edge, or two walls and their common corner vertex. Thus the enlarged graph triangulates a disk with the four walls as its boundary cycle. Adding one exterior diagonal gives a simple sphere triangulation. This graph is three-connected. Indeed the link of each vertex is a cycle through its neighbors, so a path through a deleted vertex can be rerouted along that cycle. When deleting a second vertex, its link with at most one vertex removed is still connected.

Consider any packing by positive ellipses realizing at least the required contacts. Two ellipses with disjoint interiors can meet only at a common supporting line, and strict convexity makes their contact unique. At a common point the two inward normal directions must be opposite, so three ellipses cannot meet there. The same argument applies to two ellipses and a wall. An ellipse cannot touch a corner of the rectangle, since this would give two different supporting lines at a smooth point.

Join centers to contacts by radial segments. Outside each wall draw a triangular fan with that wall as base, joining its apex to the wall contacts and to both wall endpoints. The fans can be chosen with disjoint interiors by placing their apices on the outward perpendicular bisectors. The two segments to a shared rectangle corner form one edge between wall vertices. This embeds the contact graph with outer face of length four. Euler's formula bounds the edge count by~$3(n+4)-7$, already attained by the prescribed triangulated disk. Hence there are no further contacts.

The cyclic orders also agree. To see Whitney's uniqueness in this case, add the exterior diagonal in both drawings. In a simple sphere triangulation a triangle bounds a face precisely when deleting its three vertices leaves a connected graph. Indeed a nonfacial triangle has vertices on both sides. For a facial triangle the complementary disk has only three boundary vertices, so each interior edge has an interior endpoint. Traversing the connected face dual of that disk connects all its interior vertices, since adjacent faces share such an endpoint. The faces therefore agree in both drawings. Orienting one face fixes the orientations of adjacent faces successively, and the labeled wall cycle fixes the choice of orientation.

\sect{Angle equations for circles}
Let~$k_v$ be~$1$ at a corner of~$Q$ and~$0$ elsewhere. For positive radii~$s_v=e^{u_v}$ use two kinds of cells. A triangular face~$ijk$ contributes at~$i$ the angle~$A_i$ of the triangle of centers with side lengths~$s_i+s_j,s_j+s_k,s_k+s_i$. A boundary edge~$ij$ contributes at~$i$ the angle~$A_i=2\arctan\sqrt{s_j/s_i}$. Indeed in the trapezoid of two tangent circles and their contact points with a common wall, the cosine of the angle at center~$i$ is~$(s_i-s_j)/(s_i+s_j)$. In either type of cell the angles at the centers sum to~$\pi$. Let~$A_v(u)$ denote the sum at~$v$ over its cells and put~$c_v=2\pi-k_v\pi/2$. There are~$2n-b-2$ triangular faces, so~$\sum_v c_v=\sum_v A_v$.

The vector field~$c-A(u)$ is the gradient of a convex function~$P$ on~$\mathbb R^n$, strictly convex on~$\sum_v u_v=0$. Indeed, for a triangle~$ijk$ the half-angle formula gives
\begin{equation*}
 \tan(A_i/2)=\sqrt{\frac{s_js_k}{s_i(s_i+s_j+s_k)}}\,,
 \qquad
 \frac{\partial A_i}{\partial u_j}
   =\frac{1}{s_i+s_j}\sqrt{\frac{s_i s_j s_k}{s_i+s_j+s_k}}\,.
\end{equation*}
For a boundary edge the derivative is~$\sqrt{s_i s_j}/(s_i+s_j)$. Both derivatives are positive and symmetric in~$i,j$. Summing the derivatives over cells gives a symmetric Jacobian, hence a potential~$P$ on~$\mathbb R^n$. The row sums vanish by scale invariance. Writing~$w_{ij}$ for the sum of the contributions to~$\partial A_i(u)/\partial u_j$ along~$ij$, we have
\begin{equation*}
  h^T D^2P(u)h=\sum_{ij\in E(Q)}w_{ij}(h_i-h_j)^2\,.
\end{equation*}
Connectivity forces every vector in the kernel to be constant. The Hessian is therefore positive definite on the centered hyperplane.

\medskip
\noindent\textit{Coercivity.}
For every nonempty proper vertex set~$S$ the number~$m(S)$ of cells whose vertices are all in~$S$ satisfies
\begin{equation}\label{eq:ellipse-subset}
                  \pi m(S)<\sum_{v\in S}c_v\,.
\end{equation}
To see this, treat the connected components of the induced graph separately. In a component on~$a\ge2$ vertices whose outer boundary walk has length~$l$, the number of bounded faces is at most~$2a-2-l$ since~$f$ bounded faces and~$e$ edges satisfy~$3f+l\le2e$ and~$e=a+f-1$. Each included triangle is such a face and every included boundary edge occurs on the outer walk. Thus the component contributes at most~$2a-2$ cells. For a singleton the count is zero. Thus if~$S$ has~$k$ components and contains~$j$ corners, then~$m(S)\le2|S|-2k$ while~$\sum_{v\in S}c_v/\pi=2|S|-j/2$. Equality in the non-strict version of~\eqref{eq:ellipse-subset} could only occur for one component containing all four corners. Its outer walk would then consist exclusively of original boundary edges, used once each, and so would be the entire boundary cycle of~$Q$. Every bounded face would be an original triangle. This would give the whole disk, contrary to the choice of~$S$.

Fix a nonconstant direction~$w$ and put~$u=zw$. If~$j$ minimizes~$w$ in a cell and~$w_i>w_j$ there, both angle formulas give~$\tan^2(A_i/2)\le s_j/s_i=\exp(z(w_j-w_i))$. Thus~$A_i\to0$ as~$z\to\infty$. The entire angle~$\pi$ of each cell is therefore shared in the limit among its minimizing vertices. Put~$S_h=\{v:w_v>h\}$. Since~$\sum_v c_v$ is~$\pi$ times the number of cells, subtracting~$\min w$ from every coordinate does not change the difference below. Integrating the indicators of the superlevel sets gives
\begin{align*}
 \lim_{z\to\infty}\frac{d}{dz}P(zw)
 &=\sum_v c_vw_v-\pi\sum_{\text{cells }F}\min_{v\in F}w_v\\
 &=\int_{\min w}^{\max w}\left(\sum_{v\in S_h}c_v-\pi m(S_h)\right)\,dh>0\,,
\end{align*}
where the minimum in each cell is over its vertices in~$Q$. The strict inequality follows from~\eqref{eq:ellipse-subset}.

For each centered unit vector~$w$, the radial derivative is thus positive at some finite radius, with a positive lower bound in a neighborhood of~$w$ at that radius by continuity. Convexity preserves this bound at larger radii. A finite subcover of the centered unit sphere gives a common radius and a common positive bound. Integration proves coercivity on the centered hyperplane. At its unique minimizer the gradient is constant across vertices, and its sum is zero, so~$A=c$.

\sect{Development of the disk}
Glue the triangles of centers, one trapezoid along each boundary edge, and a square of side~$s_v$ at each corner between its two trapezoids. Each trapezoid has parallel sides of lengths~$s_i,s_j$ perpendicular to a wall segment of length~$2\sqrt{s_i s_j}$. The equations give total angle~$2\pi$ at every center, since a corner square supplies the missing~$\pi/2$. All wall angles are straight except the four right angles at the rectangle corners. Unfold adjacent polygons successively into the plane. Going around an interior vertex returns to the initial placement by its angle sum. To see that these circuits suffice, observe that any loop in the interior contracts in the open disk. A contraction in general position changes the sequence of faces only by backtracking or by crossing an interior vertex. Thus the development is single-valued and is a local isometry at interior points.

The boundary is a closed polygon with four quarter turns of the same sign and no other turns. Its opposite sides consequently have equal lengths, and it traverses the boundary of a rectangle exactly once. Choose the positive orientation. The winding number on the inside is one, and on the outside it is zero. Each interior preimage contributes local degree one, so each point inside has one preimage and each exterior point has none. The degree count applies off the boundary image because the disk is compact and the development is locally injective in its interior. An interior point cannot map to the boundary, since its image neighborhood would contain exterior points. This proves that the development is a homeomorphism onto the closed rectangle.

In each triangle of centers, the opposite edge is covered by the other two disks and misses the disk at the given vertex. Indeed the only contact of the latter with either disk lies strictly inside the corresponding incident edge. Hence the circular sector at the vertex lies in the triangle. In a trapezoid the segment from the other center to the wall is contained in the other disk and misses this sector, while the wall is tangent at the prescribed foot. The two sectors thus lie in the trapezoid. Each corner square contains its quarter-disk. The sectors around each center fit together to give the full disk, and the sectors in any one cell have disjoint interiors. Scaling the width to one gives a packing with all prescribed contacts.

Conversely, in a circle packing realizing the contacts, the drawing above gives the same cells inside the rectangle. The segments from two centers to their common contact form a straight edge, and the segments to wall contacts are perpendicular to the walls. The faces between these segments are exactly the triangles, trapezoids and corner squares just constructed. Thus the radii satisfy~$A=c$. They are determined up to scale by strict convexity on the centered hyperplane. The cell shapes then determine the development, and the labeled walls and unit width remove the remaining similarity.

\sect{Infinitesimal rigidity}
Consider a vector in the kernel of the linearized circle and wall contact equations, and vary all coordinates along that vector by a parameter~$\delta$. In the first-order comparisons below the radii are evaluated at~$\delta$, with~$u_i(\delta)=\log s_i(\delta)$. A dot denotes velocity at~$\delta=0$. The center distances on edges agree with the radius sums up to~$o(\delta)$, and the distances to incident walls agree with the radii to the same order. In each face triangle the cosine law expresses the angle at a center as a smooth function of the three side lengths. The angles between its center rays therefore agree with the triangle formulas to first order. Along a wall, the normal component of the difference of the centers is, up to sign,~$s_i-s_j+o(\delta)$. The separation parallel to the wall is consequently
\begin{equation*}
  \sqrt{(s_i+s_j)^2-(s_i-s_j)^2}+o(\delta)
     =2\sqrt{s_i s_j}+o(\delta)\,.
\end{equation*}
This also gives the trapezoid angles to first order. Two consecutive wall rays at a corner make a fixed right angle.

The rays from a center to its neighboring centers and the outward normals for its incident walls retain their cyclic order and their angles sum to~$2\pi$. Summing the angle comparisons at each center gives~$A(u(\delta))=c+o(\delta)$. Since~$\nabla P=c-A$, differentiation at zero gives~$D^2P(u(0))\dot u=0$. Thus all logarithmic radius velocities equal one number~$\lambda$. On the bottom wall the width is the sum of the two corner radii and the successive parallel separations to first order. Every summand has derivative~$\lambda$ times its original value. The fixed unit width gives~$\lambda=0$. The bottom corner centers are now stationary by their two wall constraints, and all bottom centers are stationary by the separation formula. In a nondegenerate triangle with two stationary vertices, the velocity of the third is perpendicular to each of two nonparallel edges and hence zero. Propagating across the connected face dual of~$Q$ fixes every center. A contact on the top wall now gives~$\dot H=0$.

\sect{Continuation from circles to ellipses}
Use a homotopy with vertical semiaxis~$s^{1+\tau\epsilon}$ for~$0\le\tau\le1$. The unknowns are the two center coordinates and the horizontal semiaxis of each ellipse, together with~$H$. The~$3n-b-3$ edge contacts and the~$b+4$ wall incidences give~$3n+1$ scalar equations.

For an edge~$ij$, let~$K_i,K_j$ denote the two filled ellipses translated to the origin. Their translates by the centers~$z_i,z_j$ meet precisely when~$z_j-z_i\in K_i+K_j$, by central symmetry. Membership in the interior is equivalent to intersection of the interiors. Indeed an interior displacement belongs to~$\alpha(K_i+K_j)$ for some~$0<\alpha<1$ and admits a decomposition into two interior points. Conversely, summing two interior points gives an interior point. Take as the edge equation the distance between centers minus the radial function of~$K_i+K_j$ in the direction~$z_j-z_i$. This is continuous for positive semiaxes and distinct centers. Locally, nearby ellipses lie between dilates by factors~$1\pm o(1)$ of the given ones, and the sums satisfy the same inclusions. Each sum contains an open disk about zero, so its radial function is continuous in the direction. At~$\tau=0$ the equation reduces to distance minus radius sum. For a wall use the inward signed distance of the center minus the corresponding semiaxis.

For~$0\le\tau\le1$ work on the relatively open set of positive semiaxes, positive heights and distinct centers with strict separation for all nonedges and strict inward clearance for all nonincident walls. Its zeros are precisely the packings with the prescribed contacts. The contact graph argument shows that any limit of such zeros with positive semiaxes and positive height also belongs to this open set.

Every horizontal semiaxis is at most~$1/2$. The touching chain along the bottom has horizontal projection covering the width, so some~$s_v\ge 1/(2n)$. Its vertical diameter gives a lower bound on~$H$. Projecting the chain along the left wall onto the vertical axis gives the upper bound
\begin{equation*}
  2(2n)^{-2}\le H\le \sum_{v\in L}2s_v^{1+\tau\epsilon}\le n\,,
\end{equation*}
where~$L$ denotes the left boundary path. These bounds hold uniformly in~$\tau$.

Every sequence of zeros therefore has a subsequence converging in the closed parameter range allowing zero semiaxes. If some vanish, choose a connected component of the subgraph induced by those vertices. All its ellipses shrink to the same point, since adjacent ones touch and their diameters tend to zero. Every neighbor outside the component is a wall or a positive ellipse passing through this point. A limiting positive ellipse cannot contain the point in its interior, since otherwise it would overlap the shrinking ellipses before the limit. The contact argument allows at most two such neighbors, including at a rectangle corner where only the two walls are possible. Removing them separates the component from at least one remaining wall vertex even after the exterior diagonal is added. This contradicts three-connectivity.

The zero set over~$0\le\tau\le1$ is thus compact in the relatively open admissible set. To apply Brouwer degree, at each fixed~$\tau$ enclose the zeros in a bounded open neighborhood whose closure remains admissible at nearby parameters. Compactness excludes zeros outside this neighborhood for all sufficiently close parameters, since otherwise a subsequence would converge to a zero outside it at~$\tau$. The same argument works for an empty fiber, with degree zero. Excision and homotopy invariance give local constancy of the degree, hence constancy on~$[0,1]$. At~$\tau=0$ the unique circle packing has invertible Jacobian by infinitesimal rigidity and the equation count. Its degree is~$1$ or~$-1$. The nonzero degree at~$\tau=1$ gives the required packing.
\end{proof}

\subsection{A ring lemma uniform in the exponent}
After rescaling the two axes separately, a very small neighbor of the central disk would force the two neighbors on either side of it to approach the same contact point. To exclude this, we need an interior tangent disk whose radius stays bounded below even in a very large ellipse.
\begin{lemma}\label{lem:ellring}
Fix~$0\le\epsilon\le1$ and use~$\psi$ as defined in Section~\ref{sec:gain}. Consider a packing of ellipses of horizontal and vertical semiaxes~$s,\psi(s)$ in a rectangle, with its prescribed triangulated contact pattern. The four sides are treated as exterior petals, each represented by its closed exterior half-plane. For two consecutive walls, contact means that their boundary lines meet at the prescribed corner. Their exterior half-planes overlap. Assume that at each ellipse the cyclic list of petals is a full flower, with at most~$D$ petals, including walls. Then for each pair of tangent ellipses,
\begin{equation*}
              c_D\le s'/s\le c_D^{-1}\,,
\end{equation*}
where~$c_D>0$ is independent of the packing and~$\epsilon$. Here a full flower means that consecutive petals touch in the prescribed order and surround the central ellipse, as in a packing realizing a triangulated contact graph whose boundary cycle consists of the four wall vertices.
\end{lemma}

\begin{proof}
Translate and rescale the axes separately so that the central ellipse is the closed unit disk centered at zero. A neighboring ellipse now has semiaxes~$a=s'/s$ and~$d=\psi(s')/\psi(s)$, which satisfy
\begin{equation*}
  a\le d\le a^2\quad(a\ge1),\qquad
  a^2\le d\le a\quad(0<a\le1)\,.
\end{equation*}
We need a lower bound on~$a$. For~$a\ge\eta>0$, a uniform disk of radius~$r=\min\{1,\eta^3\}$ can roll inside the normalized neighbor. More precisely, at any boundary point~$z$ with outward unit normal~$n$, the disk centered at~$z-rn$ with radius~$r$ is contained in the ellipse. To verify this, write~$M=\operatorname{diag}(a^{-2},d^{-2})$ and let~$c$ denote its center. Then~$M(z-c)=\lambda n$, where~$\lambda=|M(z-c)|\ge 1/\max\{a,d\}$ because~$|M^{1/2}(z-c)|=1$. For a point~$z+h$ of this disk,~$2r n\cdot h+|h|^2\le0$. Consequently
\begin{equation*}
 (z+h-c)^T M(z+h-c)
 \le 1+\bigl(\min\{a,d\}^{-2}-\lambda/r\bigr)|h|^2
 \le 1\,,
\end{equation*}
since~$\min\{a,d\}^2/\max\{a,d\}$ is at least~$1$ for~$a\ge1$ and at least~$a^3$ for~$a\le1$. The same inner disk property holds for a wall. In particular if the contact point with the unit disk is~$p$, the petal contains the disk of radius~$r$ centered at~$(1+r)p$.

Suppose there are flowers with some ratio~$a\to0$, allowing~$\epsilon$ to vary. Since the number of petals is at most~$D$, pass to a subsequence with fixed cyclic pattern such that each finite petal either has~$a\to0$ or has~$a$ bounded below. Call the former petals small. Their diameters tend to zero. All other petals, including the walls, admit a common rolling radius~$r>0$ by the preceding estimate.

A maximal consecutive chain of small petals has diameter at most the sum of their diameters, since consecutive petals touch. Passing to a subsequence, it collapses to a single point~$p$ of the unit circle. A petal flanking this chain with contact~$p_j$ on the unit circle lies in~$\{z:p_j\cdot z\ge1\}$ and contains a point~$z_j\to p$ where it touches the chain. Hence~$p_j\cdot p\to1$, which gives~$p_j\to p$.

If two or more petals are not small, the chain has two distinct flanking petals. When at least one is an ellipse, their rolling disks have disjoint interiors. This is impossible since their centers both tend to~$(1+r)p$. When both are walls, their contact points on the unit circle are distinct coordinate unit vectors with signs, again precluding a common limit. Thus at most one petal is not small.

Draw the link of the central vertex using the radial segments and exterior wall fans of Lemma~\ref{lem:ellipse-existence}. It is the boundary of the union of triangles incident to that vertex, a disk containing the center in its interior. The link consequently winds once about zero. Within each petal replace the portion of the link between its two contacts with adjacent petals by the chord joining them. For a wall the portion runs through the exterior fan apex, with a rectangle corner serving as contact for two adjacent walls. The replacement is a homotopy avoiding zero, since each petal, including a wall half-plane, is convex and avoids zero.

If all petals are small, their union meets the unit circle and has diameter at most the sum of their diameters, which tends to zero. If just one petal is not small, the other petals form a single shrinking chain meeting the unit circle, and the remaining chord has both endpoints in this chain. In either case, for every sufficiently large index the curve lies in a disk of radius less than one centered on the unit circle. Its winding number about zero is therefore zero, a contradiction. This rules out every sequence along which a ratio tends to zero, and proves the lower bound uniformly in~$\epsilon$. Interchanging the two tangent ellipses gives the upper bound.
\end{proof}

\subsection{Local geometry and the height of the rectangle}
Use the packing of Lemma~\ref{lem:ellipse-existence}, and write~$[0,1]\times[0,Y]$ for its rectangle. Write~$z_v=(X_v,Y_v)$ for a center and~$s_v,\psi(s_v)$ for the two semiaxes. In particular~$s_v\psi(s_v)=\phi(s_v)$. Constants in this discussion depend only on the degree bound of~$Q$. The augmented triangulation gives a full flower at every center, with at most~$\Delta(Q)+2$ petals including incident walls. Draw each edge by the two segments from its endpoint centers to the contact point. They lie in the two closed ellipses. This is a plane drawing, regardless of whether the straight segment between centers goes through the contact.

Call the closures of the components of the rectangle left after removing all closed ellipses the \emph{interstices}. To bound the height we will follow horizontal lines through these regions, including those next to the walls.

\begin{lemma}\label{lem:boxgeometry}
The sum~$\sum_v\phi(s_v)$ is at most~$Y/\pi$. There is a constant~$C$ depending only on the maximum degree of~$Q$ such that the horizontal and vertical spans of each ellipse together with its neighboring ellipses and its incident interstices are at most~$Cs_v$ and~$C\psi(s_v)$, respectively. The bounds include boundary vertices.
\end{lemma}
\begin{proof}
Each ellipse has area~$\pi s_v\psi(s_v)=\pi\phi(s_v)$. Disjointness of the interiors gives the area bound.

Cut the drawing with exterior fans along the four walls. Each inner triangular face then has three incident ellipses, two ellipses and a wall, or one ellipse and two walls. At each incident center take the sector between the two successive contact radii of the face. A radius to any point in the interior of the intervening arc starts in this face and meets the drawing only at its center, since the arc contains no further contact. Thus the entire sector lies in the closed face. These sectors partition each ellipse along its contact radii. No other ellipse can enter the face, since the interior of any ellipse meets only edges drawn from its own center. Replacing each pair of radii by its arc leaves a simple closed curve of three pieces, allowing wall segments. These pieces meet only at the prescribed contacts or rectangle corner. By the Jordan curve theorem the curve encloses a single region. This is the part of the face left between the sectors, and its closure is one interstice. Distinct faces give distinct interstices because their common edges inside the rectangle lie in the closed ellipses.

Each interstice incident to the ellipse at~$v$ lies in the coordinate bounding box of its incident ellipses, including the rectangle corner when present. Indeed this box contains every boundary arc and both endpoints of each wall segment. All other incident ellipses touch the ellipse at~$v$, and the corner, if present, is in the bounding box of the ellipse at~$v$ itself. By Lemma~\ref{lem:ellring} the horizontal semiaxes of neighbors are comparable to~$s_v$. The vertical ones are comparable to~$\psi(s_v)$ with uniform factors since~$1\le1+\epsilon\le2$. The claimed bounds follow by taking coordinate projections.
\end{proof}

\begin{lemma}\label{lem:height}
Let~$H$ be as in Lemma~\ref{lem:quad-extension}, pruned to the union of its simple terminal paths, and let~$E$ be its minimum~$\phi$-energy with terminal values zero and one. Apply that lemma to a minimizing potential and pack the resulting~$Q$. There is a constant~$C$ depending only on the nonterminal degree bound of~$H$ such that
\begin{equation*}
                         Y\le C E\,.
\end{equation*}
\end{lemma}
\begin{proof}
Use the extended potential~$g$ of Lemma~\ref{lem:quad-extension}. Exclude the finitely many heights of contacts, horizontal tangencies and rectangle corners. Along the horizontal segment at any remaining height~$y$, record a singleton for each ellipse visited and the set of incident ellipse vertices for each interstice visited. The description in Lemma~\ref{lem:boxgeometry} shows that each recorded set induces a clique. At each transition the segment crosses a single ellipse arc, so consecutive sets intersect in the vertex of that ellipse. The initial and final interstices touch the left and right walls along segments, so their recorded sets meet~$L$ and~$R$, respectively. The union is therefore connected and contains a simple~$L$--$R$ path.

Put~$m_v=\sum_{w\sim_Q v}|g(v)-g(w)|$, and let~$J_v$ be the smallest closed interval containing the vertical projections of the ellipse at~$v$ and all its incident interstices. Every vertex used on the path has~$y\in J_v$. Since~$g$ changes by one between its endpoints, summing absolute increments along the path gives
\begin{equation*}
  1\le \sum_v m_v\mathbf1_{J_v}(y)\,.
\end{equation*}
Thus we can integrate without making a measurable choice of paths. By Lemma~\ref{lem:boxgeometry},
\begin{equation*}
  Y\le \sum_v |J_v|m_v\le C_1\sum_v\psi(s_v)m_v\,.
\end{equation*}

Set~$t=2+\epsilon$ and~$\Delta=\Delta(Q)$. Applying H\"older's inequality first at each vertex and then using the extension bound gives
\begin{equation*}
  \sum_v m_v^t\le 2\Delta^{t-1}\sum_{e\in E(Q)}|dg(e)|^t
     \le 150\Delta^{t-1}E\,,
\end{equation*}
where each unoriented edge is counted at both endpoints. Since~$\psi(s)=s^{t-1}$, another application of H\"older's inequality and the area bound give
\begin{equation*}
 Y\le C_1\Big(\sum_v s_v^t\Big)^{1-1/t}
             \Big(\sum_v m_v^t\Big)^{1/t}
   \le C_2Y^{1-1/t} E^{1/t}\,.
\end{equation*}
Divide by~$Y^{1-1/t}>0$ and raise to the power~$t$. The constant stays bounded because~$2\le t\le3$ and Lemma~\ref{lem:quad-extension} bounds~$\Delta$ in terms of the nonterminal degree bound alone.
\end{proof}

\section{Local crossings and one-arm bounds}\label{sec:localbox}
We need a bound on the probability that an active path leaves a box, uniform in the size of the graph. An escape with little vertical displacement forces a horizontal crossing in a thin strip. A larger vertical displacement can be tested using quadratic energy alone.

Fix a degree bound~$D$ and an integer~$N\ge0$. Consider finite simple plane graphs with two distinct cofacial terminals and at most~$N$ other vertices, each of degree at most~$D$. For~$0\le\epsilon\le1$ use~$\phi,\psi$ from Section~\ref{sec:gain} and write~$\En_\epsilon(J)=\mathcal C_{2+\epsilon}(J)$. Let~$1/4\le q\le1/2$. For this section assume
\begin{equation}\label{eq:bootstrap}
 r_q(J)\le 100\En_\epsilon(J)\qquad\text{for every graph $J$ in this class}\,.
\end{equation}
All constants in this section may depend on~$D$ and on the fixed number~$100$. They are uniform in the other parameters, including~$N$. We do not assume~\eqref{eq:bootstrap} on larger graphs.

Take a member~$H$ with no terminal edge and at least one terminal path, pruned to the union of such simple paths. Use the packing of the quadrilateral obtained from a minimizing potential on~$H$ by Lemmas~\ref{lem:quad-extension} and~\ref{lem:ellipse-existence}. In the following tests only the original nonterminals receive random states. We call a site active when it is open under~$\Prob_q$. The new packing vertices serve only to locate the original sites. Put~$H^\circ=H-\{x,y\}$. Draw its edges as the two straight segments from the centers to the contact point. For a vertex~$v$ use~$z_v=(X_v,Y_v)$ for the center of its ellipse and~$s_v$ for its horizontal semiaxis. The drawing is planar and an edge from~$v$ spans at most~$C s_v$ horizontally and~$C\psi(s_v)$ vertically, by Lemma~\ref{lem:boxgeometry}. These bounds hold for the entire edge. We use the boxes
\begin{equation*}
 P(z,L)=z+[-L,L]\times[-\psi(L),\psi(L)]\,.
\end{equation*}
For~$0<b\le1$ we have~$b^2\le\psi(bL)/\psi(L)\le b$. For~$0<h\le L\le1$ we shall use
\begin{equation}\label{eq:boxscaling}
 \phi(h/L)=\frac{\phi(h)}{\phi(L)},\qquad \left(\frac{\psi(h)}{\psi(L)}\right)^2 \le\frac{\phi(h)}{\phi(L)}\,.
\end{equation}
The equality follows from homogeneity. The inequality uses~$2+2\epsilon\ge2+\epsilon$.

\subsection{Cutting a strip without increasing degrees}
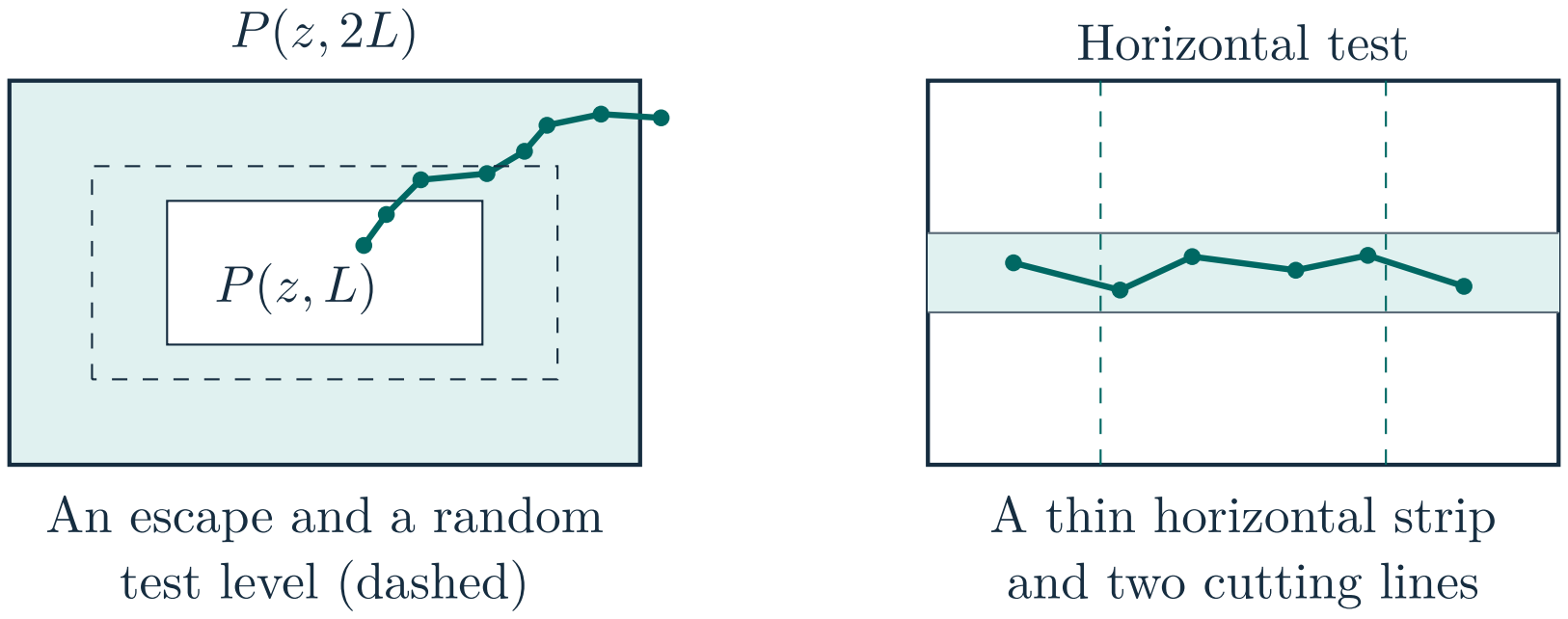
\begin{figure}[htbp]
\centering
\begin{tikzpicture}[x=1.03cm,y=.85cm,font=\small]
\fill[light] (-2.1,-1.55) rectangle (2.1,1.55);
\fill[white] (-1.05,-.58) rectangle (1.05,.58);
\draw[ink,thick] (-2.1,-1.55) rectangle (2.1,1.55);
\draw[ink] (-1.05,-.58) rectangle (1.05,.58);
\node[ink] at (-.19,-.13) {$P(z,L)$};
\node[ink,above] at (0,1.56) {$P(z,2L)$};
\draw[accent,very thick] (.26,.22)--(.41,.47)--(.64,.75)--(1.08,.8)--(1.33,.98)--(1.48,1.19)--(1.84,1.28)--(2.24,1.25);
\foreach \x/\y in {.26/.22,.41/.47,.64/.75,1.08/.8,1.33/.98,1.48/1.19,1.84/1.28,2.24/1.25}{\fill[accent] (\x,\y) circle (1.65pt);}
\draw[ink,dashed] (-1.55,-.86) rectangle (1.55,.86);
\node[ink,below,align=center] at (0,-1.65) {An escape and a random\\test level (dashed)};
\begin{scope}[xshift=6.3cm]
\draw[ink,thick] (-2.1,-1.55) rectangle (2.1,1.55);
\fill[light] (-2.1,-.32) rectangle (2.1,.32);
\draw[ink!70] (-2.1,-.32)--(2.1,-.32) (-2.1,.32)--(2.1,.32);
\draw[accent,dashed] (-.95,-1.55)--(-.95,1.55) (.95,-1.55)--(.95,1.55);
\draw[accent,very thick] (-1.53,.08)--(-.82,-.14)--(-.34,.13)--(.35,.02)--(.83,.14)--(1.47,-.11);
\foreach \x/\y in {-1.53/.08,-.82/-.14,-.34/.13,.35/.02,.83/.14,1.47/-.11}{\fill[accent] (\x,\y) circle (1.65pt);}
\node[ink,below,align=center] at (0,-1.65) {A thin horizontal strip\\and two cutting lines};
\node[ink,above] at (0,1.56) {Horizontal test};
\end{scope}
\end{tikzpicture}

\caption{An escaping path crosses the random level of Section~\ref{sec:charge}
(left). A path of small vertical range can be tested in a horizontal
strip by wiring the cut ends on each vertical line to one terminal
(right).}\label{fig:escape}
\end{figure}

Fix an induced subgraph of~$H^\circ$. We test for an active path whose endpoint centers lie in the two different open half-planes outside a closed strip, as in Figure~\ref{fig:escape}. Choose the two parallel coordinate lines to avoid centers and contacts and assume that no edge meets both lines. Clip the drawing to the closed strip, retaining all centers inside. Discard fragments with neither endpoint of the original edge, since both cut ends must be on the same line. Join the cut ends on each line to a single new terminal by a fan outside the strip. Regard each cut end as a bend of the extended edge, so it creates no vertex. The two fans lie in disjoint half-planes and leave an outward ray free at each terminal, so the terminals are cofacial. Erase loops and keep only one edge of each parallel family. Each retained vertex uses at most one edge end per original incidence. Thus the new graph~$J$ has at most~$N$ nonterminals, their degrees are at most~$D$, and no edge joins the terminals.

Couple the states of retained centers to their original states. Follow a witnessing path from one half-plane to the other. Take the subarc from its last visit to the first line before its first visit to the second, up to that first visit. The interior of this subarc meets neither line. It therefore uses no discarded fragment, since traversing one would require two visits to the same line. The subarc contains at least one original vertex, since no edge meets both lines. Its interior vertices are active, and after wiring it gives an active terminal connection. The test therefore has probability at most~$r_q(J)$.

For the energy bound, assign values zero and one to the new terminals. On the retained centers take the affine coordinate normal to the lines with these boundary values. Each increment is bounded by the normal span of the original edge divided by the line separation, including on edges ending at a terminal. Indeed the terminal value equals the coordinate at the cut. Even for a bent edge, there are at most two retained fragments, each containing an original endpoint. Assign each fragment to one of its retained endpoints. Each vertex receives at most~$D$ fragments.

\begin{lemma}\label{lem:escape}
For~$0<L\le1$ and an arbitrary point~$z$, the probability that an active path in~$H^\circ$ goes from a center in~$P(z,L)$ to a center outside~$P(z,2L)$ is at most~$1-c$ for a constant~$c>0$.
\end{lemma}
\begin{proof}
First note that at most~$C_B\eta^{-3}$ centers in~$P(z,BL)$ have~$s_v>\eta L$, for~$B\ge1$ and~$0<\eta\le1$. Indeed their concentric subellipses of semiaxes~$\eta L,\psi(\eta L)$ have disjoint interiors, each of area~$\pi\eta^{2+\epsilon}\phi(L)\ge\pi\eta^3\phi(L)$. They lie in~$P(z,(B+1)L)$, of area at most~$4(B+1)^3\phi(L)$. If every center in~$P(z,L)$ has~$s_v>L$, requiring all these sites to be inactive rules out escape with probability at least~$2^{-C_1}$.

Otherwise choose~$z_w\in P(z,L)$ with~$s_w\le L$. For~$z_v\in P(z,2L)$ the coordinate distances to~$z_w$ are at most~$3L$ and~$5\psi(L)$. If~$s_v>6L$, then~$\psi(s_v)>6\psi(L)$ and the sum of the squared normalized distances is at most~$(3/6)^2+(5/6)^2<1$. This would put~$z_w$ inside the ellipse of~$v$, contradicting disjoint interiors since~$v\ne w$. Thus~$s_v\le6L$, and the edge span bounds put the first center outside~$P(z,2L)$ on any escaping path in~$P(z,BL)$ for some fixed~$B>2$. Here we use~$\psi(6L)\le36\psi(L)$ and~$\psi(BL)\ge B\psi(L)$.

For a number~$\eta\in(0,1)$ to be fixed below, require the sites with~$s_v>\eta L$ in~$P(z,BL)$ to be inactive. This event has probability at least~$2^{-C_B\eta^{-3}}$. Up to and including the first exit from~$P(z,2L)$, any remaining witness uses only small sites, those with~$s_v\le\eta L$ in~$P(z,BL)$. The ranges of its center coordinates must be at least~$L$ horizontally or~$\psi(L)$ vertically, since~$\psi(2L)\ge2\psi(L)$.

\smallskip
\noindent\textit{Horizontal crossings in thin strips.}
Fix~$0<b<1/20$. Suppose the vertical range is at most~$b\psi(L)$. Cover the vertical projection of~$P(z,BL)$ by intervals of length~$3b\psi(L)$ with starting points spaced~$b\psi(L)$ apart, taking all intervals meeting the projection. One interval contains all center heights on the path. In each resulting strip use the subgraph on the small sites there.

To test a coordinate range of length at least~$\ell$, take a grid of spacing~$\ell/3$, perturbing each grid point by less than~$\ell/48$ to ensure generic lines. Successive spacings are between~$\ell/4$ and~$\ell/2$. Hence every such range contains two consecutive lines. Keep just the pairs inside the relevant projection of~$P(z,BL)$. Indeed, even the second grid point strictly after the lower endpoint of the range is less than~$\ell$ from that endpoint. For the horizontal coordinate use~$\ell=L$. Provided~$\eta$ is sufficiently small, the horizontal span of each edge is less than~$L/4$.

All the selected ellipses in a given strip lie in a rectangle of width at most~$2(B+1)L$ and height at most~$5b\psi(L)$ if~$\eta\le b$. Disjoint interiors give~$\pi\sum_v\phi(s_v)\le10(B+1)b\phi(L)$ over these sites. The horizontal coordinate on each clipped graph~$J$ therefore gives
\begin{equation*}
 \En_\epsilon(J)\le D\sum_v\phi(4Cs_v/L)\le C_B'\sum_v\frac{\phi(s_v)}{\phi(L)}\le C_B'' b\,.
\end{equation*}
Here~$C\ge1$ is the edge span constant, and~$\phi(4C)\le(4C)^3$. Choose~$b$ so small that~$100 C_B''b\le1/2$. By~\eqref{eq:bootstrap} each horizontal test succeeds with probability at most~$1/2$.

\smallskip
\noindent\textit{Vertical excursions.}
For the vertical coordinate use~$\ell=b\psi(L)$ and all small sites in~$P(z,BL)$. Now fix~$\eta\le b$ so small that~$C\eta<b/4$. The edge spans are at most~$C\eta L$ and~$C\eta\psi(L)$, so both types of clipping apply. As the ellipses lie in~$P(z,(B+1)L)$, the vertical coordinate test and~\eqref{eq:boxscaling} give
\begin{equation*}
 \mathcal C_2(J)\le \frac{16DC^2}{b^2}\sum_v\frac{\psi(s_v)^2}{\psi(L)^2}\le \frac{16DC^2}{b^2}\sum_v\frac{\phi(s_v)}{\phi(L)}\le C'_B b^{-2}\,.
\end{equation*}
Since~$J$ has cofacial terminals and no terminal edge, Lemma~\ref{lem:fairgap} bounds~$r_q(J)\le r_{1/2}(J)\le1-\delta$ for a fixed~$\delta>0$.

There are at most~$M=M(B,b)$ tests in total, since the coordinate ranges of the enlarged box have lengths~$2BL$ and at most~$2B^2\psi(L)$. Each failure event is decreasing in the original site variables, as is the requirement that the large sites be inactive. By positive association their intersection has probability at least~$2^{-C_B\eta^{-3}}\min\{1/2,\delta\}^M$. On this intersection every active path in the box has vertical range less than~$b\psi(L)$. Its centers therefore lie in one of the thin strips, where failure of the horizontal tests forces its horizontal range to be less than~$L$. Hence no escape occurs.
\end{proof}

\subsection{One-arm decay from local escape}
\begin{lemma}\label{lem:powerarm}
For every original nonterminal~$v$ and~$s_v\le L\le1$,
\begin{equation*}
 \Prob_q\{v\text{ has an active path in }H^\circ \text{ to a center outside }P(z_v,L)\} \le C(s_v/L)^a
\end{equation*}
for constants~$C<\infty$ and~$a>0$ depending only on~$D$.
\end{lemma}
\begin{proof}
Put~$d_v(u)=\max\{|X_u-X_v|,\psi^{-1}(|Y_u-Y_v|)\}$. For~$u\ne v$ we have~$s_u\le2d_v(u)$, since otherwise~$z_v$ would lie within half a semiaxis of~$z_u$ in each coordinate, inside its ellipse. For adjacent~$u,u'$ put~$t=\max\{d_v(u),s_v\}$. Then~$s_u\le2t$, and the coordinate distances from~$z_{u'}$ to~$z_v$ are at most~$(1+2C)t$ and~$(1+4C)\psi(t)$. Consequently
\begin{equation*}
 d_v(u')\le B_1\max\{d_v(u),s_v\}
\end{equation*}
for a fixed~$B_1>2$, using~$\psi(B_1t)\ge B_1\psi(t)$.

For~$B_1s_v<R<L/2$, stop an arm at its first exit from~$P(z_v,2R)$ and keep the part starting at its last visit to~$P(z_v,R)$ before that exit. The step after this last visit reaches distance greater than~$R$. Thus the starting vertex has distance greater than~$R/B_1$, since~$s_v<R/B_1$. The exit step ends at distance at most~$2B_1R$. All intervening vertices have distances in~$(R,2R]$. We have obtained an escape at scale~$R$ in the induced subgraph on~$\{u:R/B_1\le d_v(u)\le2B_1R\}$. This restricted event has probability at most~$1-c$ by Lemma~\ref{lem:escape}.

Take~$\rho=4B_1^2$ and all scales~$R=2B_1s_v\rho^j<L/2$ with~$j\ge0$. Consecutive distance intervals are disjoint since~$\rho/B_1>2B_1$, so the restricted events are independent. Their number is at least~$\log_\rho(L/(4B_1s_v))$. Taking~$0<c<1$, multiplication gives the claim with~$a=-\log(1-c)/\log\rho$ and prefactor~$(4B_1)^a$, which also covers the case of no scales.
\end{proof}

\section{Site influences and the change of exponent}\label{sec:charge}
At a graph maximizing the ratio of crossing probability to energy, removing sites from a box must reduce the crossing probability by at least the same fraction as the energy. We bound this loss by testing for an escape. A random choice of the starting level makes it unlikely that the test examines a site much smaller than the box.

Use the class of Section~\ref{sec:localbox} and let
\begin{equation*}
 K=\max_J\frac{r_q(J)}{\En_\epsilon(J)}\,,
\end{equation*}
where the terminals of~$J$ are connected. Suppose~$30\le K\le100$, so~\eqref{eq:bootstrap} holds, including for graphs with disconnected terminals where both sides vanish. Let~$H$ attain the maximum. A direct terminal edge would give~$\En_\epsilon(H)\ge1$ and a ratio at most one. Prune~$H$ to the union of its simple terminal paths. This preserves the crossing event at every density and can only lower the minimum energy. Strict decrease would contradict maximality. For any original minimizer the restriction therefore attains the pruned minimum and all deleted increments vanish. Thus the sum of~$\phi(h)\log(1/h)$ over absolute increments~$h$, with value zero at~$h=0$, is unchanged by pruning. This is the sum needed for differentiation in Section~\ref{sec:continuation}.

Let~$F$ indicate an active crossing in the pruned graph with both terminals forced active, and put~$r=\E_q F=r_q(H)$. Write~$F^{v,i}$ for the result of setting the state at~$v$ to~$i$ and define the influence~$I_v=\Prob_q(F^{v,1}\ne F^{v,0})$. If the site probabilities vary separately, conditioning on all sites except~$v$ shows that the partial derivative at the common density~$q$ is~$\E_q(F^{v,1}-F^{v,0})=I_v$, by monotonicity. Varying all probabilities together gives~$r'_q(H)=\sum_v I_v$. Write~$u$ for a minimizing potential, $h_e=|du(e)|$ and~$E=\En_\epsilon(H)$. For this pruned~$H$ and this~$u$, fix the packing and drawing of Section~\ref{sec:localbox} before sampling the sites. All constants below are independent of~$N$ and~$\epsilon$.

\subsection{A covariance bound}
For a Boolean event~$A$ determined by an adaptive randomized test with query probabilities~$d_v$, we have
\begin{equation}\label{eq:covquery}
 |\operatorname{Cov}_q(F,\mathbf1_A)| \le q(1-q)\sum_v d_v I_v\,.
\end{equation}
We give the resampling proof of the two-function inequality~\cite[Eq.~(6)]{OSSS} with the normalization used here. The signed indicator~$2\mathbf1_A-1$ takes values in~$\{-1,1\}$, and resampling a bit changes~$F$ with probability~$2q(1-q)I_v$. Run the test on a product configuration~$X$, with independent random seed. In a copy of~$X$ replace the queried entries in order by bits from an independent product configuration. Skip repeated queries. Write~$X^{(i)}$ for the copy after~$i$ replacements, $X^{(0)}=X$, and~$T$ for the number of queries.

At each stage the transcript records only the sites queried so far and their original values in~$X$. It excludes all replacement bits. Conditional on the seed and this transcript, the decision to stop or the choice of the next site is fixed. The unrevealed original bits still have their independent product law, since this transcript imposes conditions only on revealed bits. The replacement bits also have product law independently of the transcript. Hence the current copy has product law. In particular~$X^{(T)}$ is independent of the completed transcript, which determines~$\mathbf1_A$. Thus
\begin{equation*}
 \operatorname{Cov}_q(F,\mathbf1_A)=\E_q\left[\left(\mathbf1_A-\tfrac12\right)\sum_{i=1}^T\big(F(X^{(i-1)})-F(X^{(i)})\big)\right]\,.
\end{equation*}
First take absolute values and use~$|\mathbf1_A-1/2|=1/2$. Now condition on the seed and the transcript just before a query of~$v$. The original and fresh bits at~$v$ disagree with probability~$2q(1-q)$. The other coordinates of the copy are independent of these two bits and have product law, so the conditional probability that changing~$v$ affects~$F$ is~$I_v$. The conditional mean absolute change is therefore~$2q(1-q)I_v$. Summing over the queries weights this quantity by~$d_v$ for each~$v$. Each site is queried at most once, giving~\eqref{eq:covquery}.

\subsection{A test for escape from one box}
Fix~$0<L\le L_0$, where~$L_0\in(0,1)$ will depend only on~$D$. Consider a box~$P(z,L)$ containing a center of an original nonterminal of size at most~$L$. Let~$U$ be the set of all original nonterminals centered in this box. Let~$A$ be the event of Lemma~\ref{lem:escape} for this box. It is determined by the subgraph of~$H^\circ$ on centers in~$P(z,BL)$, increasing~$B$ if necessary, by the first-exit argument of that lemma.

There is a test of~$A$ whose query probabilities satisfy, for some~$\gamma>0$,
\begin{equation}\label{eq:localquery}
 d_v\le C\mathbf1_{\{z_v\in P(z,BL)\}} \min\{1,(s_v/L)^\gamma\}\,.
\end{equation}
Write~$z=(X,Y')$ and assign the real number
\begin{equation*}
 m(v)=\max\{|X_v-X|/L,\ |Y_v-Y'|/\psi(L)\}
\end{equation*}
to each vertex of the test subgraph. Pick~$a'$ uniformly in~$[1,2]$. Query both ends of each edge whose endpoint values of~$m$ straddle~$a'$ (including equality). Call these endpoints the seeds. Explore the active clusters of all active seeds in the test subgraph by querying neighbors until the clusters are fully determined. Every witness starts at a value at most one and reaches a value greater than two, since~$\psi(2L)\ge2\psi(L)$. Its cluster therefore contains an active seed. Conversely the test can check whether a discovered cluster meets both required sets of centers. This determines~$A$.

To estimate the chance of querying~$v$ in the test subgraph, let~$T=\sqrt{s_v L}$. It suffices to treat~$s_v/L$ smaller than a fixed positive constant. If a seed~$w$ lies in~$P(z_v,T)$ then~$s_w\le2T$ by disjointness, also for~$w=v$ since~$s_v\le T$. Both ends of its seed edge have coordinate distances~$O(T)$ and~$O(\psi(T))$ from~$z_v$. Their~$m$-values differ from~$m(v)$ by at most~$CT/L$, using~$\psi(T)/\psi(L)\le T/L$. This confines~$a'$ to a single interval about~$m(v)$ of length~$2CT/L$, regardless of the number of possible seeds.

The uniform choice of~$a^\prime$ makes the probability of the preceding alternative at most~$2CT/L$. If there is no such seed, a query of~$v$ requires an active neighbor~$u$ connected to a seed outside~$P(z_v,T)$. By Lemmas~\ref{lem:ellring} and~\ref{lem:boxgeometry}, $s_u\le C s_v$ and the coordinate distances to~$z_v$ are at most~$C s_v,C\psi(s_v)$. For~$s_v/L$ small enough, $C s_v\le T/2$, $C\psi(s_v)\le\psi(T)/2$, and hence~$P(z_u,T/2)\subseteq P(z_v,T)$. This forces an arm from~$u$ beyond its own box of scale~$T/2$. Apply Lemma~\ref{lem:powerarm} to these arm events without conditioning on the seeds. A union bound over at most~$D$ neighbors gives
\begin{equation*}
 d_v\le C\big(T/L+(s_v/T)^a\big)\le C'\,(s_v/L)^{\min\{1,a\}/2}\,.
\end{equation*}
Together with~$d_v\le1$ and the restriction to~$P(z,BL)$, this proves~\eqref{eq:localquery}.

\sect{What deletion costs}
The small center in~$P(z,L)$ gives~$s_v\le6L$ for all~$z_v\in P(z,2L)$, as in Lemma~\ref{lem:escape}. If such a site is adjacent to~$x$, its port touches the left wall, and its horizontal semiaxis is comparable to~$s_v$ by Lemma~\ref{lem:ellring}. The edge span bound gives~$X_v\le C'L$. Adjacency to~$y$ gives~$1-X_v\le C'L$ by the right wall. Choose~$L_0$ so small that~$1-2C'L_0>4L_0$. If all the internal centers of a simple terminal path lay in~$P(z,2L)$, its first and last would have horizontal separation at least~$1-2C'L$, greater than the box width. The same contradiction applies if the first and last internal vertices coincide. Hence every simple terminal path visiting~$U$ has a subpath in~$H^\circ$ from~$U$ to a center outside~$P(z,2L)$, even for boxes meeting a side or corner of the rectangle.

Let~$F_0$ be the crossing indicator after deleting~$U$, on the same configuration. When~$F-F_0=1$, an active simple terminal path exists and every such path visits~$U$. Its subpath just described witnesses~$A$, so~$(F-F_0)\mathbf1_A=F-F_0$. Both~$F_0$ and~$\mathbf1_A$ are increasing, so by positive association and Lemma~\ref{lem:escape},
\begin{align*}
 \operatorname{Cov}_q(F,\mathbf1_A)
 &=\operatorname{Cov}_q(F_0,\mathbf1_A)+(1-\Prob_q(A))\E_q(F-F_0)\\
 &\ge c\,\big(r-r_q(H-U)\big)\,.
\end{align*}
Write~$E_U=\sum_{e:e\cap U\ne\varnothing}\phi(h_e)$, counting each removed edge once. Restricting~$u$ gives~$\En_\epsilon(H-U)\le E-E_U$. Deletion preserves cofaciality and the size and degree bounds. By the definition of~$K$ and~$r=KE$,
\begin{equation*}
 r_q(H-U)\le K\En_\epsilon(H-U)\le r-KE_U\,.
\end{equation*}
If deletion disconnects the terminals, the first two quantities are both zero. Indeed, one may assign different constant values to the two terminal components without paying any energy. Combining these bounds with~\eqref{eq:covquery} and~\eqref{eq:localquery} gives
\begin{equation}\label{eq:deletioncharge}
 K E_U\le C\sum_{v:z_v\in P(z,BL)} \min\{1,(s_v/L)^\gamma\} I_v\,.
\end{equation}

\subsection{Summing over positions and scales}
Assign each edge~$e$ of~$H$ to one nonterminal endpoint~$v(e)$. At scale~$L\le L_0$ cover the plane by boxes~$P(z,L)$ on the rectangular grid of spacings~$L,\psi(L)$. Retain boxes containing a nonterminal center of size at most~$L$. Every edge with~$s_{v(e)}\le L$ occurs in at least one retained sum~$E_U$. The enlarged boxes~$P(z,BL)$ have bounded overlap since~$\psi(BL)\le B^2\psi(L)$. A center in such a box is within~$(B+1)L$ and~$(B^2+1)\psi(L)$ of the chosen small center in the two coordinates, so disjointness gives~$s_v\le C_B L$. Summing~\eqref{eq:deletioncharge} at this scale yields
\begin{equation*}
 K\sum_{e:s_{v(e)}\le L}\phi(h_e)\le C\sum_{v:s_v\le C_B L}\min\{1,(s_v/L)^\gamma\}I_v\,.
\end{equation*}
Now sum over~$L=L_0 2^{-j}$, $j\ge0$. For each~$v$ there are at most~$1+\log_2 C_B$ scales with~$s_v/C_B\le L<s_v$. For~$L\ge s_v$ the weights sum to at most~$(1-2^{-\gamma})^{-1}$ by counting from the smallest such scale. The right side is thus bounded after summation by~$C\sum_v I_v=C r'_q(H)$.

On the left, an edge assigned to a site of size~$s$ occurs at~$n(s)=\max\{0,1+\lfloor\log_2(L_0/s)\rfloor\}$ scales. The inequality~$\log(1/s)\le\log(1/L_0)+n(s)\log 2$ gives
\begin{equation}\label{eq:geomentropy}
 K\sum_e\phi(h_e)\log(1/s_{v(e)}) \le C\bigl(r+ r'_q(H)\bigr)\,,
\end{equation}
where the constant term costs~$KE\log(1/L_0)=r\log(1/L_0)$.

It remains to replace the packing size by the potential increment. Use the continuous value zero for~$\phi(h)\log(1/h)$ at~$h=0$. For~$h\ge s>0$ the replacement only decreases the logarithm. For~$0<h<s$, writing~$t=h/s$ gives~$\phi(h)\log(s/h)\le\phi(s)t^2\log(1/t)\le C\phi(s)$. Since at most~$D$ edges are assigned to a given vertex,
\begin{equation*}
 \sum_e\phi(h_e)\log\frac1{h_e}\le\sum_e\phi(h_e)\log\frac1{s_{v(e)}}+CD\sum_v\phi(s_v)\,.
\end{equation*}
The last sum is at most~$Y/\pi\le CE$ by Lemmas~\ref{lem:boxgeometry} and~\ref{lem:height}. Multiply by~$K$, apply~\eqref{eq:geomentropy} and divide by~$r=KE>0$ to obtain
\begin{equation}\label{eq:charge-result}
 \frac{1}{E}\sum_e \phi(h_e)\log\frac1{h_e} \le C_0\left(1+\frac{r'_q(H)}r\right)\,.
\end{equation}
The constant depends only on~$D$. In particular this estimate does not deteriorate as the number of vertices increases.

\subsection{Interpolation in the density and exponent}\label{sec:continuation}
\noindent\textit{Completion of the proof of
Theorem~\ref{thm:powergain}.} For fixed~$D$ and each integer~$N\ge0$ write
\begin{equation*}
 K_N(q,\epsilon)=\max_H \frac{r_q(H)}{\mathcal C_{2+\epsilon}(H)}
\end{equation*}
over the class in Section~\ref{sec:localbox}, retaining only networks with connected terminals. It suffices to take~$D\ge 2$ by enlarging the degree bound. Include the single terminal edge. The maximum is over finitely many abstract graphs up to relabeling, and each ratio is strictly positive when~$q>0$.

For a fixed graph put~$M(\epsilon)=\mathcal C_{2+\epsilon}(H)$ and~$P_\epsilon(u)=\sum_e|du(e)|^{2+\epsilon}$. The edge increments of a minimizer~$u_\epsilon$ are unique, since if two increment vectors differed, their midpoint would have strictly lower energy by strict convexity. They vary continuously with~$\epsilon$. In fact, any sequence of minimizing potentials at exponents tending to~$\epsilon$ has a convergent subsequence in~$[0,1]^{V(H)}$, and passage to the limit in the minimizing inequality against each fixed competitor gives a minimizer at~$\epsilon$. Uniqueness of increments identifies all subsequential limits of the increments.

For~$\epsilon,\epsilon+h\in[0,1]$ set~$\Delta_h P(u)=P_{\epsilon+h}(u)-P_\epsilon(u)$. Testing each problem at the other minimizer gives
\begin{equation*}
 \Delta_h P(u_{\epsilon+h})\le M(\epsilon+h)-M(\epsilon)\le\Delta_h P(u_\epsilon)\,.
\end{equation*}
After division by~$h\ne0$ the inequalities reverse for negative~$h$. Both outer quotients tend to the same limit by continuity of the increments and the mean value theorem, since~$s^{2+\epsilon}\log s$ extends continuously by zero to~$s=0$ uniformly in~$\epsilon$. Thus, with one-sided derivatives at the endpoints,
\begin{equation*}
 -\partial_\epsilon\log M(\epsilon)=\frac{\sum_e |du_\epsilon(e)|^{2+\epsilon}\log(1/|du_\epsilon(e)|)}{M(\epsilon)}\,.
\end{equation*}

Choose~$C_0\ge1$ as in~\eqref{eq:charge-result} and set
\begin{equation*}
 A=2C_0,\qquad q(\epsilon)=1/2-A\epsilon,\qquad \epsilon_0=\min\{1,(4A)^{-1},(\log 2)/C_0\}\,.
\end{equation*}
Then~$1/4\le q(\epsilon)\le1/2$ on~$[0,\epsilon_0]$. Write~$f_N(\epsilon)=\log K_N(q(\epsilon),\epsilon)$. Each graph contributes a continuously differentiable function~$\log r_{q(\epsilon)}(H)-\log M(\epsilon)$ on this compact interval. Their finite maximum is Lipschitz, hence absolutely continuous. At any interior differentiability point its derivative equals that of each maximizing function, since their difference from the maximum has a local extremum there.

Whenever~$\log30\le f_N\le\log100$, the upper bound implies~\eqref{eq:bootstrap} at that parameter. At almost every such parameter take any maximizing~$H$. Pruning preserves~$r_q(H)$ at every density, hence also its density derivative. As shown above, it preserves both the minimum energy and the logarithmic sum at this exponent. We may therefore apply~\eqref{eq:charge-result} to the derivative formula for this maximizer. With~$q=q(\epsilon)$ we obtain
\begin{equation*}
 f_N'(\epsilon)=-A\frac{r'_q(H)}{r_q(H)}-\partial_\epsilon\log M(\epsilon) \le C_0+(C_0-A)\frac{r'_q(H)}{r_q(H)}\le C_0\,,
\end{equation*}
where~$r'_q$ differentiates with respect to density and is nonnegative.

By Lemma~\ref{lem:terminal-fair}, $f_N(0)\le\log30$. If~$t$ were the first time~$f_N$ reached~$\log100$, continuity would give a last time~$s<t$ at which~$f_N(s)=\log30$. The derivative bound holds almost everywhere on~$[s,t]$, so~$\log(100/30)\le C_0(t-s)\le\log2$, a contradiction. For any~$t$ with~$f_N(t)>\log30$, integration from the last time with~$f_N=\log30$ gives~$f_N(t)\le\log30+\log2=\log60$.

\sect{The uniform conclusion}
For~$0<q<1/2$ choose
\begin{equation}\label{eq:epschoice}
 \epsilon=\min\{\epsilon_0,(1/2-q)/A\}>0\,.
\end{equation}
Then~$q\le q(\epsilon)$. By monotonicity,
\begin{equation*}
 r_q(H)\le60\mathcal C_{2+\epsilon}(H)
\end{equation*}
for any~$N$ large enough to contain~$H$. The constants~$A$ and~$\epsilon_0$ depend only on~$D$, since neither the local estimates nor~\eqref{eq:charge-result} depend on~$N$. If the terminals are disconnected, both sides vanish.

Set~$c_D=\min\{2\epsilon_0,1/A\}$. Then~$c_D(1/2-q)\le\epsilon$ in~\eqref{eq:epschoice}. Since a clipped potential has increments in absolute value at most one, each energy term is nonincreasing in the exponent. Taking minima gives~$\mathcal C_{2+\epsilon}(H)\le\mathcal C_{2+c_D(1/2-q)}(H)$. This proves~\eqref{eq:linearform}.\nobreak\hfill$\square$

\section{Sharpness below dimension two}\label{sec:diam}

The two sharpness assertions of Theorem~\ref{thm:BSnew} follow from the same construction. We arrange a sequence of disjoint rings, each made of four two-terminal networks. A uniform lower bound for a closed crossing of one network and independence across rings yield closed cycles at arbitrarily large distances. A bound on the number of triangles enclosed by a cycle in terms of its length controls the isoperimetric dimension. For this second estimate we must also consider cycles using the edges added to triangulate the faces.

In the first family, parallel branches make closed crossings likely even at a small closed density, and the critical probability approaches one. In the second, each branch contains a triangular-lattice board. The area exponent then approaches two from above, giving dimensions arbitrarily close to two from below while the critical probability remains strictly above one half.

\subsection{Parallel branches}
\begin{proposition}\label{thm:diamonds}
For every integer~$b\ge23$ there is a recurrent bounded-degree disk triangulation~$G_b$ with~$h(G_b)=0$ and
\begin{equation*}
 \Dim(G_b)=1+\frac{1}{\log_2 b}\,,
 \qquad
 \pc(G_b)\ge1-\left(\frac{4\log 2}{b}\right)^{1/3}>\frac12\,.
\end{equation*}
In particular~$\Dim(G_{128})=8/7$ and~$\pc(G_{128})\ge2/3$.
\end{proposition}

\sect{Construction of the blocks and rings}
Let~$D_0$ be a single edge with its endpoints as terminals. To form~$D_{n+1}$ place~$b$ branches in parallel between two new terminals. Each branch consists, in order, of an edge, two copies of~$D_n$ in series, and a final edge. Consecutive pieces share one terminal, giving three distinct internal junctions per branch. Different branches share only the two new terminals. Draw each child in a disk meeting the rest of the graph only at its terminals, with disjoint disk interiors. A simple terminal path stays in one branch, since a change of branch would revisit a terminal. Within that branch the three junctions force the path to traverse both children in order. By induction every such path has the same length~$L_{n+1}$, where
\begin{equation*}
 L_0=1,\qquad L_{n+1}=2L_n+2,\qquad L_n=3\cdot 2^n-2\,.
\end{equation*}
The two end edges keep the degree of a terminal equal to~$b$ at every positive depth. A junction has degree at most~$2b$.

For each~$n\ge2$, join four copies of~$D_n$ cyclically at four distinct corners to make a ring~$R_n$. Embed the rings in disjoint concentric annuli escaping to infinity. Inside each annulus draw a quadrilateral around the origin and place the four copies in thin disks along its sides, meeting only at consecutive corners. Join corresponding corners of~$R_n$ and~$R_{n+1}$ by four disjoint radial paths of length~$L_n$ with fresh internal vertices. Write~$H$ for the resulting plane graph.

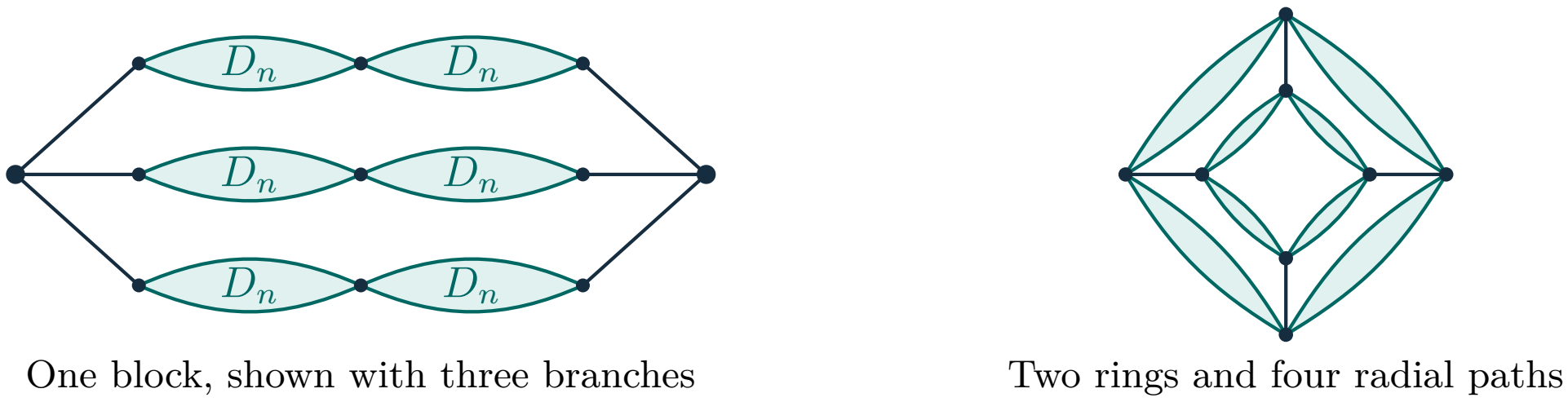
\begin{figure}[htbp]
\centering
\begin{tikzpicture}[x=1cm,y=1cm,thick,draw=ink,font=\small]
\begin{scope}[shift={(0,0)}]
\foreach \y in {-0.90,0,0.90}{
 \draw (0,0)--(1,\y) (4.6,\y)--(5.6,0);
 \foreach \x in {1,2.8}{
  \path[draw=accent,fill=light] (\x,\y) to[bend left=24] (\x+1.8,\y) to[bend left=24] cycle;
  \node[text=accent] at (\x+0.9,\y) {$D_n$};}
 \foreach \x in {1,2.8,4.6}{\fill[ink] (\x,\y) circle(1.6pt);}
}
\foreach \x in {0,5.6}{\fill[ink] (\x,0) circle(2.2pt);}
\node at (2.8,-1.65) {\footnotesize One block, shown with three branches};
\end{scope}
\begin{scope}[shift={(10.3,0)}]
\foreach \r in {0.68,1.3}{
 \foreach \a in {0,90,180,270}{
 \path[fill=light,draw=accent] (\a:\r) to[bend left=14] (\a+90:\r) to[bend left=14] cycle;
 }}
\foreach \a in {0,90,180,270}{
 \draw (\a:0.68)--(\a:1.30);
 \foreach \r in {0.68,1.30}{\fill[ink] (\a:\r) circle(1.65pt);}
}
\node at (0,-1.65) {\footnotesize Two rings and four radial paths};
\end{scope}
\end{tikzpicture}
\caption{A branch contains two copies of the preceding block in series.
The end edges keep the terminal degrees bounded through the recursion.
Each ring consists of four blocks.}\label{fig:parallel}
\end{figure}

Choose one simple terminal path in each of the four copies. Their union is a Jordan curve, since they meet only at the four corners. Each path is homotopic to its side relative to the endpoints in the corresponding disk. The curve therefore winds once around the origin and encloses all earlier rings. Figure~\ref{fig:parallel} shows the construction.

For~$j\ge1$ the two terminal paths exposed to the exterior of~$D_j$ follow the extreme branches, taking the exposed path of each child on the appropriate side. They meet only at their endpoints. The faces inside~$D_j$ consist of the child faces and one face between each pair of consecutive branches. Each such new face has a simple boundary of length~$2L_j$, formed by the two facing paths. In~$H$ the central face has perimeter~$4L_2$. Each face between successive rings follows two radial paths and one exposed path of each ring, so its perimeter is~$3L_n+L_{n+1}$. These boundaries are also simple. All perimeters are multiples of four, since~$L_1=4$ and~$L_n\equiv2\pmod 4$ for~$n\ge2$.

Fill a face of perimeter~$4m$ by an~$m$-by-$m$ square grid, identifying the boundary in cyclic order. In each unit square join a fresh center to its four corners. Here~$m\ge2$, so no new edge joins two old boundary vertices. Each old vertex has degree at most~$2b+2$ in~$H$ and gains at most three edges per incident face. Thus its new degree is at most~$4(2b+2)$, and each new vertex has degree at most eight. This gives a simple bounded-degree triangulation~$G_b$ of the plane. The rings escape to infinity and each region between successive rings contains finitely many cells, so the triangulation is locally finite.

\sect{Closed cycles in the rings at a fixed density}
Write~$q$ for the closed density. Let~$r_n$ be the probability of a closed crossing of~$D_n$ along its original edges, conditional on both terminals being closed. We have~$r_0=1$. Conditional on the new terminals being closed, a branch succeeds if and only if its three junctions are closed and both child blocks have closed crossings. Conditional on the junctions, the two child events use disjoint interiors. Given that the outer terminals are closed, the branches are independent and each succeeds with probability~$q^3r_n^2$. Taking the complement of simultaneous failure gives
\begin{equation}\label{eq:rec}
 r_{n+1}=1-(1-q^3r_n^2)^b\,.
\end{equation}
Set~$q=(4\log 2/b)^{1/3}$. Since~$b\ge23>32\log 2$, we have~$q<1/2$. If~$r_n\ge1/2$, then~$1-x\le e^{-x}$ and~\eqref{eq:rec} give~$r_{n+1}\ge1-\exp(-bq^3/4)=1/2$. Induction gives~$r_n\ge1/2$ for all~$n$.

Let~$E_n$ require all four corners of~$R_n$ to be closed and all four blocks to have closed crossings. Given the corner colors the four block interiors are independent, so~$\Prob_{1-q}(E_n)=q^4r_n^4\ge q^4/16$. The rings have disjoint vertex sets. Thus the events are independent and their probabilities have divergent sum. By the second Borel--Cantelli lemma, almost surely infinitely many~$E_n$ occur.

On~$E_n$, simple crossings of closed vertices concatenate to a cycle surrounding all earlier rings. Any path from its interior to its exterior must use a vertex of the cycle, even after the grid edges are added. Every vertex lies inside all sufficiently late rings, and each ring encloses finitely many vertices. Hence every open cluster is finite almost surely at~$p=1-q$. Monotonicity gives~$\pc(G_b)\ge1-q>1/2$ and rules out percolation at~$1/2$. Since~$G_b$ has bounded degree, Theorem~\ref{thm:iff} now gives recurrence.

\subsection{Area and isoperimetric dimension}\label{sec:area}
Put~$s=\log_2(2b)>2$. For a cycle~$C$ of~$G_b$ write~$a(C)$ for the number of triangles of~$G_b$ in its bounded complementary region. We first estimate~$a(C)$ in the skeleton~$H$, then extend the estimate to~$G_b$.

\begin{lemma}\label{lem:skeleton}
For some~$K_b<\infty$, all cycles~$C$ of~$H$ satisfy~$a(C)\le K_b|C|^s$.
\end{lemma}
\begin{proof}
Let~$F_n$ count the triangles between the two exposed terminal paths of~$D_n$, with~$F_0=0$. For~$n\ge1$, each of the~$b-1$ faces between consecutive branches has perimeter~$2L_n$, hence contributes~$4(L_n/2)^2=L_n^2$ triangles. Including the~$2b$ children gives~$F_n=2bF_{n-1}+(b-1)L_n^2$. Iteration gives
\begin{equation*}
\frac{F_n}{(2b)^n}=(b-1)\sum_{j=1}^n\frac{L_j^2}{(2b)^j}\asymp_b 1\qquad(n\ge1)\,.
\end{equation*}
The first summand is positive and~$L_j\le 3\cdot 2^j$, so the sum is bounded above by a constant times a geometric series of ratio~$4/(2b)<1$. Up to the outer boundary of~$R_n$, the central face contributes a fixed area, the rings contribute~$4\sum_{j=2}^n F_j$, and the intervening annuli contribute~$O(\sum_{j=2}^{n-1}L_j^2)$. The total is~$O_b((2b)^n)$.

\smallskip
\noindent\textit{Cycles in the skeleton.}
Suppose~$C$ uses a radial edge and let~$n$ be the largest ring index it meets. Every internal vertex of a radial path has degree two in~$H$, so~$C$ contains a whole radial path between~$R_{n-1}$ and~$R_n$. Hence~$|C|\ge L_{n-1}$. The cycle lies on or inside the outer boundary of~$R_n$, and~$(2b)^n=2^{ns}=O_b(L_{n-1}^s)$. This gives the bound.

Without radial edges,~$C$ lies in one ring. If it uses several blocks, it must leave each visited block through the other corner of that block, since a return to the entry corner would close the cycle. It therefore traverses all four blocks and has length~$4L_n$. The same area bound applies.

Otherwise choose a smallest recursive copy~$D_j$ containing~$C$. Within one branch the junctions are cut vertices, so a cycle confined to that branch would lie in a child. Thus~$C$ uses several branches. They meet only at the two terminals, and simplicity forces exactly one complete terminal path in each of two branches. Consequently~$|C|=2L_j$ and~$a(C)\le F_j=O_b(L_j^s)$.
\end{proof}

\begin{lemma}\label{lem:all}
For some~$K'_b<\infty$, all cycles~$C$ of~$G_b$ satisfy~$a(C)\le K'_b|C|^s$.
\end{lemma}
\begin{proof}
Work over~$\F$, taking the boundary of a triangle set to consist of edges incident to an odd number of its triangles. A finite filling of a given boundary is unique. Indeed, the difference of two fillings has zero boundary, so its coefficients agree on adjacent triangles. The dual is connected and infinite, forcing all coefficients of this finite chain to vanish. In particular the unique filling of a cycle consists of its interior triangles.

The edges used an odd number of times by a closed walk form an even-degree graph. One can therefore remove simple cycles successively until there are no edges left. The cycles are edge-disjoint and their total length is at most the length of the walk.

For a closed walk of length~$t\ge1$ in a grid disk, fill these cycles in the disk and add the fillings modulo two. Each step has~$\ell^1$ length one in grid coordinates, since a step to a cell center changes each coordinate by~$1/2$. The cycles and their interiors lie in the bounding box of the walk, which meets at most~$(t+2)^2$ unit squares. Each square has four triangles, so the resulting chain has size~$O(t^2)$. This proves the claim if~$C$ never meets~$H$, since then it lies in a single disk.

\smallskip
\noindent\textit{Replacing excursions.}
Otherwise split~$C$ at its visits to vertices of~$H$. Keep the edges of~$H$ unchanged. Each remaining excursion of length~$\ell_i$ lies in one grid disk. Replace it by a shortest boundary path with the same endpoints, possibly empty. The path has length at most~$2\ell_i$. Indeed, on the same or adjacent sides there is a boundary path of length equal to the~$\ell^1$ distance. On opposite sides the shorter boundary path has length at most~$2m$ while the distance is at least~$m$.

The resulting closed walk in~$H$ has length at most~$2|C|$. Decompose its odd edges into cycles of lengths~$d_j$. By Lemma~\ref{lem:skeleton} their fillings have total size at most~$K_b\sum_j d_j^s\le K_b(2|C|)^s$. Each excursion together with its replacement forms a closed walk of length at most~$3\ell_i$ in a single disk. Add the fillings of these walks to the preceding fillings. The replacement paths cancel modulo two, leaving boundary~$C$. By uniqueness,
\begin{equation*}
a(C)\le K_b(2|C|)^s+O\Big(\sum_i\ell_i^2\Big)=O_b(|C|^s)\,,
\end{equation*}
since~$\sum_i\ell_i\le|C|$ and~$s>2$.
\end{proof}

\sect{The optimal boundary exponent}
For any finite nonempty vertex set~$A$, let~$Z$ be the triangles incident to at least one vertex of~$A$. Every edge with an endpoint in~$A$ belongs to two such triangles and cancels. Each surviving edge has a triangle of~$Z$ on one side, whose third vertex must lie in~$A$. Both endpoints therefore lie in~$\bd A$, and there are at most~$\Delta(G_b)|\bd A|/2$ surviving edges. They form an even-degree graph, being the mod-two sum of triangle boundaries. Decompose them into edge-disjoint cycles~$C_i$. Their fillings sum to~$Z$ by uniqueness. Since the triangles in~$Z$ cover~$A$, Lemma~\ref{lem:all} gives
\begin{equation}\label{eq:iso}
 |A|\le3|Z|\le3\sum_i a(C_i)
 \le 3K'_b\Big(\sum_i |C_i|\Big)^s\le C_b|\bd A|^s\,.
\end{equation}
No connectivity assumption on~$A$ is needed.

Conversely, let~$A_n$ consist of the vertices strictly between the two exposed paths of one copy of~$D_n$ in~$R_n$. For a triangulated disk with~$I$ interior vertices, perimeter~$P$,~$E$ edges and~$F$ triangles, Euler's formula gives~$I+P-E+F=1$. Counting incidences gives~$3F=2E-P$, hence~$F=2I+P-2$. Every edge leaving~$A_n$ must end on one of the exposed paths. Thus
\begin{equation*}
 |A_n|=\tfrac12(F_n-2L_n+2)\asymp_b(2b)^n\,,
 \qquad |\bd A_n|\le 2L_n=O(2^n)\,.
\end{equation*}
For every~$\alpha>1/s$, the ratio~$|\bd A_n|/|A_n|^\alpha$ is~$O_{b,\alpha}((2/(2b)^\alpha)^n)$, and tends to zero since~$(2b)^{1/s}=2$. Taking~$\alpha=1$ gives~$h(G_b)=0$. By~\eqref{eq:iso} the exponent~$1/s$ itself is attained. Solving~$(d-1)/d=1/s$ gives~$\Dim(G_b)=s/(s-1)=1+1/\log_2 b$. For~$b=128$ this is~$8/7$, and~$4\log 2/128<1/27$ gives~$\pc(G_{128})\ge2/3$. This proves Proposition~\ref{thm:diamonds}.

The bound~\eqref{eq:iso} also implies the logarithmic condition in Benjamini and Schramm's conjecture with~$f(t)=C_b^{-1/s}t^{1/s}/\log(t+1)\to\infty$. For every~$b$ the dimension exceeds one, while~$1-(4\log 2/b)^{1/3}\to1$. This proves the supremum assertion in Theorem~\ref{thm:BSnew}.

\subsection{Dimensions arbitrarily close to two}\label{sec:boards}
We now replace each group of parallel branches by several copies of a Euclidean triangular-lattice board. This allows the area exponent to approach two while retaining a uniform crossing bound at each scale of a fixed construction.

\begin{proposition}\label{thm:boards}
For every even integer~$m\ge64$ put~$k=\lceil12\log m\rceil$,~$B=k(3m^2+2m)$ and~$\sigma=\log_m B$. There is a recurrent bounded-degree disk triangulation~$G^{(m)}$ with~$h(G^{(m)})=0$ and
\begin{equation*}
 \Dim(G^{(m)})=\frac{\sigma}{\sigma-1}\,,
 \qquad \pc(G^{(m)})\ge\frac12+\frac{1}{6(m+1)^2}\,.
\end{equation*}
For each~$1<d<2$ some even~$m\ge64$ satisfies~$d<\Dim(G^{(m)})<2$.
\end{proposition}

\begin{proof}
A board is a finite triangular-lattice parallelogram. In lattice coordinates it has vertices~$\{0,\ldots,m\}^2$, horizontal and vertical nearest-neighbor edges, and a southwest-to-northeast diagonal in every unit square. It has~$3m^2+2m$ edges. Start with a single edge~$X_0$. To construct~$X_n$ for~$n\ge1$, place~$k$ disjoint boards in parallel between two new terminals. Join the left terminal to every vertex on the left side of each board and the right terminal to every vertex on the right side. Draw each board and its two fans in a separate sector, with sectors meeting only at the terminals. Replace each board edge by a fresh copy of~$X_{n-1}$ in a thin disk along the edge, keeping the fan edges single as in Figure~\ref{fig:board}. The terminal degree is~$k(m+1)$ at every positive depth.

\begin{figure}[htbp]
\centering
\begin{tikzpicture}[scale=.62,font=\small]
\foreach \x in {0,...,5}{\draw[ink!55] (\x,0)--(\x,5);}
\foreach \y in {0,...,5}{\draw[ink!55] (0,\y)--(5,\y);}
\foreach \x in {0,...,4}{\foreach \y in {0,...,4}{
 \draw[ink!55] (\x,\y)--(\x+1,\y+1);}}
\foreach \y in {0,...,5}{
 \draw[ink!70] (-2,2.5)--(0,\y) (5,\y)--(7,2.5);}
\draw[accent,very thick] (-2,2.5)--(0,1)--(1,2)--(2,2)--(3,3)--(4,3)--(5,4)--(7,2.5);
\foreach \x/\y in {-2/2.5,0/1,1/2,2/2,3/3,4/3,5/4,7/2.5}
 {\fill[accent] (\x,\y) circle(2.6pt);}
\node[left] at (-2,2.5) {$s$};
\node[right] at (7,2.5) {$t$};
\end{tikzpicture}
\caption{A board with five columns of cells for illustration. The first and last highlighted edges belong to the fans. If all marked vertices are closed, closed crossings of the highlighted child blocks give a closed path from~$s$ to~$t$.}
\label{fig:board}
\end{figure}
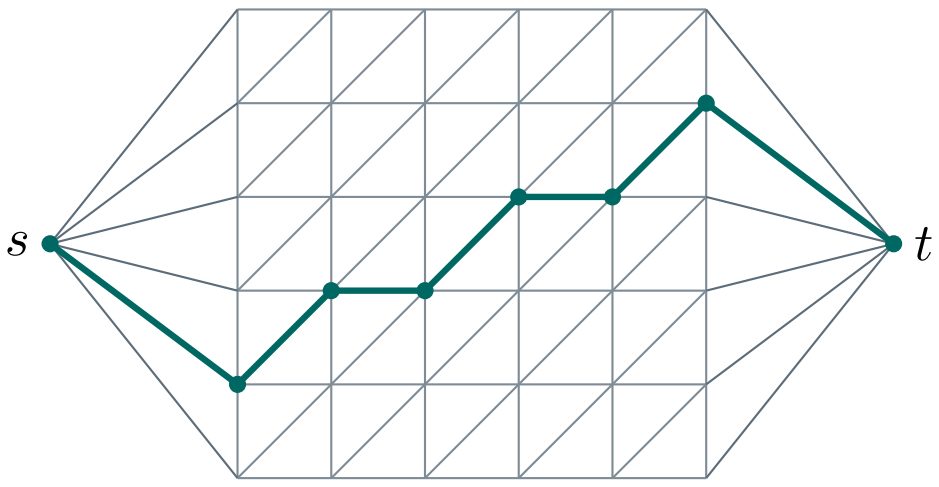

\smallskip\noindent\emph{Crossing probabilities.}
Set~$q=1/2-1/(6(m+1)^2)$. The unexpanded board is a triangulated disk with four marked corners. By the crossing alternative in Section~\ref{sec:quad}, exactly one of a closed horizontal crossing and an open vertical crossing occurs. Reflection in the main diagonal followed by exchange of colors interchanges the events and preserves the fair law. Each therefore has fair probability~$1/2$. Use independent uniform labels on the board vertices, declaring a vertex closed when its label is below the chosen density. The chance that any color changes as the closed density decreases from~$1/2$ to~$q$ is at most~$(m+1)^2(1/2-q)=1/6$. Thus the probability of a closed horizontal crossing at~$q$ is at least~$1/3$.

Let~$u_n$ be the probability of a closed crossing of~$X_n$ given that both terminals are closed. We prove~$u_n\ge1-m^{-3}$ by induction, starting with~$u_0=1$. For one board, first reveal only its board vertices. If there is a closed horizontal crossing of the unexpanded board, choose a simple one by a fixed rule depending only on the revealed colors. It has fewer than~$(m+1)^2$ edges. Given the revealed colors, each selected edge has two closed endpoints and an unexamined child interior. Its conditional probability of failing to lift is~$1-u_{n-1}\le m^{-3}$. The union bound puts the conditional probability of any failure below~$(m+1)^2m^{-3}\le4/m<1/12$.

After averaging over the revealed colors, the probability that this board supplies a crossing is at least~$1/3-1/12=1/4$. The fans connect the lifted path to the closed terminals. Given those terminal colors, the~$k$ boards with their children use disjoint sets of random vertices. Hence
\begin{equation*}
1-u_n\le(3/4)^k\le m^{-12\log(4/3)}\le m^{-3}\,,
\end{equation*}
since~$12\log(4/3)>3$.

Arrange four copies of~$X_n$ in each ring for~$n\ge2$ as before. Let~$M_n$ be the shortest terminal distance in~$X_n$. A simple terminal path stays on one board. Each child it enters must be traversed between distinct endpoints, since it can leave only at an endpoint and cannot revisit its entry vertex. After deleting the two fan edges and replacing each child traversal by its board edge, we obtain a path advancing~$m$ columns, by at most one column per step. Thus the original path has length at least~$mM_{n-1}+2$. Each exposed terminal path follows one extreme row of an outermost board, using an exposed path in each of its~$m$ children. By induction both exposed paths attain this bound. In particular,
\begin{equation*}
M_0=1,\qquad M_n=mM_{n-1}+2=m^n+2\frac{m^n-1}{m-1}\asymp_m m^n\,.
\end{equation*}

Use radial paths of length~$M_n$ from ring~$n$ to ring~$n+1$. The event that all four ring corners are closed and all four blocks have closed crossings has probability~$q^4u_n^4\ge q^4(1-m^{-3})^4$. These events are independent across rings. The same winding and Borel--Cantelli arguments as for~$R_n$ give infinitely many enclosing cycles of closed vertices almost surely. They exclude percolation at~$1-q$ after any planar filling of the faces by finite disks.

\smallskip\noindent\emph{Filling and dimension.}
A board vertex meets at most six child terminals and one fan edge. A ring corner meets two block terminals and at most two radial edges. Since each block terminal has degree at most~$k(m+1)$, all skeleton degrees are at most~$6k(m+1)+1$. At depth~$j\ge1$, each replaced board edge exposes a path of length~$M_{j-1}$ on either side. The new faces have perimeters~$3M_{j-1}$ for board triangles,~$M_{j-1}+2$ for fan triangles and~$2M_j$ between consecutive boards. Replacing each edge of a facial triangle by its exposed path preserves simplicity, since the child disks meet only at common endpoints. The facing paths of consecutive boards meet only at the terminals. All these perimeters are three or even, since~$M_0=1$ and~$M_i$ is even for~$i\ge1$. The central and inter-ring faces have even perimeters~$4M_2$ and~$3M_n+M_{n+1}$.

Leave triangles unchanged and cone faces of length four or six to a fresh center. For perimeter~$2t\ge8$ use a rectangular grid with side lengths~$\lfloor t/2\rfloor,\lceil t/2\rceil$, subdividing each cell by a center. Both lengths are at least two, so no new edge joins two old vertices. Each old vertex gains at most three edges per incident face, and each new vertex has degree at most eight. The rings escape to infinity, giving a locally finite bounded-degree disk triangulation~$G^{(m)}$. The crossing estimate gives~$\pc(G^{(m)})\ge1-q>1/2$, and Theorem~\ref{thm:iff} gives recurrence.

Let~$J_n$ count the triangles between the two exposed paths of~$X_n$, with~$J_0=0$. There are~$B$ child disks and, for fixed~$m$, a bounded number of new faces of perimeter~$O_m(M_n)$. The number of triangles added inside each face is at most the square of its perimeter. Hence~$0\le J_n-BJ_{n-1}\le C_m M_n^2$. At level one each board alone contains~$2m^2$ triangles, so~$J_1>0$. Iteration gives
\begin{equation*}
0<\frac{J_1}{B}\le \frac{J_n}{B^n} \le C'_m\sum_{i=1}^n (m^2/B)^i\le C''_m\qquad(n\ge1)\,,
\end{equation*}
where~$B>m^2$. Thus~$J_n\asymp_m B^n$. The area up to the outer boundary of ring~$n$ is~$O_m(B^n)$, since the rings contribute~$4\sum_{i=2}^n J_i$ and the regions between them contribute~$O_m(\sum_{i=2}^{n-1}M_i^2)$ in addition to the fixed central face.

Again write~$a(C)$ for the number of triangles inside~$C$, now counted in~$G^{(m)}$. First take a skeleton cycle~$C$. If~$C$ uses a radial path and the largest ring index it meets is~$n$, its length is at least~$M_{n-1}$. If it uses several blocks of a single ring and no radial path, it traverses all four and has length at least~$4M_n$, as in Lemma~\ref{lem:skeleton}. In either case~$a(C)=O_m(B^n)=O_m(|C|^\sigma)$, since~$B=m^\sigma$ and~$M_{n-1}\asymp_m m^n$.

In the remaining case choose a smallest recursive copy~$X_j$ containing~$C$. The fan edges at this level form two disjoint stars. In particular they contain no cycle. Thus~$C$ uses a child and, by minimality, also an edge outside that child. A maximal segment in the child joins its two distinct terminals, since those are its only attachments and~$C$ is simple. Hence~$|C|\ge M_{j-1}$ and~$a(C)\le J_j=O_m(M_{j-1}^\sigma)$.

To repeat the projection in Lemma~\ref{lem:all}, write~$u\le v\le2u$ for the side lengths of a grid rectangle. For endpoints on opposite sides, the shorter boundary path has length at most~$u+v\le3u$, while any excursion has length at least~$u$. For endpoints on the same or adjacent sides, use the boundary path of length equal to their~$\ell^1$ distance. A coned face has at most six triangles and its shorter boundary paths have length at most three. Thus projection increases lengths by at most a factor of three and each excursion of length~$\ell$ still costs~$O(\ell^2)$ triangles. Since~$\sigma>2$, summing the fillings gives~$a(C)=O_m(|C|^\sigma)$ for every cycle of~$G^{(m)}$.

Applying the mod-two boundary argument of~\eqref{eq:iso} now gives~$|A|\le K_m|\bd A|^\sigma$ for every finite~$A$, with a constant depending only on~$m$. For the vertices~$A_n$ strictly between the exposed paths of~$X_n$ in ring~$n$, the disk count gives
\begin{equation*}
|A_n|=\tfrac12(J_n-2M_n+2)\asymp_m B^n,\qquad |\bd A_n|\le 2M_n=O_m(m^n)\,.
\end{equation*}
For every~$\alpha>1/\sigma$, we have~$m/B^\alpha<1$, so~$|\bd A_n|/|A_n|^\alpha\to0$. Taking~$\alpha=1$ gives~$h(G^{(m)})=0$. The optimal exponent in the lower bound for~$|\bd A|$ is~$1/\sigma$, giving~$\Dim(G^{(m)})=\sigma/(\sigma-1)$. Finally,
\begin{equation*}
\sigma=2+\frac{\log(k(3+2/m))}{\log m}\longrightarrow2 \qquad\text{as }m\longrightarrow\infty\,,
\end{equation*}
since~$k=\lceil12\log m\rceil$. As~$\sigma>2$, the dimensions are strictly below two and tend to two.
\end{proof}

\sect{Dependence of the finite estimate on its parameters}
The degree bound in Proposition~\ref{thm:boards} grows with~$m$. No single exponent~$t>2$ works for all~$0<q<1/2$ and all degree bounds in Theorem~\ref{thm:powergain}. Indeed, fix~$t>2$ and choose an even~$m\ge64$ so large that~$\sigma<t$, equivalently~$B<m^t$. As~$n$ varies, keep this~$m$ and the density~$q=1/2-1/(6(m+1)^2)$ from the proof of Proposition~\ref{thm:boards} fixed.

Give the two terminals of~$X_n$ values zero and one. At every recursive step, if the terminals have values~$a,b$, give column~$i$ of each board the value~$a+(b-a)i/m$. This assigns intermediate values in~$[0,1]$ and gives every fan edge zero increment. Each board edge changes the column by at most one, so the absolute difference between the terminals of each child is at most~$|b-a|/m$. Induction gives absolute increments at most~$m^{-n}$ on the~$B^n$ copies of~$X_0$.

For~$n\ge1$ place~$n$ copies of~$X_n$ in parallel with only the two terminals shared. The resulting plane network~$H_n$ is simple since~$X_n$ has no edge joining its terminals. The terminals are cofacial and all nonterminal degrees are bounded in terms of~$m$ alone. The preceding trial functions agree at the terminals, so their energies add. Exchanging the names of the colors identifies the conditional crossing probability~$u_n$ with~$r_q(X_n)$. Every simple terminal path stays in one copy, and the copies have independent interiors. Consequently,
\begin{equation*}
\mathcal C_t(H_n)\le n(B/m^t)^n\longrightarrow0, \qquad 1-r_q(H_n)=(1-u_n)^n\le m^{-3n}\longrightarrow0\,.
\end{equation*}
Thus for this fixed~$q$ and degree bound, no finite constant multiplying~$\mathcal C_t$ can bound~$r_q$ on all the networks~$H_n$.

\section{Minimum degree six without an upper degree bound}\label{sec:six}
We prove Theorem~\ref{thm:six}. For bounded degrees it follows from Theorem~\ref{thm:BSnew} and a disk isoperimetric inequality. The difficulty with unbounded degrees is that routing a flow around a primal vertex can be arbitrarily expensive. We shall work directly on the trivalent dual. A curvature count gives an energy estimate with weights that decay away from a fixed root and the vertices of degree greater than six. A surrounding cycle through an edge far from this marked set must contain a long path in a flat region, where we can use subcritical percolation on the triangular lattice.

To see the connection with Theorem~\ref{thm:BSnew}, let~$S$ be a nonempty finite set of vertices and let~$A$ consist of the triangles incident to~$S$. In the mod-two boundary of~$A$ every edge meeting~$S$ cancels. Each surviving edge has both endpoints in~$\bd S$. As in the proof of~\eqref{eq:iso}, decompose the boundary into edge-disjoint cycles of lengths~$n_i$. Their disks cover~$A$ because the sum of the disks and~$A$ modulo two is a finite two-chain with zero boundary, hence zero.

Write~$V_i,f_i$ for the numbers of vertices and triangles in the~$i$th disk. Its boundary is a simple cycle and all its interior vertices retain their degrees. The inequality of Angel, Benjamini and Horesh~\cite{ABH}, in the form of~\cite[Lemma~10]{HP}, gives~$V_i\le n_i^2/12+n_i/2+1$. Thus Euler's formula gives~$f_i=2V_i-n_i-2\le n_i^2/6$. Counting incidences with~$S$ gives~$6|S|\le3|A|$. The boundary edges form a simple planar graph on~$\bd S$, so~$\sum_i n_i\le3|\bd S|$. Combining these estimates yields
\begin{equation*}
  2|S|\le |A|\le\frac16\sum_i n_i^2\le\frac16\Big(\sum_i n_i\Big)^2\le\frac16(3|\bd S|)^2\,.
\end{equation*}
Consequently~$|\bd S|\ge (2/\sqrt3)|S|^{1/2}$ and~$\Dim(G)\ge2$. This proves the theorem when~$\Delta(G)<\infty$. The following argument applies without this restriction.

\subsection{Combining flow and probability bounds}
Fix a vertex~$o$ and a face~$F_o$ incident to it. Mark the barycenter~$z=b_{F_o}$. Given a unit flow~$J$ from~$F_o$ to infinity on the dual, set~$\alpha(uv)=J(e^*)$ for~$e=uv$, orienting the dual edge~$e^*$ from the face on the left of~$uv$ to that on the right. Along a counterclockwise cycle these dual edges point out of its disk. Summing~$\Div J$ over the finitely many faces inside cancels all interior contributions. The period is therefore one if the cycle surrounds~$z$ and zero otherwise. Since the computation uses the global flow, restricting~$\alpha$ to a subgraph preserves this identity on every cycle that remains.

Fix a color of density~$q\le1/2$, writing~$\Prob_q$ for its product law. For an edge set~$L$, let~$G[L]$ consist of those edges and their endpoints. Write~$\mathcal S(L)$ for the event that a cycle of the specified color in~$G[L]$ surrounds~$z$. Suppose that~$b_e$ bounds the probability that such a cycle in the whole graph uses~$e$.

For finite~$L$ put~$L_0=\{e\in L:|J(e^*)|^2\le b_e\}$. The choice of~$L_0$ is made before any colors are sampled. A cycle witnessing~$\mathcal S(L)$ either lies in~$G[L_0]$ or uses an edge of~$L\setminus L_0$. Lemma~\ref{lem:sixblocks} applies to the first event by the period computation. A union bound on the remaining edges gives
\begin{equation}\label{eq:sixminimum}
 \begin{aligned}
 \Prob_q(\mathcal S(L))
 &\le 15\sum_{e\in L_0}|J(e^*)|^2+\sum_{e\in L\setminus L_0}b_e\\
 &\le 15\sum_{e\in L}\min\{|J(e^*)|^2,b_e\}\,.
 \end{aligned}
\end{equation}
Every cycle is finite, so increasing finite exhaustions give the same estimate for arbitrary~$L$. We shall make the last sum finite even when the full quadratic energy diverges.

\subsection{Curvature and the dual boundary}\label{sec:sixgeo}
\begin{lemma}\label{lem:sixgeo}
Let~$G$ be a locally finite triangulation of the open disk, with~$\deg_G(v)\ge 6$ at every vertex. Give each face the metric of a unit equilateral triangle and use the induced path metric on the surface. Fix a vertex~$o$ and let
\begin{equation*}
  Z=\{o\}\cup\{v:\deg_G(v)>6\},\qquad
  d(F)=\operatorname{dist}(b_F,Z),\qquad w(F)=e^{-a d(F)}\,,
\end{equation*}
where~$b_F$ is the barycenter of the face~$F$ and~$a>0$. For every finite set~$A$ of vertices of the dual graph, let~$\partial_E A$ be the set of dual edges with exactly one endpoint in~$A$. Then
\begin{equation*}
  \sum_{F\in A}w(F)\le C_a |\partial_E A|\,.
\end{equation*}
The constant~$C_a$ is independent of the triangulation and the root.
\end{lemma}

\begin{proof}
Regard~$A$ as a sum of primal triangles modulo two. Its boundary consists of the primal edges crossed by~$\partial_E A$. This finite even graph decomposes into edge-disjoint cycles~$C_i$ of~$G$, of lengths~$n_i$ with~$\sum_i n_i=|\partial_E A|$. Each~$C_i$ bounds a finite triangulated closed disk~$D_i$ by local finiteness in the plane. The sum modulo two of these disks equals~$A$, since the difference is a finite two-chain with zero boundary. Its coefficients agree across every edge, so they vanish by connectedness and infinitude of the dual. In particular, the disks cover~$A$.

Consider one disk~$D$ of boundary length~$n$ with~$V$ vertices,~$m$ edges and~$f$ triangles. Since~$3f=2m-n$ and~$V-m+f=1$, we have~$f=2V-n-2$. Let~$t_v$ count triangles in~$D$ incident to~$v$. At the~$V-n$ interior vertices,~$t_v=\deg_G(v)$. Subtracting~$6(V-n)$ from~$\sum_v t_v=3f$ gives
\begin{equation*}
   \sum_{v\in(\operatorname{int}D)\cap V(G)}(\deg_G(v)-6)
        +\sum_{v\in\partial D\cap V(G)}t_v=3n-6\,.
\end{equation*}
All terms are nonnegative. For~$k\ge7$ one has~$k\le7(k-6)$. Only an interior root of degree six can contribute marked interior incidences with zero excess. Hence
\begin{equation*}
  \sum_{v\in Z\cap\operatorname{int}D}t_v+
  \sum_{v\in\partial D\cap V(G)}t_v\le 7(3n-6)+6\le 21n\,.
\end{equation*}

\sect{Counting triangles near the boundary or a marked vertex}
Fix~$R\ge0$ and put~$K=\partial D\cup(Z\cap\operatorname{int}D)$. For a face~$F\subset D$ with~$d(F)\le R$, the intrinsic distance in~$D$ from~$b_F$ to~$K$ is at most~$R$. Indeed, a path to~$Z$ that leaves~$D$ first meets~$\partial D$, and we may take the infimum over all paths. Reverse a shortest path from~$b_F$ to~$K$, which exists by compactness of the polyhedral disk. The reversed path avoids~$K$ after its starting point, since a second hit would shorten the original path.

Near the starting point the disk is a Euclidean cone or a boundary sector, with a half-disk at an interior point of a boundary edge. The path initially follows a radius, since only a radial segment realizes the distance from the apex. After removing a short initial portion, the remaining compact segment is covered by finitely many Euclidean charts, since it avoids the boundary and every vertex it meets has degree six. Unfold the triangles along the path into the unit triangular tiling. The path develops to a straight segment because it is locally shortest.

If the starting point is a vertex~$v$, choose one of its~$t_v$ sectors containing the initial direction. Place the corresponding triangle in the tiling. A direction along an edge gives the same initial segment in either adjacent sector. The developed barycenter determines the direction and length from the placed vertex. If the starting point lies inside a boundary edge, place that edge and its incident triangle instead. The segment must be perpendicular to the edge, since otherwise sliding the initial point along the edge shortens a small initial portion. Orthogonal projection of the developed barycenter now determines the starting point as well.

In either case there are at most~$C(1+R)^2$ possible developed barycenters for the chosen placement. The corresponding tiling triangles have disjoint interiors, fixed positive area and lie in a disk of radius~$R+2$ about a vertex of the placed triangle. Once the initial sector or edge is fixed, two paths with that developed endpoint have the same start and initial direction. They cannot first separate in the flat part, by uniqueness of straight continuation there. Thus each developed barycenter gives at most one face~$F$. There are at most~$21n$ choices of vertex sector and~$n$ choices of boundary edge. Thus at most~$Cn(1+R)^2$ faces of~$D$ have~$d(F)\le R$.

Group the distances into intervals~$[j,j+1)$. Applying the count with~$R=j+1$ yields
\begin{equation*}
   \sum_{F\subset D}w(F)\le C n\sum_{j\ge0}e^{-aj}(j+2)^2\le C_a n\,.
\end{equation*}
Summing over the covering disks proves the estimate.
\end{proof}

\subsection{A weighted unit flow and the flat regions}\label{sec:sixflow}
Let~$G^*$ be the trivalent dual. Write~$e^*=FF'$ when~$e$ separates the primal faces~$F,F'$, and put
\begin{equation*}
 d_e=\min\{d(F),d(F')\},\qquad
 w_e=e^{-a d_e}=\max\{w(F),w(F')\}\,.
\end{equation*}
The neighboring face centers have distance at most one. Thus~$w_e\le e^a w(F)$ at either endpoint of the dual edge.

\begin{lemma}\label{lem:sixflow}
For every~$a>0$ there exists a signed unit flow~$J$ from~$F_o$ to infinity on~$G^*$ such that
\begin{equation}\label{eq:sixflow}
                    \sum_e w_e |J(e^*)|^{3/2}<\infty\,.
\end{equation}
\end{lemma}
\begin{proof}
Fix an orientation of each dual edge and put~$df(FF')=f(F)-f(F')$. For a finitely supported real function~$f$ on dual vertices set~$X=\sum_F w(F)|f(F)|^3$. Apply Lemma~\ref{lem:sixgeo} to~$A_s=\{F:|f(F)|^3>s\}$ and integrate over~$s\ge0$. Each face contributes its weight times~$|f(F)|^3$ on the left. An edge lies in~$\partial_E A_s$ precisely for levels between its endpoint values of~$|f|^3$, up to endpoints. We obtain
\begin{align*}
 X &\le C_a\sum_{FF'}\big| |f(F)|^3-|f(F')|^3\big|\\
   &\le 3C_a\sum_{e^*=FF'} |df(e^*)|\big(|f(F)|^2+|f(F')|^2\big)\,.
\end{align*}
For H\"older's inequality place~$w_e^{-2/3}$ on~$|df|$ and~$w_e^{2/3}$ on the second factor. The latter satisfies
\begin{align*}
 \sum_{e^*=FF'}w_e\big(|f(F)|^2+|f(F')|^2\big)^{3/2}
 &\le \sqrt2\sum_F |f(F)|^3\sum_{e^*\ni F}w_e\\
 &\le 3\sqrt2 e^a X\,,
\end{align*}
since the dual has degree three and~$w_e\le e^a w(F)$ at each endpoint. Using exponents~$3$ and~$3/2$ now gives
\begin{equation*}
 X\le C'_a\left(\sum_e w_e^{-2}|df(e^*)|^3\right)^{1/3}X^{2/3}\,.
\end{equation*}
If~$X=0$ then~$f=0$. Otherwise divide by~$X^{2/3}$ and use~$X\ge w(F_o)|f(F_o)|^3\ge e^{-a}|f(F_o)|^3$. In both cases
\begin{equation*}
 |f(F_o)|\le C''_a\left(\sum_e w_e^{-2}|df(e^*)|^3\right)^{1/3}\,.
\end{equation*}

Thus~$(w_e^{-2/3}df(e^*))_e\mapsto f(F_o)$ is well defined and bounded on the subspace of weighted gradients in~$\ell^3$. Extend it by Hahn--Banach and represent the extension by~$k\in\ell^{3/2}$. Put~$J(e^*)=w_e^{-2/3}k(e^*)$ in the chosen orientation and extend antisymmetrically. For every finitely supported~$f$,
\begin{equation*}
 f(F_o)=\sum_e J(e^*)df(e^*)=\sum_F f(F)\Div J(F)\,.
\end{equation*}
The last equality collects the finitely many terms incident to the support of~$f$. Testing on singleton indicators gives~$\Div J(F)=\mathbf1_{\{F=F_o\}}$. Finally~$w_e|J(e^*)|^{3/2}=|k(e^*)|^{3/2}$, which is summable.
\end{proof}

\subsection{An exponential bound for a prescribed edge}
\begin{lemma}\label{lem:sixflat}
For each~$0<q<1/2$ there exist~$c_q>0$ and~$C_q<\infty$ such that every primal edge~$e$ satisfies
\begin{equation}\label{eq:sixflat}
 \Prob_q\!\left(\begin{array}{c}\text{a cycle of the specified color}\\[-1pt]
 \text{surrounds $z$ and uses $e$}\end{array}\right)\le C_q e^{-c_q d_e}\,.
\end{equation}
\end{lemma}
\begin{proof}
Extend the graph distance from~$o$ affinely over each triangle. Its vertex values are equal or take two consecutive integer values, so the gradient norm is zero or the reciprocal altitude~$2/\sqrt3$. The extension is therefore~$2/\sqrt3$-Lipschitz for the path metric. All vertices of triangles meeting a fixed metric ball thus lie in a finite graph ball. By local finiteness only finitely many triangles meet the metric ball. Closed balls are compact, so the surface is complete.

The link at~$v$ is a circle of length~$\deg_G(v)\pi/3\ge2\pi$, so the link condition holds. The surface is simply connected with finitely many cell shapes. By~\cite[Theorem~II.5.4 and Lemma~II.5.6]{BH} it is CAT(0), as observed for these triangulations in~\cite[Section~4]{ABH}.

\sect{Developing a flat ball}
An open metric ball~$B$ containing no vertex of degree greater than six is locally Euclidean. CAT(0) comparison gives convexity and a continuous contraction along geodesics to the center. Continue a chart at the center along paths by matching charts on overlaps. Continuation around a loop in one chart is trivial. Subdividing a homotopy into rectangles each mapped into one chart gives invariance under homotopies fixing the endpoints. Since~$B$ is contractible, this defines a single-valued local isometry~$B\to\mathbb R^2$.

The geodesic between any two points of~$B$ stays in~$B$ and develops to a locally straight path, hence to a straight segment of the same length. Thus the development preserves distances and is injective. Its image fills the Euclidean disk of the given radius. In fact, a radial segment shorter than the radius lifts as long as it stays in the image. At a putative first exit, points along the lift form a Cauchy sequence, whose limit by completeness is still in~$B$ since its distance from the center is smaller than the radius. A chart there extends the lift.

Place part of one face in the unit triangular tiling. For any other face meeting~$B$, join interior points of the two faces by a polygonal path in~$B$ avoiding vertices and transverse to edges. At each of its finitely many crossings the next triangle develops by reflection in the common edge. Thus the vertices and full edges in~$B$ map to a subgraph of the triangular lattice.

\sect{Extracting a lattice path}
Let~$u$ be an endpoint of~$e$. It lies within distance one of either incident barycenter, so~$\operatorname{dist}(u,Z)\ge d_e-1$. Since~$o\in Z$ and~$\operatorname{dist}(o,z)\le1$, also~$\operatorname{dist}(u,z)\ge d_e-2$. If~$d_e\ge12$, the open ball of radius~$d_e/2$ about~$u$ is flat and misses~$z$. A cycle in this ball contracts there and thus cannot surround~$z$. A surrounding cycle through~$e$ must therefore have a vertex at distance at least~$d_e/3$ from~$u$. Otherwise every point of the cycle would be within~$d_e/3+1<d_e/2$ of~$u$, by the unit edge lengths. The same bound keeps the initial path from~$u$ through its first such vertex inside the ball. The development takes this path to one reaching Euclidean distance at least~$d_e/3$. The development was chosen before sampling the colors. Its injectivity transports the product law on the vertices of the ball to the corresponding lattice sites. Extend these colors independently to the whole lattice.

\sect{Exponential decay on the lattice}
Write~$\mathbb T$ for the unit triangular lattice. Its site threshold is~$1/2$~\cite[Section~1]{SW}. In lattice coordinates it is~$\mathbb Z^2$ with six fixed neighbor displacements. The augmented cluster of the origin in~\cite[Section~7]{AB} consists of the origin and the union of the clusters of its six neighbors. It contains the ordinary cluster. If the latter is infinite with probability~$\theta(q)$, the augmented cluster is infinite with probability between~$\theta(q)$ and~$6\theta(q)$ by translation invariance and a union bound over the neighbors. Thus the thresholds coincide. Theorem~7.3 of~\cite{AB} identifies this threshold with that for divergence of its mean size. Hence the ordinary cluster has finite mean size at~$q<1/2$.

For completeness, let~$h(r)$ be the probability of a path of the specified color from the origin to lattice graph distance at least~$r$. Let~$B_R$ and~$S_R$ be the closed ball and sphere for this graph distance. Finite expected cluster size implies~$\sum_{x\in\mathbb T}\Prob_q(0\leftrightarrow x)<\infty$, where the connection uses the specified color. Choose an integer~$R\ge1$ so that
\begin{equation*}
 \lambda=6\sum_{x\in S_R}\Prob_q(0\leftrightarrow x)<1\,.
\end{equation*}
Explore the cluster~$K$ of the origin inside~$B_R$. Test the origin first, then only untested neighbors in~$B_R$ of sites already connected to it by the specified color. If the origin has the other color, then~$K=\varnothing$ and no arm occurs. For an integer~$r\ge0$, an arm to distance~$R+1+r$ has a last vertex~$x$ in~$K$. Its next vertex~$y$ must lie outside~$B_R$, since a vertex of the specified color inside~$B_R$ adjacent to~$K$ belongs to~$K$. Thus~$x\in S_R$, and the remaining path from~$y$ avoids~$K$ and reaches distance at least~$r$ from~$y$.

For fixed nonempty~$K$, the exploration prescribes the specified color on~$K$ and the other color on~$B_R\cap\bd K$. All other sites retain their independent laws. For a fixed exit edge~$xy$, resampling~$B_R\cap\bd K$ independently at density~$q$ can only help a continuation from~$y$ avoiding~$K$. Such a path is unaffected by resampling~$K$ as well. Dropping the avoidance condition now gives the unrestricted arm event from~$y$, of probability~$h(r)$ by translation invariance. There are at most~$6|K\cap S_R|$ exit edges. A union bound and averaging give
\begin{equation*}
 h(R+1+r)\le6\E_q|K\cap S_R|\,h(r)\le\lambda h(r)\,.
\end{equation*}
The last inequality holds since~$x\in K$ implies~$0\leftrightarrow x$ in the full lattice. For every integer~$m\ge0$, iteration gives~$h(m)\le\lambda^{\lfloor m/(R+1)\rfloor}$. Lattice graph distance dominates Euclidean distance, so the developed path gives an event of probability at most~$h(\lceil d_e/3\rceil)$. This proves~\eqref{eq:sixflat} for~$d_e\ge12$. Increase~$C_q$ to cover the other edges.
\end{proof}

\begin{proof}[Proof of Theorem~\ref{thm:six}]
Fix~$1/2<p<1$ and use~$q=1-p$ for the density of closed sites. Take~$b_e=C_q e^{-c_q d_e}$ from Lemma~\ref{lem:sixflat}. In Lemma~\ref{lem:sixflow} choose~$a=c_q/4$ so that the fourth root of the probability bound produces precisely the flow weight. Since~$\min\{s,t\}\le s^{3/4}t^{1/4}$ for~$s,t\ge0$,
\begin{equation*}
 \min\{|J(e^*)|^2,b_e\}\le |J(e^*)|^{3/2} b_e^{1/4}= C_q^{1/4} w_e |J(e^*)|^{3/2}\,.
\end{equation*}
The pointwise inequality follows by considering separately which of~$s,t$ is smaller. The right side is summable by~\eqref{eq:sixflow}. Let~$L_n$ consist of edges with both endpoints outside the closed graph ball~$B_G(o,n)$. Write~$\mathcal S(L_n)$ for the event in~\eqref{eq:sixminimum} with closed as the specified color, and return to the convention that~$\Prob_p$ denotes open density~$p$. Since~$L_n$ decreases to the empty set, dominated convergence for the series gives
\begin{equation}\label{eq:sixtail}
 \Prob_p(\mathcal S(L_n))\le 15 C_q^{1/4}\sum_{e\in L_n}w_e|J(e^*)|^{3/2}\longrightarrow0\,.
\end{equation}

On~$\{N_\infty=0\}$, adjoin to~$B_G(o,n)$ every open cluster meeting the ball or adjacent to it. Only finitely many clusters are added by local finiteness, and each is finite. The resulting set~$S$ is connected and has only closed exterior neighbors. Indeed, an open neighbor of the original ball would have been added, and an open neighbor of an added cluster belongs to that cluster.

Take the mod-two sum of all triangles incident to~$S$. Every edge meeting~$S$ cancels. Each surviving edge joins two vertices of~$\bd S$, so it belongs to~$G[L_n]$ and has two closed endpoints. Decompose this finite even boundary into cycles. The triangle containing~$z$ belongs to the sum since it is incident to~$o$. Along an arc from~$z$ to infinity transverse to edges and avoiding vertices, membership in the sum changes precisely at boundary crossings. The arc starts inside and ends outside, so at least one cycle has odd crossing number with it. That cycle surrounds~$z$.

Thus~$\{N_\infty=0\}$ is contained in the event on the left of~\eqref{eq:sixtail} for every~$n$. Passing to the limit gives~$\Prob_p(N_\infty=0)=0$ for each~$p\in(1/2,1)$. Hence~$\pc(G)\le1/2$.
\end{proof}

\paragraph{Acknowledgements.}
This work was supported by the Simons Foundation under grant
no.~\mbox{SFI-MPS-TSM-00025603}.

\paragraph{AI use.}
The research was initiated and directed by the author.
The proofs were developed through extensive iterative
discussions with ChatGPT, involving a sustained
exchange and refinement of mathematical ideas.
The author suggested alternative approaches and relevant
references when difficulties arose.

Generative AI was also used to polish the manuscript
and generate Lean~4 formalizations.

The author takes full responsibility for the content
of this paper.

\clearpage
\phantomsection\pdfbookmark[1]{References}{biblist}
\markright{References}

\end{document}